\documentclass[pdflatex,sn-mathphys-num]{sn-jnl}

\usepackage[utf8]{inputenc}
\usepackage[T1]{fontenc}
\usepackage[english]{babel}
\usepackage{microtype}
\usepackage{textcomp}

\usepackage{mathtools}
\usepackage{amssymb}
\usepackage{amsthm}
\usepackage{bm}
\usepackage{mathrsfs}
\usepackage{anyfontsize}
\usepackage{empheq}

\allowdisplaybreaks[2]
\numberwithin{equation}{section}

\usepackage{graphicx}
\usepackage{xcolor}
\usepackage{booktabs}
\usepackage{array}
\usepackage{tabularx}
\usepackage{multirow}

\usepackage{algorithm}
\usepackage{algpseudocode}
\usepackage{listings}

\usepackage[title]{appendix}
\usepackage{manyfoot}
\usepackage{enumitem}
\usepackage{needspace}
\usepackage{placeins}

\setlist[itemize]{leftmargin=*,itemsep=2pt,topsep=4pt}
\setlist[enumerate]{leftmargin=*,itemsep=2pt,topsep=4pt}

\usepackage{hyperref}

\hypersetup{
    colorlinks=true,
    linkcolor=red,
    citecolor=red,
    urlcolor=blue
}

\usepackage[nameinlink,noabbrev]{cleveref}

\makeatletter

\theoremstyle{thmstyleone}

\@ifundefined{theorem}
{\newtheorem{theorem}{Theorem}[section]}{}

\@ifundefined{proposition}
{\newtheorem{proposition}[theorem]{Proposition}}{}

\@ifundefined{lemma}
{\newtheorem{lemma}[theorem]{Lemma}}{}

\@ifundefined{corollary}
{\newtheorem{corollary}[theorem]{Corollary}}{}

\theoremstyle{thmstylethree}

\@ifundefined{definition}
{\newtheorem{definition}[theorem]{Definition}}{}

\@ifundefined{assumption}
{\newtheorem{assumption}{Assumption}[section]}{}

\theoremstyle{thmstyletwo}

\@ifundefined{remark}
{\newtheorem{remark}[theorem]{Remark}}{}

\@ifundefined{example}
{}{}

\makeatother

\crefname{theorem}{Theorem}{Theorems}
\Crefname{theorem}{Theorem}{Theorems}

\crefname{proposition}{Proposition}{Propositions}
\Crefname{proposition}{Proposition}{Propositions}

\crefname{lemma}{Lemma}{Lemmas}
\Crefname{lemma}{Lemma}{Lemmas}

\crefname{corollary}{Corollary}{Corollaries}
\Crefname{corollary}{Corollary}{Corollaries}

\crefname{definition}{Definition}{Definitions}
\Crefname{definition}{Definition}{Definitions}

\crefname{assumption}{Assumption}{Assumptions}
\Crefname{assumption}{Assumption}{Assumptions}

\crefname{remark}{Remark}{Remarks}
\Crefname{remark}{Remark}{Remarks}

\crefname{example}{Example}{Examples}
\Crefname{example}{Example}{Examples}

\crefname{section}{Section}{Sections}
\Crefname{section}{Section}{Sections}

\crefname{subsection}{Subsection}{Subsections}
\Crefname{subsection}{Subsection}{Subsections}

\crefname{equation}{Equation}{Equations}
\Crefname{equation}{Equation}{Equations}

\crefname{figure}{Figure}{Figures}
\Crefname{figure}{Figure}{Figures}

\crefname{table}{Table}{Tables}
\Crefname{table}{Table}{Tables}

\crefname{algorithm}{Algorithm}{Algorithms}
\Crefname{algorithm}{Algorithm}{Algorithms}

\crefname{appendix}{Appendix}{Appendices}
\Crefname{appendix}{Appendix}{Appendices}

\providecommand{\R}{\mathbb{R}}
\providecommand{\C}{\mathbb{C}}
\providecommand{\N}{\mathbb{N}}
\providecommand{\Z}{\mathbb{Z}}
\providecommand{\T}{\mathbb{T}}

\newcommand{\Hspace}{\mathcal{H}}
\newcommand{\Espace}{\mathcal{E}}
\newcommand{\Uspace}{\mathcal{U}}
\newcommand{\Vspace}{\mathcal{V}}
\newcommand{\Mspace}{\mathcal{M}}

\newcommand{\Lmap}{\mathcal{L}}
\newcommand{\Qmap}{\mathcal{Q}}
\newcommand{\Kmap}{\mathcal{K}}
\newcommand{\Wmap}{\mathcal{W}}
\newcommand{\Bmap}{\mathcal{B}}
\newcommand{\Tmap}{\mathcal{T}}
\newcommand{\Zmap}{\mathcal{Z}}

\newcommand{\Dset}{\mathscr{D}}

\newcommand{\Ccost}{\mathfrak{C}}
\newcommand{\Rcost}{\mathfrak{R}}

\providecommand{\supp}{\operatorname{supp}}

\providecommand{\tr}{\operatorname{tr}}

\providecommand{\spanop}{\operatorname{span}}
\providecommand{\Ran}{\operatorname{Ran}}
\providecommand{\Ker}{\operatorname{Ker}}

\providecommand{\norm}[1]{\left\lVert#1\right\rVert}
\providecommand{\abs}[1]{\left\lvert#1\right\rvert}
\providecommand{\inner}[1]{\left\langle#1\right\rangle}

\providecommand{\dd}{\mathrm{d}}
\providecommand{\dt}{\,\mathrm{d}t}
\providecommand{\dx}{\,\mathrm{d}x}
\providecommand{\dv}{\,\mathrm{d}v}
\providecommand{\dpv}{\,\mathrm{d}p}

\providecommand{\weakstar}{\overset{*}{\rightharpoonup}}

\begin{document}

\title[Article Title]{Quadratic Accessibility and Sharp Electromagnetic Control Costs for Collisionless Vlasov--Maxwell Systems}


\author*[1]{\fnm{Amadou} \sur{Ciss\'e}}\email{amadou.cisse@univ-lorraine.fr}

\author[1,2]{\fnm{Mohamed } \sur{Boutayeb}}\email{mohamed.boutayeb@univ-lorraine.fr}
\equalcont{These authors contributed equally to this work.}

\affil*[1]{\orgdiv{University of Lorraine}, \orgname{CNRS, CRAN, UMR 7039}, \orgaddress{\city{Metz}, \postcode{F-57000} \country{France}}}

\affil[2]{\orgdiv{TICLab}, \orgname{International University of Rabat}, \orgaddress{ \city{Rabat}, \postcode{11100}, \country{Morocco}}}


\abstract{Quadratic accessibility and sharp electromagnetic control costs are investigated for collisionless Vlasov--Maxwell dynamics near a Gaussian equilibrium. Despite injectivity of the linearized terminal map, bounded potential sequences with vanishing first-order responses can generate nontrivial quadratic effects. Effective accessible sets are characterized exactly through positive matrix-valued covariance measures, yielding relaxed cost duality and explicit geometric accessibility restrictions. A covariance-preserving antipodal construction achieves superexponential suppression of odd homogeneous kinetic responses up to any fixed order while controlling temporal regularity. For fixed relative tracking tolerance, matching nonlinear cost bounds identify a critical contamination exponent of one half, separating a square-root cost regime from a regime with a squared logarithmic-to-iterated-logarithmic correction. The same asymptotic orders hold when suppressing the entire odd kinetic component rather than its first Hermite mode.}




\maketitle

\section{Introduction}
\label{sec:introduction}

The conservative nature of collisionless kinetic transport restricts accessibility through electromagnetic actuation. When the control enters exclusively through Maxwell's equations, the kinetic equation retains its transport invariants. Nonlinear interactions may nevertheless generate responses absent from the linearized dynamics, raising the question of their accessibility and control cost.

Controllability of kinetic equations has been investigated for the Vlasov--Poisson system in \cite{Glass2003,GlassHanKwan2012} and for the relativistic Vlasov--Maxwell system in \cite{GlassHanKwan2015}, through localized kinetic sources, possibly combined with external force fields. Optimal control of Vlasov--Poisson plasmas by external magnetic fields, including fields generated by fixed coils, has been studied in \cite{Knopf2018,KnopfWeber2020}, with numerical and full-horizon control developments in \cite{BartschKnopfScheurerWeber2024,AlbiDimarcoFerraresePareschi2026}. Control by external electromagnetic currents has been studied in \cite{Weber2020,Weber2021}, while external electric fields have been employed to influence Vlasov--Poisson instabilities \cite{EinkemmerEtAl2024,EinkemmerEtAl2025}. Finite-dimensional feedback stabilization and observer synthesis for Vlasov--Poisson dynamics were investigated in \cite{CisseBoutayeb2024a,CisseBoutayeb2024b}. Operator-theoretic stabilization, observer synthesis and disturbance attenuation for parameter-dependent linearized Vlasov--Maxwell dynamics were addressed in \cite{CisseBoutayeb2026}, and nonlinear electromagnetic feedback under delayed observations in \cite{LuWang2026}.

Of particular relevance is \cite{CrouseillesEtAl2026}, which identifies longitudinal--transverse decoupling at the dispersion relation level and exploits nonlinear electromagnetic interactions to control kinetic instabilities. The present paper investigates the quantitative limitations of such interactions: which longitudinal responses remain accessible when the first-order kinetic response becomes arbitrarily small, and at what electromagnetic cost?

Consider the normalized, nonrelativistic, collisionless Vlasov--Maxwell system in one spatial dimension and two velocity dimensions,
\begin{subequations}
\label{eq:vm-physical-system}
\begin{empheq}[left=\empheqlbrace]{align}
&\partial_t f+v_1\partial_xf
+(E_1+v_2B)\partial_{v_1}f
+(E_2-v_1B)\partial_{v_2}f=0,
\label{eq:vm-vlasov}\\
&\partial_tE_1=-j_1,
\label{eq:vm-ampere-longitudinal}\\
&\partial_tE_2+\partial_xB=-j_2-u,
\label{eq:vm-ampere-transverse}\\
&\partial_tB+\partial_xE_2=0,
\label{eq:vm-faraday}\\
&\partial_xE_1=\rho-1,
\label{eq:vm-gauss}
\end{empheq}
\end{subequations}
where $t\in[0,T]$, $x\in\T=\R/(2\pi\Z)$, $(v_1,v_2)\in\R^2$, and
\begin{equation}
\label{eq:vm-physical-moments}
\rho=\int_{\R^2}f\,\dd v_1\dd v_2,\qquad
j_i=\int_{\R^2}v_if\,\dd v_1\dd v_2,\quad i=1,2.
\end{equation}
Here, $f$ denotes the particle distribution, $E_1$ and $E_2$ the longitudinal and transverse electric fields, $B$ the magnetic field, and $u$ the external transverse current. The background density is normalized to one, and spatial boundary conditions are periodic. Related reduced Vlasov--Maxwell models have been analyzed in the relativistic and laser-plasma settings \cite{GlasseySchaeffer1990,CarrilloLabrunie2006}.

The reference equilibrium is the spatially homogeneous Gaussian distribution
\begin{equation}
\label{eq:intro-gaussian-equilibrium}
f_\star(v_1,v_2)=F_1(v_1)F_2(v_2),\qquad
F_i(s)=\frac{1}{\sqrt{2\pi}\sigma_i}
e^{-s^2/(2\sigma_i^2)},\quad \sigma_i>0,
\end{equation}
with initial conditions
\begin{equation}
\label{eq:vm-physical-initial-data}
f(0,x,v_1,v_2)=f_\star(v_1,v_2),\qquad
E_1(0,x)=E_2(0,x)=B(0,x)=0.
\end{equation}
The transverse electromagnetic field is represented by a potential $A$ through
\begin{equation}
\label{eq:intro-electromagnetic-potential}
B=\partial_xA,\qquad E_2=-\partial_tA.
\end{equation}
The canonical momentum
\begin{equation}
\label{eq:intro-canonical-momentum}
p=v_2+A(t,x)
\end{equation}
is conserved along particle characteristics \cite{CarrilloLabrunie2006}. The potential is restricted to a prescribed finite-dimensional space of real, zero-mean trigonometric profiles, whereas the realizing current is not spatially restricted to this space.

The canonical force contains a linear term odd in $p$ and a quadratic term independent of $p$. Transverse actuation generates an odd kinetic response at first order, while longitudinal responses may arise at second order. Quadratic obstructions and recovery of directions absent from linearized dynamics have been studied in finite-dimensional and parabolic control systems \cite{BeauchardMarbach2018,BeauchardMarbach2020,Beauchard2026}. Here, the first-order terminal map is compact and injective (\cref{thm:linear-terminal-injectivity,thm:compact-intermediate-response}). Although no nonzero admissible potential cancels its linearized terminal response exactly, bounded potential sequences with vanishing first-order responses may retain nonzero quadratic effects.

\medskip
\noindent\textbf{Contributions.}

The first contribution characterizes effective quadratic accessibility under asymptotic first-order invisibility. Generalized measures capture oscillation and concentration effects in weakly convergent sequences \cite{DiPernaMajda1987,AlibertBouchitte1997,KruzikRoubicek1997}, with applications to optimal control \cite{ClaeysHenrionKruzik2017,HenrionKruzikWeisser2019}. The issue here is to identify which quadratic kinetic effects survive the invisibility constraint. The intermediate linearized contribution necessarily vanishes, whereas the instantaneous quadratic force is described by positive matrix-valued covariance measures. Every such measure satisfying the trace budget admits a smooth recovery sequence with vanishing first-order terminal response (\cref{thm:effective-quadratic-accessibility}). Terminal propagation is also injective on effective force measures, so covariance representations are nonunique precisely when distinct measures induce the same spatial force measure (\cref{thm:effective-force-measure-injectivity}). Together with relaxed cost duality, this yields a pointed effective cone for a single spatial profile and, for complementary sine and cosine profiles, a linear effective cone with an exact total variation cost and a unique minimizing covariance measure.

The second contribution establishes simultaneous compensation of odd homogeneous kinetic responses while preserving a prescribed effective quadratic target. In contrast to classical and smooth moment cancellation \cite{HobbyRice1965,LazarevLieb2013}, the constraints involve nonlinear homogeneous responses, covariance masses and temporal regularity. A Gaussian phase representation yields approximation spaces of dimension $O(N)$ with uniform errors bounded by $Ce^{-\kappa N\log N}$ at every fixed homogeneous order (\cref{thm:uniform-superexponential-approximation}). Antipodal families preserve the covariance masses and satisfy $H^2$ bounds of order $N^2$. The Borsuk--Ulam theorem \cite{Matousek2003} gives exact cancellation of the finite-dimensional projections of all odd coefficients up to a fixed order. The full coefficients become superexponentially small, while the quadratic target is recovered within the prescribed tolerance at the amplitude associated with the relaxed cost (\cref{thm:topological-odd-compensation}).

The third contribution establishes the sharp nonlinear electromagnetic control cost. Unlike the optimal control formulations in \cite{Weber2020,Weber2021,CrouseillesEtAl2026}, the objective is to determine matching bounds on the current required for kinetic selectivity. Let $z_\star$ be a nonzero effective quadratic target, $\delta>0$ its amplitude parameter, and $0<\theta<\norm{z_\star}$ a fixed relative tracking tolerance. For every fixed $\beta>0$, the minimal local current cost under a first odd Hermite tolerance $\delta^\beta$ satisfies
\begin{equation}
\label{eq:intro-sharp-cost}
\mathfrak C_T(\delta,\delta^\beta)
\asymp
\begin{cases}
\sqrt{\delta}, & 0<\beta\leq\tfrac12,\\[2mm]
\displaystyle
\sqrt{\delta}
\left(
\frac{\log(1/\delta)}
{\log\log(1/\delta)}
\right)^2,
& \beta>\tfrac12,
\end{cases}
\end{equation}
as $\delta\to0^+$. Thus $\beta=1/2$ is the critical exponent separating the natural square-root cost regime from the logarithmically penalized regime.
Classical spectral results for truncated Fourier operators \cite{SlepianPollak1961,Widom1964} provide context for the conditional spectral estimates required here. The lower bound relies on a sharp Gaussian-weighted Fourier estimate, derived in part from \cite{LedermanSteinerberger2017}, and electromagnetic coercivity. The upper bound combines covariance-preserving compensation with nonlinear expansions uniform under $L^2$ smallness of the potential coefficients. The same asymptotic order holds for the entire odd kinetic component (\cref{thm:sharp-nonlinear-electromagnetic-control-cost}). The absolute current cost vanishes for every fixed $\beta>0$, whereas its ratio to the natural amplitude scale $\sqrt{\delta}$ diverges only for $\beta>1/2$.

These results concern local electromagnetic realization in a fixed spatial potential geometry, for fixed positive relative tracking tolerance and contamination exponent. Neither exact nonlinear kinetic controllability nor leading multiplicative constants are established.

\medskip

The paper is organized as follows. \Cref{sec:canonical-dynamics} formulates the canonical dynamics and control problem. \Cref{sec:nonlinear-expansions} establishes well-posedness, Gaussian regularity and nonlinear expansions. \Cref{sec:linear-accessibility} derives terminal injectivity, compactness and sharp spectral estimates. \Cref{sec:quadratic-accessibility} characterizes effective quadratic accessibility and relaxed costs. \Cref{sec:topological-compensation} develops covariance-preserving compensation, and \cref{sec:sharp-control-cost} establishes the sharp nonlinear cost. \Cref{sec:conclusion} concludes the paper.

\section{Canonical Dynamics and Problem Formulation}
\label{sec:canonical-dynamics}

We introduce the canonical dynamics, Gaussian spaces and admissible potentials underlying the selective electromagnetic control problem.

\subsection{Canonical reduction and invariant structure}
\label{subsec:canonical-reduction}

Following the canonical reduction of Vlasov--Maxwell dynamics \cite{CarrilloLabrunie2006}, Faraday's equation \eqref{eq:vm-faraday} and the initial data \eqref{eq:vm-physical-initial-data} give $\int_{\T}B(t,x)\,\dx=0$. The periodic potential $A(t,x)=-\int_0^t E_2(s,x)\,\dd s$ satisfies $B=\partial_xA$, $E_2=-\partial_tA$ and $A(0)=0$. Along particle characteristics,
\[
\frac{\dd}{\dd t}(v_2+A(t,x))
=E_2-v_1B+\partial_tA+v_1\partial_xA=0,
\]
so the canonical momentum $p=v_2+A(t,x)$ is conserved.

Set $v=v_1$, $E=E_1$, and introduce
\begin{equation}
\label{eq:canonical-distribution}
h(t,x,v,p)=f(t,x,v,p-A(t,x)).
\end{equation}
The transformation has unit Jacobian. The density, currents and canonical force become
\begin{align}
\rho[h]&=\int_{\R^2}h\,\dv\dpv,
\qquad j_1[h]=\int_{\R^2}vh\,\dv\dpv,
\nonumber\\
j_2[h,A]&=\int_{\R^2}(p-A)h\,\dv\dpv,
\label{eq:canonical-moments}\\
\mathcal F_A[E](t,x,p)
&=E+p\partial_xA-A\partial_xA.
\label{eq:canonical-force}
\end{align}
System \eqref{eq:vm-physical-system} then reads
\begin{subequations}
\label{eq:canonical-vm-system}
\begin{empheq}[left=\empheqlbrace]{align}
&\partial_th+v\partial_xh+\mathcal F_A[E]\partial_vh=0,
\label{eq:canonical-vlasov}\\
&\partial_tE=-j_1[h],
\label{eq:canonical-ampere}\\
&\partial_xE=\rho[h]-1,
\label{eq:canonical-gauss}\\
&\partial_{tt}A-\partial_{xx}A=j_2[h,A]+u,
\label{eq:canonical-wave}
\end{empheq}
\end{subequations}
subject to
\begin{equation}
\label{eq:canonical-initial-data}
h(0)=h_\star:=F_1F_2,\qquad
E(0)=A(0)=\partial_tA(0)=0.
\end{equation}

\begin{proposition}[Conditional kinetic invariants]
\label{prop:conditional-invariants}
For fixed $p$, suppose that $\mathcal F_A[E](\cdot,\cdot,p)\in L^1(0,T;W^{1,\infty}(\T))$ and that $h$ is transported from $h_\star$ by the corresponding characteristic flow. For every continuous $\Phi:[0,\infty)\to\R$ such that $\Phi(h_\star(\cdot,p))\in L^1(\T\times\R)$,
\begin{align}
\int_{\T\times\R}\Phi(h(t,x,v,p))\,\dx\dv
&=\int_{\T\times\R}\Phi(h_\star(v,p))\,\dx\dv,
\label{eq:conditional-casimirs}\\
\int_{\T\times\R}h(t,x,v,p)\,\dx\dv
&=2\pi F_2(p),
\label{eq:conditional-mass}
\end{align}
for every $t\in[0,T]$.
\end{proposition}

\begin{proof}
The characteristic vector field $(v,\mathcal F_A[E])$ has integrable Lipschitz bounds, at most linear growth and zero divergence in $(x,v)$. Its global flow $Z_p$ preserves Lebesgue measure. The identity $h(t,Z_p(t;0,x,v),p)=h_\star(v,p)$ and a change of variables give \eqref{eq:conditional-casimirs}. Taking $\Phi(s)=s$ and recalling $\int_{\R}F_1\,\dv=1$ give \eqref{eq:conditional-mass}.
\end{proof}

If $A(T)=0$, these invariants constrain the physical terminal distribution separately in each transverse momentum fibre.

\subsection{Gaussian spaces and admissible potentials}
\label{subsec:functional-setting}

The following assumptions hold throughout.

\begin{assumption}[Time horizon and reference equilibrium]
\label{ass:gaussian-equilibrium}
The horizon $T>0$ is fixed, $h_\star=F_1F_2$ is the Gaussian equilibrium in \eqref{eq:canonical-initial-data}, with $\sigma_1,\sigma_2>0$, and $\T=\R/(2\pi\Z)$ carries Lebesgue measure.
\end{assumption}

\begin{assumption}[Spatial potential geometry]
\label{ass:potential-geometry}
Let $b_1,\ldots,b_d$, $d\geq1$, be linearly independent real trigonometric polynomials of zero spatial mean. Set
\begin{align}
\Espace&=\spanop_{\R}\{b_1,\ldots,b_d\},
\label{eq:potential-space}\\
A(t,x)&=\bm b(x)^\top c(t),
\qquad \bm b=(b_1,\ldots,b_d)^\top.
\label{eq:potential-parametrization}
\end{align}
\end{assumption}

\begin{assumption}[Temporal potential classes]
\label{ass:temporal-potentials}
The analytical and realizable coefficient spaces are, respectively,
\begin{align}
\Uspace_0&=L^2(0,T;\R^d),
\label{eq:analytical-control-space}\\
\Uspace_2&=H_0^2(0,T;\R^d)
\nonumber\\
&=\{c\in H^2(0,T;\R^d):
c(0)=c'(0)=c(T)=c'(T)=0\}.
\label{eq:realizable-control-space}
\end{align}
The potential amplitude is
\begin{equation}
\label{eq:potential-amplitude}
r(A)=\norm{c}_{L^2(0,T;\R^d)}.
\end{equation}
\end{assumption}

The zero-mean condition excludes spatially homogeneous transverse potentials and removes the corresponding kernel of the first-order terminal map. It is a restriction on the admissible actuation geometry rather than a gauge normalization. For $c\in\Uspace_0$, only the longitudinal subsystem \eqref{eq:canonical-vlasov}--\eqref{eq:canonical-gauss} is considered, with initial state $(h_\star,0)$ and no temporal traces imposed on $A$. For electromagnetic realization, we restrict the admissible coefficients to $c\in\Uspace_2$, so that
\begin{equation}
\label{eq:potential-endpoint-conditions}
A(0)=\partial_tA(0)=A(T)=\partial_tA(T)=0,
\end{equation}
and the transverse fields vanish at both endpoints.

For every integer $m\geq0$, finite-dimensionality of $\Espace$ gives, almost everywhere in $(0,T)$,
\begin{align}
\norm{A(t)}_{W^{m,\infty}}
+\norm{\partial_xA(t)}_{W^{m,\infty}}
&\leq C_m\abs{c(t)},
\label{eq:spatial-potential-estimates}\\
\norm{A(t)\partial_xA(t)}_{W^{m,\infty}}
&\leq C_m\abs{c(t)}^2.
\label{eq:quadratic-potential-estimate}
\end{align}
Consequently,
\begin{equation}
\label{eq:integrated-potential-estimates}
\begin{aligned}
\norm{A}_{L^1(0,T;W^{m,\infty})}
+\norm{\partial_xA}_{L^1(0,T;W^{m,\infty})}
&\leq C_{m,T}r(A),\\
\norm{A\partial_xA}_{L^1(0,T;W^{m,\infty})}
&\leq C_mr(A)^2.
\end{aligned}
\end{equation}
These bounds require no temporal derivatives of $A$.

Set $a_i=(2\sigma_i^2)^{-1}$, $i=1,2$, and $w(v,p)=a_1v^2+a_2p^2$. For integers $m\geq0$ and $1\leq\lambda<2$, define
\begin{align}
X_\lambda^m
&=\{g\in L_{\mathrm{loc}}^2(\T\times\R^2):
\norm{g}_{X_\lambda^m}<\infty\},
\label{eq:gaussian-kinetic-space}\\
\norm{g}_{X_\lambda^m}^2
&=\sum_{i+j\leq m}
\int_{\T\times\R^2}
\abs{\partial_x^i\partial_v^jg}^2
e^{\lambda w(v,p)}\,\dx\dv\dpv.
\label{eq:gaussian-kinetic-norm}
\end{align}
Derivatives are distributional, and no derivative in $p$ is required. The reference kinetic spaces are
\begin{align}
X&=L^2\left(
\T\times\R^2,\frac{\dx\dv\dpv}{F_1(v)F_2(p)}
\right),
\label{eq:reference-kinetic-space}\\
X_{\mathrm L}
&=L^2\left(\T\times\R,\frac{\dx\dv}{F_1(v)}\right).
\label{eq:longitudinal-kinetic-space}
\end{align}
In particular, $X=X_1^0$ with equivalent norms, $\norm{g}_X^2=2\pi\sigma_1\sigma_2\norm{g}_{X_1^0}^2$. The product spaces
\begin{equation}
\label{eq:kinetic-field-spaces}
\Hspace_\lambda^m=X_\lambda^m\times H^m(\T),
\qquad \Hspace_{\mathrm L}=X_{\mathrm L}\times L^2(\T)
\end{equation}
carry their standard Hilbert norms. For a longitudinal solution $(h_A,E_A)$, set
\begin{equation}
\label{eq:perturbation-state}
Y[A](t)=(h_A(t)-h_\star,E_A(t)).
\end{equation}

\begin{lemma}[Weighted embeddings and kinetic moments]
\label{lem:weighted-embeddings-moments}
Let $m\geq0$ and $1\leq\lambda<\lambda'<2$. For every polynomial $P(v,p)$, the moment operator $\mathcal M_Pg=\int_{\R^2}Pg\,\dv\dpv$ satisfies
\begin{align}
\norm{Pg}_{X_\lambda^m}
&\leq C\norm{g}_{X_{\lambda'}^m},
\label{eq:weighted-polynomial-multiplication}\\
\norm{\mathcal M_Pg}_{H^m(\T)}
&\leq C\norm{g}_{X_\lambda^m},
\label{eq:weighted-moment-estimate}
\end{align}
for $g$ in the respective spaces. If $q\in W^{m,\infty}(\T)$ and $g\in X_{\lambda'}^{m+1}$, then
\begin{equation}
\label{eq:weighted-force-product}
\norm{pq\partial_vg}_{X_\lambda^m}
\leq C\norm{q}_{W^{m,\infty}}
\norm{g}_{X_{\lambda'}^{m+1}}.
\end{equation}
\end{lemma}

\begin{proof}
For every polynomial $Q$, $\sup_{v,p}|Q(v,p)|e^{-(\lambda'-\lambda)w(v,p)/2}<\infty$. Leibniz's formula gives \eqref{eq:weighted-polynomial-multiplication}. For $0\leq i\leq m$, Cauchy--Schwarz yields
\[
\norm{\partial_x^i\mathcal M_Pg}_{L^2(\T)}^2
\leq
\left(\int_{\R^2}|P|^2e^{-\lambda w}\,\dv\dpv\right)
\norm{\partial_x^ig}_{X_\lambda^0}^2.
\]
The same integrability justifies distributional differentiation under the velocity integral, giving \eqref{eq:weighted-moment-estimate}. Estimate \eqref{eq:weighted-force-product} follows from \eqref{eq:weighted-polynomial-multiplication} and Leibniz's formula.
\end{proof}

Let $(H_n)_{n\geq0}$ be the orthonormal Hermite basis of $L^2(\R,F_2(p)\,\dpv)$, with positive leading coefficients. In particular,
\begin{align}
H_0(p)&=1,\quad H_1(p)=\frac{p}{\sigma_2},\quad
H_2(p)=\frac{1}{\sqrt2}
\left(\frac{p^2}{\sigma_2^2}-1\right),
\label{eq:first-hermite-polynomials}\\
H_n(-p)&=(-1)^nH_n(p).
\label{eq:hermite-parity}
\end{align}
For $g\in X$, define
\begin{align}
\Pi_ng(x,v)&=\int_{\R}H_n(p)g(x,v,p)\,\dpv,
\label{eq:hermite-coefficient}\\
\mathsf P_ng&=F_2H_n\Pi_ng,
\label{eq:hermite-kinetic-projection}\\
(\mathscr Pg)(x,v,p)&=g(x,v,-p),
\label{eq:canonical-reflection}\\
g^{\mathrm e}&=\tfrac12(g+\mathscr Pg),
\qquad g^{\mathrm o}=\tfrac12(g-\mathscr Pg).
\label{eq:even-odd-components}
\end{align}

\begin{lemma}[Canonical kinetic decomposition]
\label{lem:hermite-decomposition}
For every $g\in X$, $\Pi_ng\in X_{\mathrm L}$ and $\mathsf P_n$ is an orthogonal projection in $X$. Moreover,
\begin{align}
\norm{g}_X^2
&=\sum_{n\geq0}\norm{\Pi_ng}_{X_{\mathrm L}}^2,
\label{eq:hermite-parseval}\\
\norm{\Pi_ng}_{X_{\mathrm L}}
&=\norm{\mathsf P_ng}_X\leq\norm{g}_X,
\label{eq:hermite-projection-contraction}\\
\norm{g^{\mathrm e}}_X^2
&=\sum_{n\geq0}\norm{\Pi_{2n}g}_{X_{\mathrm L}}^2,
\qquad
\norm{g^{\mathrm o}}_X^2
=\sum_{n\geq0}\norm{\Pi_{2n+1}g}_{X_{\mathrm L}}^2.
\label{eq:parity-parseval}
\end{align}
\end{lemma}

\begin{proof}
For almost every $(x,v)$, $g(x,v,\cdot)/F_2$ belongs to $L^2(\R,F_2\,\dpv)$, whose complete orthonormal Hermite basis gives the coefficients $\Pi_ng(x,v)$. Parseval's identity in $p$ and integration against $F_1^{-1}\,\dx\dv$ give \eqref{eq:hermite-parseval}. Orthonormality identifies $\mathsf P_n$ as the projection onto $F_2H_nX_{\mathrm L}$ and gives \eqref{eq:hermite-projection-contraction}, while \eqref{eq:hermite-parity} yields \eqref{eq:parity-parseval}.
\end{proof}

The first two Hermite coefficients are
\begin{align}
\Pi_0h&=\int_{\R}h\,\dpv,
\label{eq:longitudinal-marginal}\\
\Pi_1h&=\sigma_2^{-1}\int_{\R}ph\,\dpv,
\label{eq:first-canonical-component}
\end{align}
with $\Pi_0h_\star=F_1$ and $\Pi_nh_\star=0$ for $n\geq1$. Hence \eqref{eq:canonical-moments} becomes
\begin{equation}
\label{eq:moments-hermite-representation}
\begin{aligned}
\rho[h]&=\int_{\R}\Pi_0h\,\dv,\qquad
j_1[h]=\int_{\R}v\Pi_0h\,\dv,\\
j_2[h,A]&=\sigma_2\int_{\R}\Pi_1h\,\dv
-A\int_{\R}\Pi_0h\,\dv.
\end{aligned}
\end{equation}

\subsection{Selective accessibility and control cost}
\label{subsec:control-problem}

As in electromagnetic optimal control \cite{Weber2020,Weber2021}, actuation enters through an external current. Here, admissibility is imposed on the potential trajectory. For $A$ with $c\in\Uspace_2$ and associated longitudinal solution $(h_A,E_A)$, define
\begin{align}
u_A&=\partial_{tt}A-\partial_{xx}A-j_2[h_A,A],
\label{eq:exact-current-realization}\\
&=\partial_{tt}A-\partial_{xx}A
-\sigma_2\int_{\R}\Pi_1h_A\,\dv
+A\int_{\R}\Pi_0h_A\,\dv.
\label{eq:exact-current-hermite}
\end{align}
The physical state is reconstructed through
\begin{equation}
\label{eq:physical-reconstruction}
\begin{aligned}
f_A(t,x,v_1,v_2)&=h_A(t,x,v_1,v_2+A(t,x)),\\
E_{1,A}=E_A,\qquad
E_{2,A}&=-\partial_tA,\qquad B_A=\partial_xA.
\end{aligned}
\end{equation}
Introduce the current space and local potential class
\begin{align}
\Uspace_{\mathrm{em}}
&=L^2(0,T;L^2(\T)),
\label{eq:distributed-current-space}\\
\mathcal A_{r_0}
&=\{A=\bm b^\top c:c\in\Uspace_2,\ r(A)\leq r_0\}.
\label{eq:local-admissible-potentials}
\end{align}
The radius $r_0>0$, specified in \cref{subsec:optimal-cost}, ensures longitudinal well-posedness and $u_A\in\Uspace_{\mathrm{em}}$ by \cref{sec:nonlinear-expansions,subsec:electromagnetic-realization}. The optimization is over currents realizing potentials in $\mathcal A_{r_0}$, without restricting the currents to $\Espace$.

Define the terminal longitudinal and odd observables
\begin{align}
\Zmap_0(A)&=
\begin{pmatrix}
\Pi_0(h_A(T)-h_\star)\\
E_A(T)
\end{pmatrix}
\in\Hspace_{\mathrm L},
\label{eq:longitudinal-terminal-observable}\\
\Zmap_1(A)&=\Pi_1h_A(T)\in X_{\mathrm L},
\label{eq:odd-terminal-observable}\\
\Zmap_{\mathrm o}(A)&=h_A^{\mathrm o}(T)\in X.
\label{eq:full-odd-terminal-observable}
\end{align}
By \eqref{eq:parity-parseval},
\begin{equation}
\label{eq:odd-observable-comparison}
\norm{\Zmap_1(A)}_{X_{\mathrm L}}
\leq\norm{\Zmap_{\mathrm o}(A)}_X.
\end{equation}
Fix $z_\star\in\Hspace_{\mathrm L}\setminus\{0\}$ and
\begin{equation}
\label{eq:target-tolerance}
0<\theta<\norm{z_\star}_{\Hspace_{\mathrm L}}.
\end{equation}
For a target amplitude $\delta>0$, the tracking constraint
\begin{equation}
\label{eq:longitudinal-target-constraint}
\norm{\Zmap_0(A)-\delta z_\star}_{\Hspace_{\mathrm L}}
\leq\theta\delta
\end{equation}
implies
\begin{equation}
\label{eq:nontrivial-longitudinal-response}
\norm{\Zmap_0(A)}_{\Hspace_{\mathrm L}}
\geq\delta(\norm{z_\star}_{\Hspace_{\mathrm L}}-\theta)>0.
\end{equation}

\begin{definition}[Selective electromagnetic control costs]
\label{def:selective-control-cost}
\label{def:full-odd-control-cost}
For $\delta,\eta>0$, let $\mathcal A_{r_0}(\delta;z_\star,\theta)$ denote the subset of $\mathcal A_{r_0}$ satisfying \eqref{eq:longitudinal-target-constraint}. The selective and full odd-component costs are
\begin{align}
\Ccost_T(\delta,\eta;z_\star,\theta)
&=\inf_{\substack{
A\in\mathcal A_{r_0}(\delta;z_\star,\theta)\\
\norm{\Zmap_1(A)}_{X_{\mathrm L}}\leq\eta}}
\norm{u_A}_{\Uspace_{\mathrm{em}}},
\label{eq:selective-control-cost}\\
\Ccost_T^{\mathrm{odd}}(\delta,\eta;z_\star,\theta)
&=\inf_{\substack{
A\in\mathcal A_{r_0}(\delta;z_\star,\theta)\\
\norm{\Zmap_{\mathrm o}(A)}_X\leq\eta}}
\norm{u_A}_{\Uspace_{\mathrm{em}}},
\label{eq:full-odd-control-cost}
\end{align}
where $\inf\varnothing=+\infty$.
\end{definition}

For fixed $z_\star$ and $\theta$, write $\Ccost_T(\delta,\eta)$ and $\Ccost_T^{\mathrm{odd}}(\delta,\eta)$, with implicit dependence on the equilibrium, potential geometry and local radius.

\begin{lemma}[Comparison and monotonicity]
\label{lem:cost-comparison-monotonicity}
For every $\delta,\eta>0$,
\begin{equation}
\label{eq:selective-full-cost-comparison}
\Ccost_T(\delta,\eta)
\leq\Ccost_T^{\mathrm{odd}}(\delta,\eta).
\end{equation}
If $0<\eta_1\leq\eta_2$, then
\begin{equation}
\label{eq:cost-monotonicity}
\begin{aligned}
\Ccost_T(\delta,\eta_2)&\leq\Ccost_T(\delta,\eta_1),\\
\Ccost_T^{\mathrm{odd}}(\delta,\eta_2)
&\leq\Ccost_T^{\mathrm{odd}}(\delta,\eta_1).
\end{aligned}
\end{equation}
\end{lemma}

\begin{proof}
Both assertions follow from inclusion of the admissible sets, the first by \eqref{eq:odd-observable-comparison}.
\end{proof}

The effective quadratic targets are characterized in \cref{sec:quadratic-accessibility}. The cost analysis concerns the regime
\begin{equation}
\label{eq:polynomial-contamination-regime}
\eta=\delta^\beta,\qquad
\beta>0,\qquad \delta\to0^+,
\end{equation}
with fixed $\beta$. We write $a_\delta\asymp b_\delta$ when $cb_\delta\leq a_\delta\leq Cb_\delta$ for some $c,C>0$ independent of sufficiently small $\delta$.

\section{Well-Posedness and Uniform Nonlinear Expansions}
\label{sec:nonlinear-expansions}

We establish longitudinal well-posedness and uniform finite-order expansions in Gaussian spaces under smallness of the $L^2$ potential amplitude alone. Throughout this section, the assumptions of \cref{subsec:functional-setting} hold, $A=\bm b^\top c$, $c\in\Uspace_0$, and $r=r(A)$.

\subsection{Characteristic well-posedness}
\label{subsec:well-posedness}

We adopt the characteristic approach to reduced Vlasov--Maxwell dynamics \cite{CarrilloLabrunie2006}, adapting the estimates to prescribed $L^2$ potentials. For a continuous, uniformly spatially Lipschitz field $E$ and fixed $p\in\R$, let $Z_{E,p}=(X_{E,p},V_{E,p})$ denote the backward characteristic flow
\begin{equation}
\label{eq:prescribed-field-characteristics}
\begin{cases}
\dot X_{E,p}(s)=V_{E,p}(s),\\
\dot V_{E,p}(s)=\mathcal F_A[E](s,X_{E,p}(s),p),\\
Z_{E,p}(t;t,x,v)=(x,v).
\end{cases}
\end{equation}
By \eqref{eq:integrated-potential-estimates}, the vector field has integrable Lipschitz bounds and at most linear growth, giving a global Carath\'eodory flow on $[0,T]$. Set
\begin{equation}
\label{eq:prescribed-field-distribution}
h_E(t,x,v,p)=F_2(p)F_1(V_{E,p}(0;t,x,v)),
\end{equation}
and write $\rho_E=\rho[h_E]$, $j_E=j_1[h_E]$. By \eqref{eq:conditional-mass},
\begin{equation}
\label{eq:prescribed-field-mass}
\int_{\T}\rho_E(t,x)\,\dx=2\pi.
\end{equation}
Let $\overline q=(2\pi)^{-1}\int_{\T}q(x)\,\dx$ and denote by $\partial_x^{-1}$ the zero-mean periodic primitive.

\begin{definition}[Characteristic solution]
\label{def:characteristic-solution}
A characteristic solution of \eqref{eq:canonical-vlasov}--\eqref{eq:canonical-gauss} is a pair $(h_A,E_A)$ satisfying $E_A\in C([0,T];C(\T))\cap L^\infty(0,T;W^{1,\infty}(\T))$, $h_A=h_{E_A}$ as in \eqref{eq:prescribed-field-distribution}, with continuous density and longitudinal current, and
\begin{equation}
\label{eq:characteristic-field-reconstruction}
E_A(t)=\partial_x^{-1}(\rho[h_A](t)-1)
-\int_0^t\overline{j_1[h_A]}(s)\,\dd s.
\end{equation}
\end{definition}

The integral term retains the spatially homogeneous longitudinal electric component.

\begin{lemma}[Characteristic and moment estimates]
\label{lem:characteristic-moment-estimates}
Let $E,\widetilde E\in C([0,T];C(\T))$ satisfy
\[
\sup_{t\in[0,T]}
\left(
\norm{\partial_xE(t)}_{L^\infty}
+\norm{\partial_x\widetilde E(t)}_{L^\infty}
\right)\leq M,
\]
and define
\begin{equation}
\label{eq:integrated-field-amplitude}
d_E(t)=\int_0^t\norm{E(s)}_{L^\infty}\,\dd s+r^2,
\end{equation}
with the analogous definition for $d_{\widetilde E}$. There exists $r_*>0$, depending only on $T$, the equilibrium and the spatial potential geometry, such that, if $r\leq r_*$ and $d_E(T)+d_{\widetilde E}(T)\leq D$, then
\begin{align}
\norm{\rho_E(t)-1}_{L^\infty}
+\norm{j_E(t)}_{L^\infty}
&\leq C(d_E(t)+r),
\label{eq:characteristic-moment-smallness}\\
\norm{\rho_E(t)-\rho_{\widetilde E}(t)}_{L^\infty}
+\norm{j_E(t)-j_{\widetilde E}(t)}_{L^\infty}
&\leq C\int_0^t
\norm{E(s)-\widetilde E(s)}_{L^\infty}\,\dd s,
\label{eq:characteristic-moment-lipschitz}
\end{align}
for every $t\in[0,T]$, where $C$ depends additionally on $M$ and $D$. The corresponding moments are continuous on $[0,T]\times\T$.
\end{lemma}

\begin{proof}
Integrating \eqref{eq:prescribed-field-characteristics} and applying \eqref{eq:integrated-potential-estimates} give
\begin{equation}
\label{eq:backward-velocity-displacement}
\abs{V_{E,p}(0;t,x,v)-v}
\leq C_0(d_E(t)+r\abs{p}).
\end{equation}
For $0<\epsilon<1$ and integers $k\geq0$, Gaussian derivatives satisfy
\[
\abs{F_1^{(k)}(v+w)}
\leq C_{k,\epsilon}
(1+\abs{v}+\abs{w})^k
e^{-(1-\epsilon)a_1v^2+C_\epsilon w^2}.
\]
Since $\abs{V_{E,p}(0;t,x,v)-v}^2\leq2C_0^2(D^2+r^2p^2)$, the mean value formula gives
\[
\abs{h_E-h_\star}
\leq C(d_E(t)+r\abs{p})(1+\abs{v}+\abs{p})
e^{-\kappa_1v^2-\kappa_2p^2}
\]
for some $\kappa_1,\kappa_2>0$. The contribution of $D^2$ is absorbed into the constant and that of $r^2p^2$ into $F_2$ for sufficiently small $r$. Hence $r_*\leq1$ is independent of $M$ and $D$. Integration against $1$ and $\abs{v}$ gives \eqref{eq:characteristic-moment-smallness}.

For two prescribed fields, the integrated Lipschitz bound is at most $C(1+r\abs{p})$. Gronwall's inequality gives
\begin{equation}
\label{eq:characteristic-field-difference}
\begin{aligned}
&\abs{Z_{E,p}(s;t,x,v)-Z_{\widetilde E,p}(s;t,x,v)}
\leq Ce^{Cr\abs{p}}
\int_0^t\norm{E(\tau)-\widetilde E(\tau)}_{L^\infty}
\,\dd\tau,\qquad 0\leq s\leq t,
\end{aligned}
\end{equation}
where spatial components are compared through lifts with identical terminal representatives. The mean value formula applied to \eqref{eq:prescribed-field-distribution} yields
\[
\begin{aligned}
\abs{h_E-h_{\widetilde E}}
\leq{}&C(1+\abs{v}+\abs{p})
e^{-\kappa_1v^2-\kappa_2p^2+Cr\abs{p}}
\int_0^t
\norm{E(s)-\widetilde E(s)}_{L^\infty}\,\dd s.
\end{aligned}
\]
Integration proves \eqref{eq:characteristic-moment-lipschitz}. Continuity of the flows and dominated convergence under the Gaussian majorants give continuity of the moments.
\end{proof}

Define the field reconstruction map
\begin{equation}
\label{eq:longitudinal-fixed-point-map}
\mathfrak T_A(E)(t)
=\partial_x^{-1}(\rho_E(t)-1)
-\int_0^t\overline{j_E}(s)\,\dd s.
\end{equation}

\begin{theorem}[Well-posedness under $L^2$-small potentials]
\label{thm:characteristic-well-posedness}
There exist $r_{\mathrm{wp}},C_T>0$ such that, for every $c\in\Uspace_0$ with $r(A)\leq r_{\mathrm{wp}}$, the longitudinal subsystem admits a unique characteristic solution $(h_A,E_A)$ on $[0,T]$. The distribution is nonnegative, preserves the invariants of \cref{prop:conditional-invariants}, and
\begin{align}
\sup_{t\in[0,T]}\norm{E_A(t)}_{W^{1,\infty}}
&\leq C_Tr(A),
\label{eq:field-well-posedness-estimate}\\
\sup_{t\in[0,T]}
\left(
\norm{\rho[h_A](t)-1}_{L^\infty}
+\norm{j_1[h_A](t)}_{L^\infty}
\right)
&\leq C_Tr(A).
\label{eq:moment-well-posedness-estimate}
\end{align}
The longitudinal equations hold distributionally, and the initial state $(h_\star,0)$ is attained continuously in the characteristic and field representations.
\end{theorem}

\begin{proof}
For $\omega>0$, equip $C([0,T];C(\T))$ with the norm $\norm{E}_\omega=\sup_{t\in[0,T]}e^{-\omega t}\norm{E(t)}_{L^\infty}$. For $R>0$, consider the complete metric subspace
\[
\mathfrak E_r=
\left\{
E\in C([0,T];C(\T)):
E(0)=0,\ \norm{E}_\omega\leq Rr,\
\sup_t\operatorname{Lip}_xE(t)\leq1
\right\}.
\]
For $E\in\mathfrak E_r$, $d_E(T)\leq Rr(e^{\omega T}-1)/\omega+r^2$. Assume temporarily that $r\leq r_*$ and this bound does not exceed one. Applying \cref{lem:characteristic-moment-estimates} with $M=D=2$ and boundedness of the zero-mean primitive give
\[
\begin{aligned}
\norm{\mathfrak T_A(E)}_\omega
&\leq C_T\left(r+\omega^{-1}\norm{E}_\omega\right),\\
\sup_t\norm{\partial_x\mathfrak T_A(E)(t)}_{L^\infty}
&\leq C_Tr\left(1+R\frac{e^{\omega T}-1}{\omega}\right),\\
\norm{\mathfrak T_A(E)-\mathfrak T_A(\widetilde E)}_\omega
&\leq\frac{C_T}{\omega}
\norm{E-\widetilde E}_\omega.
\end{aligned}
\]
Here $C_T$ is independent of $R$, $\omega$ and $r$. Choose $R\geq2C_T$, $\omega\geq2C_T$, and then $r_{\mathrm{wp}}\leq r_*$ sufficiently small that
\[
\begin{aligned}
Rr_{\mathrm{wp}}\frac{e^{\omega T}-1}{\omega}
+r_{\mathrm{wp}}^2&\leq1,\\
C_Tr_{\mathrm{wp}}
\left(1+R\frac{e^{\omega T}-1}{\omega}\right)&\leq1.
\end{aligned}
\]
Since $\mathfrak T_A(E)(0)=0$, Banach's fixed-point theorem gives a unique fixed point in $\mathfrak E_r$.

The characteristic distribution is nonnegative and preserves the conditional invariants. The bound $\sup_t\norm{E_A(t)}_{L^\infty}\leq Re^{\omega T}r$, \eqref{eq:characteristic-moment-smallness} and $\partial_xE_A=\rho[h_A]-1$ give \eqref{eq:field-well-posedness-estimate} and \eqref{eq:moment-well-posedness-estimate}.

The characteristic distribution solves \eqref{eq:canonical-vlasov} distributionally. Integration in $(v,p)$, justified by velocity cutoffs, Gaussian majorants and temporal integrability of the force, yields
\begin{equation}
\label{eq:canonical-continuity-equation}
\partial_t\rho[h_A]+\partial_xj_1[h_A]=0.
\end{equation}
Differentiating \eqref{eq:characteristic-field-reconstruction} gives
\[
\partial_tE_A
=-j_1[h_A]+\overline{j_1[h_A]}-\overline{j_1[h_A]}
=-j_1[h_A],
\qquad
\partial_xE_A=\rho[h_A]-1.
\]

For uniqueness in the full characteristic solution class, let $E_A,\widetilde E_A$ be two fixed points. Their spatial Lipschitz constants and integrated field amplitudes are bounded. Since $r_*$ is independent of these bounds, \eqref{eq:characteristic-moment-lipschitz} gives
\[
\norm{E_A(t)-\widetilde E_A(t)}_{L^\infty}
\leq C\int_0^t
\norm{E_A(s)-\widetilde E_A(s)}_{L^\infty}\,\dd s.
\]
Gronwall's inequality gives equality of the fields and hence of their characteristic distributions. Continuity of the representations ensures attainment of the initial state.
\end{proof}

\subsection{Uniform Gaussian regularity}
\label{subsec:gaussian-regularity}

Gauss's law provides spatial field regularity, while differentiated characteristics control the Gaussian-weighted kinetic norms.

\begin{lemma}[Differentiated characteristic estimates]
\label{lem:differentiated-characteristics}
Let $m\geq1$, $r\leq1$, and suppose that $E_A\in C([0,T];C^m(\T))$ with $\sup_t\norm{E_A(t)}_{W^{m,\infty}}\leq M_mr$. Set $Z_p^0(s;t,x,v)=(x+(s-t)v,v)$. There exist $C_m,D_m>0$ such that
\begin{equation}
\label{eq:differentiated-characteristic-estimate}
\abs{D_{x,v}^{\alpha}(Z_{E_A,p}-Z_p^0)}
\leq C_mr(1+\abs{p})^{D_m}e^{C_mr(1+\abs{p})}
\end{equation}
for every $\abs{\alpha}\leq m$, uniformly over $0\leq s\leq t\leq T$ and $(x,v,p)\in\T\times\R^2$. Spatial components are compared through lifts with identical terminal representatives.
\end{lemma}

\begin{proof}
Set $\mathcal F_p=\mathcal F_A[E_A](\cdot,\cdot,p)$. The field assumption and \eqref{eq:integrated-potential-estimates} give
\begin{equation}
\label{eq:integrated-differentiated-force}
\int_0^T\norm{\mathcal F_p(t)}_{W^{m,\infty}}\,\dt
\leq C_mr(1+\abs{p}).
\end{equation}
Direct integration gives $\abs{Z_{E_A,p}-Z_p^0}\leq Cr(1+\abs{p})$.

The spatial derivatives of the vector field through order $m$ are continuous in the phase variables for almost every time and have integrable uniform bounds. Differentiating the characteristic integral equations gives the Carath\'eodory variational equations, whose solutions are continuous in the terminal time and phase variables.

The difference between the perturbed and free Jacobians satisfies a linear variational equation with zero terminal data, coefficient
\[
\begin{pmatrix}
0&1\\
\partial_x\mathcal F_p&0
\end{pmatrix},
\]
evaluated along the perturbed flow, and forcing proportional to $\partial_x\mathcal F_p$ times the bounded free Jacobian. Gronwall's inequality gives \eqref{eq:differentiated-characteristic-estimate} at order one.

For $2\leq k\leq m$, the variational equation has the same principal coefficient. The Fa\`a di Bruno formula expresses its forcing as products of force derivatives of orders two through $k$ and flow derivatives of strictly lower orders. By induction and \eqref{eq:integrated-differentiated-force}, its time integral is bounded by $C_kr(1+\abs{p})^{D_k}e^{C_kr(1+\abs{p})}$: each product contains a force derivative supplying the factor $r$, and the remaining factors satisfy the lower-order bounds. The free derivatives of order $k\geq2$ vanish, so Gronwall's inequality closes the induction.
\end{proof}

\begin{theorem}[Uniform Gaussian regularity]
\label{thm:uniform-gaussian-regularity}
For every integer $m\geq0$ and $\lambda\in[1,2)$, there exist $r_{m,\lambda}\in(0,r_{\mathrm{wp}}]$ and $C_{m,\lambda,T}>0$ such that, whenever $r(A)\leq r_{m,\lambda}$, $h_A-h_\star\in C([0,T];X_\lambda^m)$, $E_A\in C([0,T];W^{m+1,\infty}(\T))$, and
\begin{equation}
\label{eq:uniform-gaussian-regularity}
\norm{h_A-h_\star}_{C([0,T];X_\lambda^m)}
+\norm{E_A}_{C([0,T];W^{m+1,\infty})}
\leq C_{m,\lambda,T}r(A).
\end{equation}
For every polynomial $P(v,p)$, $\mathcal M_P(h_A-h_\star)\in C([0,T];H^m(\T))$, with norm bounded by $C_{P,m,\lambda,T}r(A)$.
\end{theorem}

\begin{proof}
By \cref{thm:characteristic-well-posedness} and continuity of the density, $E_A\in C([0,T];C^1(\T))$ and $\sup_t\norm{E_A(t)}_{W^{1,\infty}}\leq Cr$. Moreover, \eqref{eq:backward-velocity-displacement} gives
\begin{equation}
\label{eq:gaussian-velocity-displacement}
\abs{V_{E_A,p}(0;t,x,v)-v}\leq Cr(1+\abs{p}).
\end{equation}
Suppose that, for some $k\geq1$, $E_A\in C([0,T];C^k(\T))$ and $\sup_t\norm{E_A(t)}_{W^{k,\infty}}\leq C_kr$. Combining \cref{lem:differentiated-characteristics}, the Gaussian derivative bounds from \cref{lem:characteristic-moment-estimates} and the chain rule gives
\begin{equation}
\label{eq:pointwise-gaussian-derivative-bound}
\begin{aligned}
\abs{D_{x,v}^{\alpha}(h_A-h_\star)}
\leq{}&C_{k,\epsilon}r(1+\abs{v}+\abs{p})^{L_k}
e^{-(1-\epsilon)a_1v^2-a_2p^2
+C_{k,\epsilon}r^2(1+p^2)+C_kr(1+\abs{p})},
\end{aligned}
\end{equation}
for $\abs{\alpha}\leq k$. Indeed, subtraction of the free expressions in the Fa\`a di Bruno formula leaves terms containing either a Gaussian derivative difference or a difference of flow derivatives, both supplying the factor $r$ by \eqref{eq:gaussian-velocity-displacement} and \eqref{eq:differentiated-characteristic-estimate}. For $k=0$, the same estimate follows directly from \eqref{eq:gaussian-velocity-displacement} and the mean value formula.

Fix $\lambda<2$ and choose $\epsilon>0$ and $r$ sufficiently small that
\[
2(1-\epsilon)>\lambda,\qquad
2C_{k,\epsilon}r^2<(2-\lambda)a_2,
\]
with uniform positive margins. The remaining Gaussian decay absorbs the polynomial and linear exponential factors. Squaring \eqref{eq:pointwise-gaussian-derivative-bound} and integrating against the weight of $X_\lambda^k$ give
\[
\sup_t\norm{h_A(t)-h_\star}_{X_\lambda^k}\leq Cr.
\]
The same majorant justifies differentiation under the velocity integral and gives $\sup_t\norm{\rho[h_A](t)-1}_{W^{k,\infty}}\leq Cr$. Gauss's law and the existing field bound yield $\sup_t\norm{E_A(t)}_{W^{k+1,\infty}}\leq Cr$.

Continuity of the differentiated flows and dominated convergence give $h_A-h_\star\in C([0,T];X_\lambda^k)$ and joint continuity of the density derivatives through order $k$. Gauss's law then gives $E_A\in C([0,T];C^{k+1}(\T))$. At $k=0$, these conclusions follow from the undifferentiated estimate, continuity of the flow and the field regularity already obtained. Taking the minimum of the finitely many smallness radii closes the induction and proves \eqref{eq:uniform-gaussian-regularity}. The moment estimate follows from \cref{lem:weighted-embeddings-moments}.
\end{proof}

\begin{remark}
\label{rem:regularity-smallness-radius}
The radius $r_{m,\lambda}$ may depend on the regularity order and Gaussian weight. The admissibility radius $r_0$ is fixed through low-order estimates and current coercivity; higher-order expansions may require smaller radii.
\end{remark}

\subsection{Homogeneous expansions and parity-dependent remainders}
\label{subsec:homogeneous-expansions}

Set $g_A=h_A-h_\star$ and $Y[A]=(g_A,E_A)$. The longitudinal linear operator is
\begin{equation}
\label{eq:longitudinal-linear-operator}
\mathscr L
\begin{pmatrix}g\\E\end{pmatrix}
=
\begin{pmatrix}
-v\partial_xg-E\partial_vh_\star\\
-\displaystyle\int_{\R^2}vg\,\dv\dpv
\end{pmatrix}.
\end{equation}
The free transport group
\begin{equation}
\label{eq:free-kinetic-transport}
(S_0(t)g)(x,v,p)=g(x-tv,v,p),
\qquad t\in\R,
\end{equation}
is unitary on $X_\lambda^0$. The identities $\partial_xS_0(t)=S_0(t)\partial_x$ and $\partial_vS_0(t)=S_0(t)(\partial_v-t\partial_x)$ give
\begin{equation}
\label{eq:free-transport-weighted-bound}
\norm{S_0(t)g}_{X_\lambda^m}
\leq C_m(1+\abs{t})^m\norm{g}_{X_\lambda^m}.
\end{equation}

\begin{lemma}[Longitudinal linear evolution]
\label{lem:longitudinal-linear-evolution}
For every integer $m\geq0$ and $\lambda\in[1,2)$, $\mathscr L$, realized on the domain of the generator of $\operatorname{diag}(S_0(t),I)$ in $\Hspace_\lambda^m$, generates a strongly continuous group $(S(t))_{t\in\R}$. For $Y^0\in\Hspace_\lambda^m$ and $F\in L^1(0,T;\Hspace_\lambda^m)$, the mild solution
\begin{equation}
\label{eq:linear-longitudinal-mild-solution}
Y(t)=S(t)Y^0+\int_0^tS(t-s)F(s)\,\dd s
\end{equation}
satisfies
\begin{equation}
\label{eq:linear-longitudinal-energy-estimate}
\norm{Y}_{C([0,T];\Hspace_\lambda^m)}
\leq C_{m,\lambda,T}
\left(
\norm{Y^0}_{\Hspace_\lambda^m}
+\norm{F}_{L^1(0,T;\Hspace_\lambda^m)}
\right).
\end{equation}
\end{lemma}

\begin{proof}
Density of smooth functions with compact velocity support and \eqref{eq:free-transport-weighted-bound} give strong continuity of the diagonal free group. Gaussian decay and \cref{lem:weighted-embeddings-moments} yield
\[
\norm{E\partial_vh_\star}_{X_\lambda^m}
\leq C\norm{E}_{H^m},\qquad
\left\|\int_{\R^2}vg\,\dv\dpv\right\|_{H^m}
\leq C\norm{g}_{X_\lambda^m}.
\]
The field coupling is bounded, so the bounded perturbation theorem \cite[Theorem III.1.3]{EngelNagel2000}, applied to both time directions, gives $S(t)$ and \eqref{eq:linear-longitudinal-energy-estimate}. The groups associated with different regularity indices and Gaussian weights agree on intersections of their state spaces by uniqueness of the free transport integral equations.
\end{proof}

Introduce the evolution space
\begin{equation}
\label{eq:evolution-space-notation}
\mathfrak X_\lambda^m=C([0,T];\Hspace_\lambda^m)
\end{equation}
with its supremum norm, and set
\[
(\mathscr I\phi)(t)
=\int_0^tS(t-s)
\begin{pmatrix}\phi(s)\\0\end{pmatrix}\,\dd s.
\]
For $Y=(g,E)$ and $\widetilde Y=(\widetilde g,\widetilde E)$, define
\begin{align}
\mathcal D_1(A)
&=-\mathscr I(p\partial_xA\,\partial_vh_\star),
\qquad
\mathcal D_2(A)
=\mathscr I(A\partial_xA\,\partial_vh_\star),
\label{eq:direct-homogeneous-responses}\\
\Tmap_1(A)Y
&=-\mathscr I(p\partial_xA\,\partial_vg),
\qquad
\Tmap_2(A)Y=\mathscr I(A\partial_xA\,\partial_vg),
\label{eq:potential-response-operators}\\
\Bmap(Y,\widetilde Y)
&=-\mathscr I(E\partial_v\widetilde g).
\label{eq:nonlinear-longitudinal-bilinear-operator}
\end{align}

\begin{lemma}[Nonlinear response estimates]
\label{lem:nonlinear-response-operator-estimates}
Let $m\geq0$ and $1\leq\lambda<\lambda'<2$. There exists $C>0$ such that, for $i=1,2$,
\begin{equation}
\label{eq:direct-response-estimates}
\norm{\mathcal D_i(A)}_{\mathfrak X_\lambda^m}
\leq Cr^i,
\end{equation}
and, for $Y,\widetilde Y\in\mathfrak X_{\lambda'}^{m+1}$,
\begin{equation}
\label{eq:response-operator-scale-estimates}
\begin{aligned}
\norm{\Tmap_i(A)Y}_{\mathfrak X_\lambda^m}
&\leq Cr^i\norm{Y}_{\mathfrak X_{\lambda'}^{m+1}},\\
\norm{\Bmap(Y,\widetilde Y)}_{\mathfrak X_\lambda^m}
&\leq C\norm{Y}_{\mathfrak X_{\lambda'}^{m+1}}
\norm{\widetilde Y}_{\mathfrak X_{\lambda'}^{m+1}}.
\end{aligned}
\end{equation}
The constants are independent of the temporal derivatives of $A$.
\end{lemma}

\begin{proof}
The direct estimates follow from Gaussian decay, \eqref{eq:integrated-potential-estimates} and \eqref{eq:linear-longitudinal-energy-estimate}. For the remaining terms, \cref{lem:weighted-embeddings-moments} and Leibniz's formula give
\[
\begin{aligned}
\norm{p\partial_xA\,\partial_vg}_{X_\lambda^m}
&\leq C\norm{\partial_xA}_{W^{m,\infty}}
\norm{g}_{X_{\lambda'}^{m+1}},\\
\norm{A\partial_xA\,\partial_vg}_{X_\lambda^m}
&\leq C\norm{A\partial_xA}_{W^{m,\infty}}
\norm{g}_{X_{\lambda'}^{m+1}},\\
\norm{E\partial_v\widetilde g}_{X_\lambda^m}
&\leq C\norm{E}_{H^{m+1}}
\norm{\widetilde g}_{X_{\lambda'}^{m+1}},
\end{aligned}
\]
where the last estimate uses $H^{m+1}(\T)\hookrightarrow W^{m,\infty}(\T)$. Time integration and \eqref{eq:linear-longitudinal-energy-estimate} yield \eqref{eq:response-operator-scale-estimates}.
\end{proof}
For sufficiently small $r$, the exact response satisfies
\begin{equation}
\label{eq:exact-nonlinear-integral-equation}
\begin{aligned}
Y[A]={}&\mathcal D_1(A)+\mathcal D_2(A)
+\Tmap_1(A)Y[A]
+\Tmap_2(A)Y[A]+\Bmap(Y[A],Y[A]).
\end{aligned}
\end{equation}
Indeed, for $\lambda<\lambda'<2$, \cref{thm:uniform-gaussian-regularity} gives $Y[A]\in\mathfrak X_{\lambda'}^{m+1}$, so the nonlinear sources belong to $L^1(0,T;\Hspace_\lambda^m)$ by the preceding lemma. The estimate $\norm{v\partial_xg_A}_{X_\lambda^m}\leq C\norm{g_A}_{X_{\lambda'}^{m+1}}$ and the identity
\[
S_0(t)g-g=-\int_0^t S_0(s)(v\partial_xg)\,ds
\]
ensure membership in the free generator domain and continuity of the linear terms in $\Hspace_\lambda^m$. The distributional equations give an $L^1(0,T;\Hspace_\lambda^m)$ time derivative. Variation of constants with zero initial perturbation yields \eqref{eq:exact-nonlinear-integral-equation}.

\begin{definition}[Homogeneous response coefficients]
\label{def:homogeneous-response-coefficients}
For $c\in\Uspace_0$, define $Y_n[A]=(h_n[A],E_n[A])$ recursively by
\begin{equation}
\label{eq:first-two-homogeneous-coefficients}
\begin{aligned}
Y_1[A]&=\mathcal D_1(A),\\
Y_2[A]&=\mathcal D_2(A)+\Tmap_1(A)Y_1[A]
+\Bmap(Y_1[A],Y_1[A]),
\end{aligned}
\end{equation}
and, for $n\geq3$,
\begin{equation}
\label{eq:general-homogeneous-coefficients}
Y_n[A]=\Tmap_1(A)Y_{n-1}[A]
+\Tmap_2(A)Y_{n-2}[A]
+\sum_{\substack{i+j=n\\i,j\geq1}}
\Bmap(Y_i[A],Y_j[A]).
\end{equation}
Here $E_n[A]$ denotes the homogeneous longitudinal electric coefficient of order $n$.
\end{definition}

Equivalently, setting $h_0=h_\star$ and $h_{-1}=h_{-2}=0$, the coefficients satisfy
\begin{subequations}
\label{eq:homogeneous-variation-system}
\begin{align}
(\partial_t+v\partial_x)h_n
={}&-E_n\partial_vh_\star
-p\partial_xA\,\partial_vh_{n-1}
+A\partial_xA\,\partial_vh_{n-2}
-\sum_{i=1}^{n-1}E_i\partial_vh_{n-i},
\label{eq:homogeneous-kinetic-equation}\\
\partial_tE_n
={}&-\int_{\R^2}vh_n\,\dv\dpv,
\label{eq:homogeneous-field-equation}\\
h_n(0)={}&0,\qquad E_n(0)=0,\qquad n\geq1,
\label{eq:homogeneous-initial-conditions}
\end{align}
\end{subequations}
where the sum is empty for $n=1$.

\begin{proposition}[Homogeneous coefficient properties]
\label{prop:homogeneous-coefficient-properties}
For every $n\geq1$, $m\geq0$ and $\lambda\in[1,2)$, $Y_n[A]$ is well defined in $\mathfrak X_\lambda^m$ for all $c\in\Uspace_0$ and satisfies
\begin{align}
\norm{Y_n[A]}_{\mathfrak X_\lambda^m}
&\leq C_{n,m,\lambda,T}r(A)^n,
\label{eq:homogeneous-coefficient-bound}\\
Y_n[\varepsilon A]&=\varepsilon^nY_n[A],
\qquad \varepsilon\in\R.
\label{eq:homogeneous-scaling}
\end{align}
Moreover, for every $R>0$,
\begin{equation}
\label{eq:homogeneous-coefficient-continuity}
\norm{Y_n[A]-Y_n[\widetilde A]}_{\mathfrak X_\lambda^m}
\leq C_{n,m,\lambda,T,R}
\norm{c-\widetilde c}_{L^2(0,T;\R^d)}
\end{equation}
whenever $A=\bm b^\top c$, $\widetilde A=\bm b^\top\widetilde c$ and $\norm{c}_{L^2},\norm{\widetilde c}_{L^2}\leq R$. The coefficients satisfy the Gauss constraint
\begin{equation}
\label{eq:homogeneous-gauss-constraint}
\partial_xE_n=\int_{\R^2}h_n\,\dv\dpv,
\qquad n\geq1.
\end{equation}
\end{proposition}

\begin{proof}
Existence and bounds for $n=1,2$ follow from \eqref{eq:first-two-homogeneous-coefficients} and \cref{lem:nonlinear-response-operator-estimates}. Suppose the bounds hold at all lower orders for every finite regularity index and Gaussian weight less than two. Fix $\lambda<\lambda'<2$ and apply \eqref{eq:response-operator-scale-estimates} to \eqref{eq:general-homogeneous-coefficients}, estimating lower-order coefficients in $\mathfrak X_{\lambda'}^{m+1}$. Each term is bounded by $Cr^n$, its degree being $n-1+1$, $n-2+2$, or $i+j=n$. Induction gives \eqref{eq:homogeneous-coefficient-bound} without a smallness restriction on $r$. Homogeneity follows from the degrees of $\mathcal D_i,\Tmap_i$ and bilinearity of $\Bmap$.

The linear potential terms are continuous from $L^2(0,T;\R^d)$ into $L^1(0,T;W^{m,\infty})$. The identity
\[
A\partial_xA-\widetilde A\partial_x\widetilde A
=(A-\widetilde A)\partial_xA
+\widetilde A\partial_x(A-\widetilde A)
\]
and Cauchy--Schwarz give, on the indicated $L^2$ ball,
\begin{equation}
\label{eq:quadratic-potential-difference}
\norm{A\partial_xA-\widetilde A\partial_x\widetilde A}
_{L^1(0,T;W^{m,\infty})}
\leq C_R\norm{c-\widetilde c}_{L^2}.
\end{equation}
The direct and potential-dependent response operators are therefore locally Lipschitz in $c$ between the spaces of \cref{lem:nonlinear-response-operator-estimates}. Subtracting the recursions at $A$ and $\widetilde A$ and applying the scale estimates to the bilinear differences prove \eqref{eq:homogeneous-coefficient-continuity} by induction.

All force terms in \eqref{eq:homogeneous-kinetic-equation} are velocity derivatives with coefficients independent of $v$. Integration in $(v,p)$ and \eqref{eq:homogeneous-field-equation} give
\[
\partial_t\left(
\partial_xE_n-\int_{\R^2}h_n\,\dv\dpv
\right)=0.
\]
Gaussian regularity justifies the velocity integration, and the zero initial data give \eqref{eq:homogeneous-gauss-constraint}.
\end{proof}

\begin{theorem}[Uniform finite-order nonlinear expansion]
\label{thm:uniform-nonlinear-expansion}
For every integer $J\geq1$, $m\geq0$ and $\lambda\in[1,2)$, there exist $r^{\mathrm{exp}}_{J,m,\lambda}\in(0,r_{\mathrm{wp}}]$ and $C_{J,m,\lambda,T}>0$ such that, whenever $r(A)\leq r^{\mathrm{exp}}_{J,m,\lambda}$,
\begin{align}
Y[A]&=\sum_{n=1}^JY_n[A]+\mathcal R_J[A],
\label{eq:nonlinear-response-expansion}\\
\norm{\mathcal R_J[A]}_{\mathfrak X_\lambda^m}
&\leq C_{J,m,\lambda,T}r(A)^{J+1}.
\label{eq:uniform-nonlinear-remainder}
\end{align}
The estimate is uniform over the indicated $L^2$ ball and independent of the temporal derivatives of $A$.
\end{theorem}

\begin{proof}
Set $\Sigma_J=\sum_{n=1}^JY_n[A]$, $\Sigma_0=0$, and $\mathcal R_J=Y[A]-\Sigma_J$. The order-zero estimate follows from \eqref{eq:uniform-gaussian-regularity}.

Assume that the remainder estimate holds at order $J-1$ for every finite regularity index and Gaussian weight less than two. Fix $\lambda<\lambda'<2$ and define
\[
\mathcal N_A(Y)=\Tmap_1(A)Y+\Tmap_2(A)Y+\Bmap(Y,Y).
\]
Set $Y=Y[A]$ and $\Sigma=\Sigma_{J-1}$. The exact integral equation gives
\begin{equation}
\label{eq:remainder-decomposition}
\begin{aligned}
\mathcal R_J
={}&\mathcal N_A(Y)-\mathcal N_A(\Sigma)
+\mathcal D_1(A)+\mathcal D_2(A)
+\mathcal N_A(\Sigma)-\Sigma_J.
\end{aligned}
\end{equation}
The difference $\mathcal N_A(Y)-\mathcal N_A(\Sigma)$ equals
\[
\Tmap_1(A)\mathcal R_{J-1}
+\Tmap_2(A)\mathcal R_{J-1}
+\Bmap(\mathcal R_{J-1},Y)
+\Bmap(\Sigma,\mathcal R_{J-1}).
\]
The induction hypothesis, Gaussian regularity and homogeneous coefficient bounds give, in $\mathfrak X_{\lambda'}^{m+1}$,
\[
\norm{\mathcal R_{J-1}}\leq Cr^J,\qquad
\norm{Y}+\norm{\Sigma}\leq Cr
\]
for sufficiently small $r\leq1$. Consequently, \eqref{eq:response-operator-scale-estimates} yields
\begin{equation}
\label{eq:remainder-nonlinear-difference}
\norm{\mathcal N_A(Y)-\mathcal N_A(\Sigma)}
_{\mathfrak X_\lambda^m}
\leq Cr^{J+1}.
\end{equation}
By the recursions, the terms of degree at most $J$ in $\mathcal D_1(A)+\mathcal D_2(A)+\mathcal N_A(\Sigma)$ coincide with $\Sigma_J$. The remaining terms have degree at least $J+1$, so \cref{lem:nonlinear-response-operator-estimates,prop:homogeneous-coefficient-properties} give
\begin{equation}
\label{eq:remainder-high-order-terms}
\norm{\mathcal D_1(A)+\mathcal D_2(A)
+\mathcal N_A(\Sigma)-\Sigma_J}_{\mathfrak X_\lambda^m}
\leq Cr^{J+1}.
\end{equation}
Combining these estimates closes the induction, which requires only finitely many stronger weights, derivative orders and smallness radii for each fixed $J$.
\end{proof}

The expansion holds at every fixed finite order; no analyticity of the nonlinear response is assumed.

\begin{proposition}[Canonical reflection and parity]
\label{prop:canonical-response-parity}
For $r(A)\leq r_{\mathrm{wp}}$,
\begin{equation}
\label{eq:exact-nonlinear-reflection}
h_{-A}=\mathscr Ph_A,\qquad E_{-A}=E_A.
\end{equation}
For every $c\in\Uspace_0$ and $n\geq1$,
\begin{align}
\mathscr Ph_n[A]&=(-1)^nh_n[A],
\label{eq:homogeneous-kinetic-parity}\\
E_{2j+1}[A]&=0,\qquad j\geq0.
\label{eq:odd-electric-coefficients}
\end{align}
In particular,
\begin{equation}
\label{eq:hermite-coefficient-selection}
\Pi_kh_n[A]=0
\qquad\text{if }k+n\text{ is odd}.
\end{equation}
\end{proposition}

\begin{proof}
The identity $\mathcal F_{-A}[E](t,x,p)=\mathcal F_A[E](t,x,-p)$ and invariance of the equilibrium, density and longitudinal current under reflection show that $(\mathscr Ph_A,E_A)$ is the characteristic solution for $-A$. Uniqueness gives \eqref{eq:exact-nonlinear-reflection}.

The involution $\mathscr J(g,E)=(\mathscr Pg,E)$ commutes with $S(t)$ and satisfies
$\mathscr J\mathcal D_i(A)=\mathcal D_i(-A)$,
$\mathscr J\Tmap_i(A)Y=\Tmap_i(-A)\mathscr JY$ and
$\mathscr J\Bmap(Y,\widetilde Y)=\Bmap(\mathscr JY,\mathscr J\widetilde Y)$.
The recursions and \eqref{eq:homogeneous-scaling} yield $\mathscr JY_n[A]=Y_n[-A]=(-1)^nY_n[A]$. Its components give \eqref{eq:homogeneous-kinetic-parity} and \eqref{eq:odd-electric-coefficients}, while \eqref{eq:hermite-parity} yields the Hermite selection rule.
\end{proof}

Define the linear and quadratic terminal maps
\begin{equation}
\label{eq:linear-quadratic-terminal-maps}
\Lmap_T(A)=h_1[A](T),\qquad
\Qmap_{0,T}(A)=
\begin{pmatrix}
\Pi_0h_2[A](T)\\
E_2[A](T)
\end{pmatrix}.
\end{equation}
The first is linear and continuous into $X$, the second continuous and homogeneous quadratic into $\Hspace_{\mathrm L}$. For analytical potentials of sufficiently small amplitude, the terminal observables \eqref{eq:longitudinal-terminal-observable}--\eqref{eq:full-odd-terminal-observable} retain their definitions.

\begin{corollary}[Parity-dependent and terminal remainder estimates]
\label{cor:parity-dependent-remainders}
\label{cor:uniform-terminal-response-estimates}
For every integer $K\geq0$, $m\geq0$ and $\lambda\in[1,2)$, there exist $r^{\mathrm{par}}_{K,m,\lambda}>0$ and $C_{K,m,\lambda,T}>0$ such that, whenever $r(A)\leq r^{\mathrm{par}}_{K,m,\lambda}$,
\begin{align}
\left\|h_A^{\mathrm o}-\sum_{j=0}^Kh_{2j+1}[A]
\right\|_{C([0,T];X_\lambda^m)}
&\leq C_{K,m,\lambda,T}r^{2K+3},
\label{eq:odd-expansion-remainder}\\
\left\|h_A^{\mathrm e}-h_\star-\sum_{j=1}^Kh_{2j}[A]
\right\|_{C([0,T];X_\lambda^m)}
+\left\|E_A-\sum_{j=1}^KE_{2j}[A]
\right\|_{C([0,T];H^m)}
&\leq C_{K,m,\lambda,T}r^{2K+2},
\label{eq:even-expansion-remainder}
\end{align}
where the sums in \eqref{eq:even-expansion-remainder} are empty for $K=0$.

In particular, there exist $r_{\mathrm{low}},C>0$ such that, for $r(A)\leq r_{\mathrm{low}}$,
\begin{align}
\norm{h_A^{\mathrm o}-h_1[A]}_{C([0,T];X)}
&\leq Cr^3,
\label{eq:low-order-odd-estimate}\\
\norm{h_A^{\mathrm e}-h_\star}_{C([0,T];X)}
+\norm{E_A}_{C([0,T];L^2)}
&\leq Cr^2,
\label{eq:low-order-even-estimate}\\
\norm{h_A^{\mathrm e}-h_\star-h_2[A]}_{C([0,T];X)}
+\norm{E_A-E_2[A]}_{C([0,T];L^2)}
&\leq Cr^4.
\label{eq:quadratic-even-remainder}
\end{align}
The terminal responses consequently satisfy
\begin{align}
\norm{\Zmap_0(A)-\Qmap_{0,T}(A)}_{\Hspace_{\mathrm L}}
&\leq Cr^4,
\label{eq:terminal-longitudinal-quadratic-estimate}\\
\norm{\Zmap_1(A)-\Pi_1\Lmap_T(A)}_{X_{\mathrm L}}
&\leq Cr^3,
\label{eq:terminal-first-odd-linear-estimate}\\
\norm{\Zmap_{\mathrm o}(A)-\Lmap_T(A)}_X
&\leq Cr^3,
\label{eq:terminal-full-odd-linear-estimate}\\
\norm{\Zmap_0(A)}_{\Hspace_{\mathrm L}}
&\leq Cr^2.
\label{eq:terminal-longitudinal-amplitude-bound}
\end{align}
\end{corollary}

\begin{proof}
Reflection is an isometry on $X_\lambda^m$, so the even and odd projections are contractions. Applying \cref{thm:uniform-nonlinear-expansion} at orders $2K+2$ and $2K+1$, respectively, together with \cref{prop:canonical-response-parity}, gives \eqref{eq:odd-expansion-remainder} and \eqref{eq:even-expansion-remainder}. One may take
\[
r^{\mathrm{par}}_{K,m,\lambda}
=\min\left\{
r^{\mathrm{exp}}_{2K+1,m,\lambda},
r^{\mathrm{exp}}_{2K+2,m,\lambda}
\right\}.
\]
Taking $m=0$, $\lambda=1$ and $K=0,1$, and recalling the equivalence between $X$ and $X_1^0$, gives \eqref{eq:low-order-odd-estimate}--\eqref{eq:quadratic-even-remainder} on a common smallness ball.

Since $\Pi_0$ annihilates odd functions and $\Pi_1$ annihilates even functions, terminal evaluation and \eqref{eq:hermite-projection-contraction} give the first three terminal estimates. The homogeneous coefficient bound \eqref{eq:homogeneous-coefficient-bound} at $n=2$ and \eqref{eq:terminal-longitudinal-quadratic-estimate} yield \eqref{eq:terminal-longitudinal-amplitude-bound}.
\end{proof}

\section{Linearized Accessibility and Sharp Spectral Estimates}
\label{sec:linear-accessibility}

We establish terminal injectivity and compactness of the first homogeneous response and quantify the temporal regularity required for its suppression. Throughout this section, the assumptions of \cref{subsec:functional-setting} hold and $A=\bm b^\top c$ with $c\in\Uspace_0$.

\subsection{First-order dynamics and terminal injectivity}
\label{subsec:terminal-injectivity}

The linear longitudinal--transverse decoupling observed in \cite{CrouseillesEtAl2026} is reflected here in the first homogeneous response. We examine its consequences for terminal injectivity in the prescribed potential geometry.

For a periodic function $g$, set
\begin{equation}
\label{eq:spatial-fourier-convention}
\widehat g_k=\frac{1}{2\pi}
\int_{\T}g(x)e^{-ikx}\,\dx,\qquad k\in\Z.
\end{equation}
Define the active spatial frequencies and maximal frequency by
\begin{equation}
\label{eq:active-spatial-frequencies}
\mathcal I_b=
\{k\in\Z\setminus\{0\}:
\widehat b_{j,k}\neq0\text{ for some }j\},
\qquad
K_b=\max_{k\in\mathcal I_b}\abs{k}.
\end{equation}
The set $\mathcal I_b$ is finite, nonempty and symmetric. Write $A_k(t)=\sum_{j=1}^d\widehat b_{j,k}c_j(t)$.

\begin{theorem}[First-order factorization and terminal injectivity]
\label{prop:first-order-factorization}
\label{thm:linear-terminal-injectivity}
For every $c\in\Uspace_0$,
\begin{equation}
\label{eq:first-order-factorization}
h_1[A]=pF_2(p)q_1[A],\qquad E_1[A]=0,
\end{equation}
where $q_1[A]$ satisfies
\begin{equation}
\label{eq:reduced-first-order-dynamics}
(\partial_t+v\partial_x)q_1
=-F_1'(v)\partial_xA,\qquad q_1(0)=0.
\end{equation}
Its characteristic and Fourier representations are
\begin{align}
q_1[A](t,x,v)
&=-F_1'(v)\int_0^t
\partial_xA(s,x-v(t-s))\,\dd s,
\label{eq:first-order-characteristic-representation}\\
\widehat q_{1,k}(t,v)
&=-ikF_1'(v)\int_0^t
e^{-ikv(t-s)}A_k(s)\,\dd s,
\qquad k\in\mathcal I_b,
\label{eq:first-order-fourier-representation}
\end{align}
with $\widehat q_{1,k}=0$ for $k\notin\mathcal I_b$. Moreover,
\begin{align}
\Pi_1h_1[A]&=\sigma_2q_1[A],
\qquad \Pi_nh_1[A]=0,\quad n\neq1,
\label{eq:first-order-hermite-selection}\\
\norm{h_1[A](t)}_X
&=\norm{\Pi_1h_1[A](t)}_{X_{\mathrm L}}
=\sigma_2\norm{q_1[A](t)}_{X_{\mathrm L}}.
\label{eq:first-order-norm-identity}
\end{align}
The terminal map $\Lmap_T$ in \eqref{eq:linear-quadratic-terminal-maps} is bounded and injective through the parametrization $A=\bm b^\top c$:
\begin{equation}
\label{eq:terminal-injectivity}
\Pi_1\Lmap_T(A)=0
\quad\Longleftrightarrow\quad
\Lmap_T(A)=0
\quad\Longleftrightarrow\quad c=0.
\end{equation}
\end{theorem}

\begin{proof}
By \cref{prop:canonical-response-parity}, $E_1[A]=0$. The first homogeneous kinetic equation becomes
\begin{equation}
\label{eq:first-order-kinetic-dynamics}
(\partial_t+v\partial_x)h_1
=-pF_2(p)F_1'(v)\partial_xA,\qquad h_1(0)=0.
\end{equation}
Free transport gives \eqref{eq:first-order-factorization}--\eqref{eq:first-order-characteristic-representation}, and spatial Fourier transformation yields \eqref{eq:first-order-fourier-representation}. Since $p=\sigma_2H_1(p)$, the Hermite identities follow from orthonormality and \eqref{eq:hermite-parseval}.

Boundedness of $\Lmap_T$ follows from \cref{prop:homogeneous-coefficient-properties}. If $\Lmap_T(A)=0$, then \eqref{eq:first-order-norm-identity} and \eqref{eq:first-order-fourier-representation} give
\[
F_1'(v)\int_0^T e^{-ikv(T-s)}A_k(s)\,\dd s=0
\]
for every $k\in\mathcal I_b$ and almost every $v$. Since $F_1'(v)=-vF_1(v)/\sigma_1^2$ vanishes only at $v=0$, the substitution $\xi=kv$ yields
\[
\int_0^T e^{i\xi s}A_k(s)\,\dd s=0
\quad\text{for a.e. }\xi\in\R.
\]
Fourier injectivity applied to the zero extension of $A_k$ gives $A_k=0$. The zero-mean condition and linear independence of the spatial profiles imply $A=0$ and $c=0$. The remaining implications in \eqref{eq:terminal-injectivity} follow from linearity and \eqref{eq:first-order-norm-identity}.
\end{proof}

\begin{remark}
\label{rem:zero-mean-injectivity}
Spatially homogeneous potentials are invisible in \eqref{eq:reduced-first-order-dynamics}. The zero-mean condition in \cref{ass:potential-geometry} removes this kernel.
\end{remark}

\subsection{Compactness of intermediate kinetic responses}
\label{subsec:kinetic-compactness}

For integers $m\geq0$ and $\lambda\in[1,2)$, define
\begin{equation}
\label{eq:reduced-weighted-kinetic-space}
\begin{aligned}
X_{\mathrm L,\lambda}^m
&=\{q\in L_{\mathrm{loc}}^2(\T\times\R):
\norm{q}_{X_{\mathrm L,\lambda}^m}<\infty\},\\
\norm{q}_{X_{\mathrm L,\lambda}^m}^2
&=\sum_{i+j\leq m}
\int_{\T\times\R}
\abs{\partial_x^i\partial_v^jq}^2
e^{\lambda a_1v^2}\,\dx\dv.
\end{aligned}
\end{equation}
The derivatives are distributional, and $X_{\mathrm L,1}^0=X_{\mathrm L}$ with equivalent norms.

\begin{theorem}[Compactness and terminal invisibility]
\label{thm:compact-intermediate-response}
\label{cor:terminal-invisibility-intermediate-response}
For every integer $m\geq0$ and $\lambda\in[1,2)$, the linear maps
\begin{align}
\mathscr R_{m,\lambda}:\Uspace_0
&\longrightarrow C([0,T];X_{\mathrm L,\lambda}^m),
\qquad c\longmapsto q_1[\bm b^\top c],
\label{eq:compact-reduced-response-map}\\
\mathscr H_{m,\lambda}:\Uspace_0
&\longrightarrow C([0,T];X_\lambda^m),
\qquad c\longmapsto h_1[\bm b^\top c],
\label{eq:compact-full-response-map}
\end{align}
are compact. In particular, if $c_n\rightharpoonup c$ in $\Uspace_0$, then
\begin{equation}
\label{eq:strong-intermediate-response-convergence}
\begin{aligned}
q_1[A_n]&\longrightarrow q_1[A]
\quad\text{in }C([0,T];X_{\mathrm L,\lambda}^m),\\
h_1[A_n]&\longrightarrow h_1[A]
\quad\text{in }C([0,T];X_\lambda^m),
\end{aligned}
\end{equation}
where $A_n=\bm b^\top c_n$ and $A=\bm b^\top c$.

For every bounded sequence $(c_n)$ in $\Uspace_0$, the conditions
\begin{align}
\norm{\Lmap_T(A_n)}_X&\longrightarrow0,
\label{eq:linear-terminal-invisibility}\\
c_n&\rightharpoonup0\quad\text{in }\Uspace_0
\label{eq:invisible-sequence-weak-convergence}
\end{align}
are equivalent. Under either condition,
\begin{equation}
\label{eq:invisible-sequence-intermediate-convergence}
\begin{aligned}
q_1[A_n]&\longrightarrow0
\quad\text{in }C([0,T];X_{\mathrm L,\lambda}^m),\\
h_1[A_n]&\longrightarrow0
\quad\text{in }C([0,T];X_\lambda^m),
\end{aligned}
\end{equation}
and
\begin{equation}
\label{eq:invisible-velocity-derivative-convergence}
\partial_vq_1[A_n]\longrightarrow0
\quad\text{in }C([0,T];X_{\mathrm L,\lambda}^m).
\end{equation}
\end{theorem}

\begin{proof}
Fix $k\in\mathcal I_b$ and let $V_\lambda^m$ be the complex weighted velocity space with norm
\[
\norm{g}_{V_\lambda^m}^2
=\sum_{j=0}^m\int_{\R}
\abs{\partial_v^jg(v)}^2e^{\lambda a_1v^2}\,\dv.
\]
Set $G_k(\tau,v)=-ikF_1'(v)e^{-ikv\tau}$, $\tau\in[0,T]$. Gaussian decay and $\lambda<2$ give
\begin{equation}
\label{eq:velocity-kernel-continuity}
G_k\in C([0,T];V_\lambda^m),
\qquad
\sup_{\tau\in[0,T]}\norm{G_k(\tau)}_{V_\lambda^m}<\infty.
\end{equation}
Define
\[
G_{k,t}(s)=
\begin{cases}
G_k(t-s),&0\leq s\leq t,\\
0,&t<s\leq T,
\end{cases}
\qquad
\mathcal K_{k,t}a=\int_0^T G_{k,t}(s)a(s)\,\dd s.
\]
By \eqref{eq:first-order-fourier-representation}, $\widehat q_{1,k}(t)=\mathcal K_{k,t}A_k$. Since $G_{k,t}\in L^2(0,T;V_\lambda^m)$, the operator $\mathcal K_{k,t}:L^2(0,T;\C)\to V_\lambda^m$ is Hilbert--Schmidt and hence compact. Moreover,
\[
\norm{\mathcal K_{k,t}-\mathcal K_{k,t'}}
_{\mathcal L(L^2(0,T;\C),V_\lambda^m)}
\leq
\norm{G_{k,t}-G_{k,t'}}_{L^2(0,T;V_\lambda^m)}
\longrightarrow0
\]
as $t'\to t$: uniform continuity of $G_k$ controls the common integration interval, while the remaining contribution is bounded by $C\abs{t-t'}^{1/2}$. The trajectories associated with bounded subsets of $L^2(0,T;\C)$ are therefore equicontinuous and pointwise relatively compact. The vector-valued Arzel\`a--Ascoli theorem gives relative compactness in $C([0,T];V_\lambda^m)$.

Since $\mathcal I_b$ is finite and spatial differentiation acts by multiplication by $ik$, summation over the active modes proves compactness of $\mathscr R_{m,\lambda}$. The bounded map $q\mapsto pF_2(p)q$ from $X_{\mathrm L,\lambda}^m$ into $X_\lambda^m$ and \eqref{eq:first-order-factorization} give compactness of $\mathscr H_{m,\lambda}$. Compactness and linearity yield \eqref{eq:strong-intermediate-response-convergence}.

Suppose that $(c_n)$ is bounded and \eqref{eq:linear-terminal-invisibility} holds. Every subsequence admits a weakly convergent further subsequence, whose limit $c$ satisfies $\Lmap_T(\bm b^\top c)=0$ by bounded linearity. Injectivity from \cref{thm:linear-terminal-injectivity} gives $c=0$, so the full sequence converges weakly to zero. Conversely, weak convergence to zero implies \eqref{eq:invisible-sequence-intermediate-convergence} by compactness, and hence \eqref{eq:linear-terminal-invisibility} by terminal evaluation. Applying the reduced convergence at order $m+1$ gives \eqref{eq:invisible-velocity-derivative-convergence}.
\end{proof}

The compact, injective terminal map on the infinite-dimensional space $\Uspace_0$ is not bounded below in the $L^2$ potential norm.

\subsection{Sharp Gaussian-weighted Fourier estimates}
\label{subsec:spectral-estimates}

We quantify terminal injectivity under a temporal regularity constraint. For $a\in L^2(0,T;\C)$ and $\gamma>0$, define
\begin{align}
\mathscr F_Ta(\xi)
&=\int_0^T e^{i\xi t}a(t)\,\dd t,
\label{eq:temporal-fourier-transform}\\
(\mathscr F_{\gamma,T}a)(\xi)
&=\xi e^{-\gamma\xi^2/2}\mathscr F_Ta(\xi),
\qquad \xi\in\R.
\label{eq:gaussian-weighted-fourier-operator}
\end{align}

\begin{lemma}[Gaussian-weighted terminal norm]
\label{lem:gaussian-fourier-identity}
For every $k\in\mathcal I_b$, set
\begin{equation}
\label{eq:mode-gaussian-weight}
\gamma_k=(2\sigma_1^2k^2)^{-1}.
\end{equation}
Then
\begin{align}
\int_{\R}
\frac{\abs{\widehat q_{1,k}(T,v)}^2}{F_1(v)}\,\dv
&=
\frac{\norm{\mathscr F_{\gamma_k,T}A_k}_{L^2(\R)}^2}
{\sqrt{2\pi}\sigma_1^5\abs{k}},
\label{eq:mode-gaussian-fourier-identity}\\
\norm{\Lmap_T(A)}_X^2
&=2\pi\sigma_2^2
\sum_{k\in\mathcal I_b}
\frac{\norm{\mathscr F_{\gamma_k,T}A_k}_{L^2(\R)}^2}
{\sqrt{2\pi}\sigma_1^5\abs{k}}.
\label{eq:full-gaussian-fourier-identity}
\end{align}
\end{lemma}

\begin{proof}
By \eqref{eq:first-order-fourier-representation}, $\widehat q_{1,k}(T,v)=-ikF_1'(v)e^{-ikvT}\mathscr F_TA_k(kv)$. Since $F_1'=-vF_1/\sigma_1^2$,
\[
\int_{\R}
\frac{\abs{\widehat q_{1,k}(T,v)}^2}{F_1(v)}\,\dv
=\frac{k^2}{\sigma_1^4}
\int_{\R}v^2F_1(v)\abs{\mathscr F_TA_k(kv)}^2\,\dv.
\]
Substitution of the Gaussian density and $\xi=kv$ give \eqref{eq:mode-gaussian-fourier-identity}. Spatial Parseval and \eqref{eq:first-order-norm-identity} yield \eqref{eq:full-gaussian-fourier-identity}.
\end{proof}

\begin{lemma}[Conditional Gaussian-weighted Fourier estimate]
\label{lem:conditional-gaussian-fourier-estimate}
Let $\gamma,T>0$. There exist $c_0,C_0>0$ such that every nonzero $a\in H^1(0,T;\C)$ satisfies
\begin{equation}
\label{eq:gaussian-fourier-H1-lower-bound}
\norm{\mathscr F_{\gamma,T}a}_{L^2(\R)}
\geq c_0\norm{a}_{L^2(0,T)}
e^{-C_0(1+D_a)\log(2+D_a)},
\end{equation}
where
\begin{equation}
\label{eq:first-derivative-ratio}
D_a=\frac{\norm{a'}_{L^2(0,T)}}{\norm{a}_{L^2(0,T)}}.
\end{equation}
In particular, for nonzero $a\in H_0^2(0,T;\C)$,
\begin{equation}
\label{eq:gaussian-fourier-H2-lower-bound}
\norm{\mathscr F_{\gamma,T}a}_{L^2(\R)}
\geq c_0\norm{a}_{L^2(0,T)}
e^{-C_0(1+\sqrt{R_a})\log(2+\sqrt{R_a})},
\end{equation}
with
\begin{equation}
\label{eq:second-derivative-ratio}
R_a=\frac{\norm{a''}_{L^2(0,T)}}{\norm{a}_{L^2(0,T)}}.
\end{equation}
\end{lemma}

\begin{proof}
The truncated Fourier estimate of \cite{LedermanSteinerberger2017} implies, after taking square roots and adjusting the constants, that every nonzero real-valued $g\in H^1(-1,1)$ satisfies
\begin{equation}
\label{eq:truncated-fourier-reference-estimate}
\left\|\int_{-1}^1e^{i\omega s}g(s)\,\dd s
\right\|_{L^2(-1,1)}
\geq c\norm{g}_{L^2(-1,1)}
e^{-C(1+D_g)\log(2+D_g)},
\end{equation}
where $D_g=\norm{g'}/\norm{g}$ and both norms are taken in $L^2(-1,1)$.

For complex-valued $g=g_{\mathrm R}+ig_{\mathrm I}$, denote by $\widehat g$ the Fourier transform of its zero extension to $\R$. Hermitian symmetry of the transforms of the real components gives
\[
\norm{\widehat g}_{L^2(-1,1)}^2
=\norm{\widehat g_{\mathrm R}}_{L^2(-1,1)}^2
+\norm{\widehat g_{\mathrm I}}_{L^2(-1,1)}^2.
\]
One component $g_\sharp$ satisfies $\norm{g_\sharp}\geq\norm{g}/\sqrt2$ and $D_{g_\sharp}\leq\sqrt2D_g$. Applying \eqref{eq:truncated-fourier-reference-estimate} to this component proves its complex-valued extension with adjusted constants.

Fix $\xi_0>2/T$ and let $I=[\xi_0-2/T,\xi_0+2/T]$. Since $m_{\gamma,I}=\min_{\xi\in I}\xi^2e^{-\gamma\xi^2}>0$,
\begin{equation}
\label{eq:weighted-fourier-away-from-origin}
\norm{\mathscr F_{\gamma,T}a}_{L^2(\R)}
\geq\sqrt{m_{\gamma,I}}\,
\norm{\mathscr F_Ta}_{L^2(I)}.
\end{equation}
For $s\in[-1,1]$, set $g(s)=e^{i\xi_0T(s+1)/2}a(T(s+1)/2)$. Then
\[
\begin{aligned}
\mathscr F_Ta\left(\xi_0+\frac{2\omega}{T}\right)
&=\frac T2e^{i\omega}
\int_{-1}^1e^{i\omega s}g(s)\,\dd s,\\
\norm{g}_{L^2(-1,1)}
&=\sqrt{2/T}\norm{a}_{L^2(0,T)},
\qquad
D_g\leq\frac T2(\xi_0+D_a).
\end{aligned}
\]
The substitution $\xi=\xi_0+2\omega/T$ gives
\[
\norm{\mathscr F_Ta}_{L^2(I)}
=\sqrt{T/2}
\left\|\int_{-1}^1e^{i\omega s}g(s)\,\dd s
\right\|_{L^2(-1,1)}.
\]
Combining these identities with the complex extension of \eqref{eq:truncated-fourier-reference-estimate} and \eqref{eq:weighted-fourier-away-from-origin} proves \eqref{eq:gaussian-fourier-H1-lower-bound}. For $a\in H_0^2(0,T;\C)$, integration by parts gives
\[
\norm{a'}_{L^2}^2
=-\operatorname{Re}\int_0^T a''\overline a\,\dt
\leq\norm{a''}_{L^2}\norm{a}_{L^2}.
\]
Hence $D_a\leq\sqrt{R_a}$, yielding \eqref{eq:gaussian-fourier-H2-lower-bound}.
\end{proof}

The matching upper bound uses localized temporal families, also employed in \cref{sec:topological-compensation} to preserve covariance masses.

\begin{lemma}[Localized orthonormal temporal families]
\label{lem:localized-orthonormal-temporal-families}
Let $I=(a,b)\subseteq(0,T)$, $M\geq1$ be an integer, and fix $\varphi\in C_c^\infty(0,1;\R)$ with $\norm{\varphi}_{L^2(0,1)}=1$. Set $\tau=(b-a)/M$ and
\begin{equation}
\label{eq:localized-orthonormal-functions}
\varphi_{k,I,M}(t)
=\tau^{-1/2}
\varphi\left(\frac{t-a-k\tau}{\tau}\right),
\qquad k=0,\ldots,M-1,
\end{equation}
where $\varphi$ is extended by zero. For $\alpha=(\alpha_0,\ldots,\alpha_{M-1})^\top\in\R^M$, define
\begin{equation}
\label{eq:localized-scalar-isometry}
W_{I,M}\alpha=\sum_{k=0}^{M-1}\alpha_k\varphi_{k,I,M}.
\end{equation}
Then $W_{I,M}\alpha\in C_c^\infty(I;\R)$ and
\begin{equation}
\label{eq:localized-derivative-norm-identity}
\norm{\partial_t^qW_{I,M}\alpha}_{L^2(I)}^2
=\tau^{-2q}\norm{\varphi^{(q)}}_{L^2(0,1)}^2\abs{\alpha}^2,
\qquad q=0,1,2.
\end{equation}
In particular,
\begin{equation}
\label{eq:localized-scalar-regularity}
\norm{W_{I,M}\alpha}_{L^2(I)}=\abs{\alpha},
\qquad
\norm{W_{I,M}\alpha}_{H^2(I)}\leq C_IM^2\abs{\alpha},
\end{equation}
where $C_I$ depends only on the interval length and the fixed function $\varphi$.
\end{lemma}

\begin{proof}
The functions in \eqref{eq:localized-orthonormal-functions} and their derivatives have pairwise disjoint compact supports in $I$. A change of variables gives $\norm{\partial_t^q\varphi_{k,I,M}}_{L^2(I)}^2=\tau^{-2q}\norm{\varphi^{(q)}}_{L^2(0,1)}^2$. Summation proves \eqref{eq:localized-derivative-norm-identity} and \eqref{eq:localized-scalar-regularity}.
\end{proof}

For $R>0$ such that the admissible set is nonempty, define
\begin{equation}
\label{eq:spectral-minimum-definition}
\Lambda_{\gamma,T}(R)=
\inf_{\substack{
a\in H_0^2(0,T;\R),\ \norm{a}_{L^2}=1\\
\norm{a''}_{L^2}\leq R}}
\norm{\mathscr F_{\gamma,T}a}_{L^2(\R)}.
\end{equation}

\begin{theorem}[Moment cancellation and sharp spectral scale]
\label{lem:moment-cancellation-construction}
\label{thm:sharp-gaussian-fourier-scale}
There exists a sequence $(a_N)_{N\geq1}$ in $C_c^\infty(0,T;\R)$ satisfying
\begin{align}
\norm{a_N}_{L^2(0,T)}&=1,\qquad
\int_0^Tt^ja_N(t)\,\dt=0,\quad 0\leq j<N,
\label{eq:moment-cancellation-normalization}\\
\norm{a_N''}_{L^2(0,T)}
&\leq C_T(N+1)^2,
\label{eq:moment-cancellation-regularity}\\
\norm{\mathscr F_{\gamma,T}a_N}_{L^2(\R)}
&\leq C_{\gamma,T}e^{-c_{\gamma,T}N\log N},
\qquad N\geq2,
\label{eq:moment-cancellation-fourier-bound}
\end{align}
for every $\gamma>0$. Moreover, $a_N\rightharpoonup0$ in $L^2(0,T)$.

For every $\gamma,T>0$, there exist $c_1,C_1>0$ and $R_0>1$ such that
\begin{equation}
\label{eq:sharp-spectral-minimum-bounds}
e^{-C_1\sqrt R\log R}
\leq\Lambda_{\gamma,T}(R)
\leq e^{-c_1\sqrt R\log R},
\qquad R\geq R_0.
\end{equation}
Equivalently,
\begin{equation}
\label{eq:sharp-logarithmic-spectral-scale}
-\log\Lambda_{\gamma,T}(R)
\asymp\sqrt R\log R,
\qquad R\to+\infty,
\end{equation}
with comparison constants independent of sufficiently large $R$.
\end{theorem}

\begin{proof}
Apply \cref{lem:localized-orthonormal-temporal-families} with $I=(0,T)$ and $M=N+1$, fixing $\varphi$ independently of $N$. The $N$ moment conditions in \eqref{eq:moment-cancellation-normalization} are homogeneous linear constraints on the $(N+1)$-dimensional range of $W_{I,N+1}$. Choose a unit vector $\alpha_N$ in the kernel of the associated moment map on $\R^{N+1}$ and set $a_N=W_{I,N+1}\alpha_N$. Equations \eqref{eq:localized-derivative-norm-identity} and \eqref{eq:localized-scalar-regularity} give \eqref{eq:moment-cancellation-normalization} and \eqref{eq:moment-cancellation-regularity}.

Moment cancellation and the integral Taylor remainder yield
\[
\begin{aligned}
\abs{\mathscr F_Ta_N(\xi)}
&\leq\int_0^T
\left|e^{i\xi t}
-\sum_{j=0}^{N-1}\frac{(i\xi t)^j}{j!}\right|
\abs{a_N(t)}\,\dt\\
&\leq\frac{T^{N+1/2}}{N!}\abs{\xi}^N.
\end{aligned}
\]
Consequently,
\[
\begin{aligned}
\norm{\mathscr F_{\gamma,T}a_N}_{L^2(\R)}^2
&\leq
\frac{T^{2N+1}}{(N!)^2}
\int_{\R}\abs{\xi}^{2N+2}e^{-\gamma\xi^2}\,\dd\xi\\
&=
\frac{T^{2N+1}\gamma^{-N-3/2}}{(N!)^2}
\Gamma\left(N+\frac32\right).
\end{aligned}
\]
Stirling's formula gives
\[
\log\left(\frac{\Gamma(N+3/2)}{(N!)^2}\right)
=-N\log N+O(N),
\]
proving \eqref{eq:moment-cancellation-fourier-bound}. Every fixed polynomial is orthogonal to $a_N$ for sufficiently large $N$; density of polynomials and boundedness give $a_N\rightharpoonup0$.

For every admissible function in \eqref{eq:spectral-minimum-definition}, \eqref{eq:gaussian-fourier-H2-lower-bound} yields
\[
\norm{\mathscr F_{\gamma,T}a}_{L^2(\R)}
\geq c_0e^{-C_0(1+\sqrt R)\log(2+\sqrt R)}.
\]
Taking the infimum gives the lower bound in \eqref{eq:sharp-spectral-minimum-bounds} for large $R$. For the upper bound, take $N(R)=\lfloor\sqrt{R/C_T}\rfloor-1$, where $C_T$ is the constant in \eqref{eq:moment-cancellation-regularity}. For sufficiently large $R$, $N(R)\geq2$, $\norm{a_{N(R)}''}_{L^2}\leq R$ and $N(R)\asymp\sqrt R$. Hence
\[
\begin{aligned}
\Lambda_{\gamma,T}(R)
&\leq\norm{\mathscr F_{\gamma,T}a_{N(R)}}_{L^2(\R)}\\
&\leq C_{\gamma,T}
e^{-c_{\gamma,T}N(R)\log N(R)}
\leq e^{-c_1\sqrt R\log R}.
\end{aligned}
\]
This proves \eqref{eq:sharp-spectral-minimum-bounds} and \eqref{eq:sharp-logarithmic-spectral-scale}.
\end{proof}

The scalar estimate extends to the prescribed spatial geometry through the finite set of active modes. For $c\in\Uspace_2$, set
\begin{equation}
\label{eq:potential-second-derivative-amplitude}
J(A)=\norm{c''}_{L^2(0,T;\R^d)}.
\end{equation}

\begin{theorem}[Quantitative terminal injectivity and regularity cost]
\label{thm:quantitative-terminal-injectivity}
\label{cor:terminal-invisibility-regularity-cost}
There exist constants $c_{\mathrm s},C_{\mathrm s}>0$ such that every nonzero $c\in\Uspace_2$ satisfies
\begin{equation}
\label{eq:quantitative-terminal-injectivity}
\norm{\Lmap_T(A)}_X
\geq c_{\mathrm s}r(A)
\exp\left[
-C_{\mathrm s}
\left(1+\sqrt{\frac{J(A)}{r(A)}}\right)
\log\left(2+\sqrt{\frac{J(A)}{r(A)}}\right)
\right].
\end{equation}
Moreover, there exist $c_{\mathrm i}>0$ and $M_{\mathrm i}>e$ such that, if $\eta>0$ satisfies
\begin{equation}
\label{eq:relative-linear-invisibility-condition}
\norm{\Lmap_T(A)}_X\leq\eta,
\qquad r(A)/\eta\geq M_{\mathrm i},
\end{equation}
then
\begin{equation}
\label{eq:inverse-spectral-regularity-cost}
J(A)\geq c_{\mathrm i}r(A)
\left(
\frac{\log(r(A)/\eta)}
{\log\log(r(A)/\eta)}
\right)^2.
\end{equation}
Both assertions hold with $\norm{\Lmap_T(A)}_X$ replaced by $\norm{\Pi_1\Lmap_T(A)}_{X_{\mathrm L}}$.
\end{theorem}

\begin{proof}
Linear independence of the spatial profiles and Parseval's identity give
\[
c_b\norm{c}_{L^2}^2
\leq\sum_{k\in\mathcal I_b}\norm{A_k}_{L^2}^2
\leq C_b\norm{c}_{L^2}^2.
\]
Since $\mathcal I_b$ is finite, some $k_\star\in\mathcal I_b$ satisfies
\begin{equation}
\label{eq:dominant-spatial-mode}
\norm{A_{k_\star}}_{L^2(0,T)}\geq c_b'r(A).
\end{equation}
Furthermore,
\begin{equation}
\label{eq:mode-second-derivative-bound}
\norm{A_k''}_{L^2(0,T)}\leq C_b'J(A),
\qquad k\in\mathcal I_b.
\end{equation}
Each $A_k$ belongs to $H_0^2(0,T;\C)$. By \eqref{eq:dominant-spatial-mode} and \eqref{eq:mode-second-derivative-bound},
\[
\frac{\norm{A_{k_\star}''}_{L^2}}
{\norm{A_{k_\star}}_{L^2}}
\leq C\frac{J(A)}{r(A)}.
\]
Applying \eqref{eq:gaussian-fourier-H2-lower-bound} to $A_{k_\star}$, with constants uniform over the finite set $\mathcal I_b$, and combining with \eqref{eq:full-gaussian-fourier-identity} prove \eqref{eq:quantitative-terminal-injectivity}.

For the inverse estimate, set $r=r(A)$, $J=J(A)$, $s=1+\sqrt{J/r}$ and $L=\log(r/\eta)$. Under \eqref{eq:relative-linear-invisibility-condition}, \eqref{eq:quantitative-terminal-injectivity} gives
\[
s\log(1+s)\geq C_{\mathrm s}^{-1}
\log(c_{\mathrm s}r/\eta)\geq cL
\]
for sufficiently large $r/\eta$. Since $s\mapsto s\log(1+s)$ is increasing and
\[
\frac{cL}{2\log L}
\log\left(1+\frac{cL}{2\log L}\right)
\leq\frac{cL}{2}
\]
for sufficiently large $L$, one obtains $s\geq cL/(2\log L)$. Increasing $M_{\mathrm i}$ if necessary gives $\sqrt{J/r}=s-1\geq c'L/\log L$. Squaring proves \eqref{eq:inverse-spectral-regularity-cost}. The assertions for the first Hermite coefficient follow from \eqref{eq:first-order-norm-identity}.
\end{proof}

In particular, the relative temporal regularity $J(A)/r(A)$ must diverge as $\eta/r(A)\to0$.

\section{Effective Quadratic Accessibility}
\label{sec:quadratic-accessibility}

Quadratic effects play a central role in nonlinear accessibility \cite{BeauchardMarbach2018,BeauchardMarbach2020}. Here, despite injectivity of the linearized terminal map, bounded potential sequences with vanishing first-order responses may retain nontrivial quadratic effects. We characterize the surviving longitudinal responses through positive matrix-valued measures and their dependence on the spatial potential geometry.

\subsection{Second-order dynamics and kinetic mode separation}
\label{subsec:quadratic-separation}

Let $A=\bm b^\top c$ with $c\in\Uspace_0$. Since $E_1[A]=0$, \eqref{eq:homogeneous-variation-system} and \eqref{eq:first-order-factorization} give
\begin{equation}
\label{eq:second-order-factorized-source}
\begin{aligned}
(\partial_t+v\partial_x)h_2
={}&F_2(p)(A\partial_xA-E_2[A])F_1'
-p^2F_2(p)\partial_xA\,\partial_vq_1[A].
\end{aligned}
\end{equation}
Here $E_2[A]$ is the second homogeneous longitudinal electric coefficient.

\begin{proposition}[Second-order kinetic decomposition]
\label{prop:second-order-kinetic-decomposition}
Set
\begin{equation}
\label{eq:quadratic-longitudinal-and-second-modes}
m_A=\Pi_0h_2[A],\qquad n_A=\Pi_2h_2[A].
\end{equation}
For every $c\in\Uspace_0$,
\begin{equation}
\label{eq:second-order-hermite-truncation}
h_2[A]=F_2(p)(m_A+H_2(p)n_A),
\end{equation}
and the coefficients satisfy
\begin{subequations}
\label{eq:quadratic-hermite-mode-system}
\begin{align}
(\partial_t+v\partial_x)m_A
&=(A\partial_xA-E_2[A])F_1'
-\sigma_2^2\partial_xA\,\partial_vq_1[A],
\label{eq:quadratic-longitudinal-mode}\\
(\partial_t+v\partial_x)n_A
&=-\sqrt{2}\sigma_2^2\partial_xA\,\partial_vq_1[A],
\label{eq:quadratic-second-mode}\\
\partial_tE_2[A]&=-\int_{\R}vm_A\,\dv,
\label{eq:quadratic-longitudinal-field}\\
m_A(0)=n_A(0)&=0,\qquad E_2[A](0)=0.
\label{eq:quadratic-hermite-initial-data}
\end{align}
\end{subequations}
The associated Gauss constraint is
\begin{equation}
\label{eq:quadratic-longitudinal-gauss}
\partial_xE_2[A]=\int_{\R}m_A\,\dv.
\end{equation}
\end{proposition}

\begin{proof}
The source in \eqref{eq:second-order-factorized-source} belongs to the span of $F_2$ and $p^2F_2$ in the canonical variable, a structure preserved by free transport. The identity $p^2=\sigma_2^2+\sqrt{2}\sigma_2^2H_2(p)$ gives \eqref{eq:second-order-hermite-truncation}. Projection onto $H_0$ and $H_2$ yields the first two equations in \eqref{eq:quadratic-hermite-mode-system}, while the field equation and Gauss constraint follow from \eqref{eq:homogeneous-field-equation} and \eqref{eq:homogeneous-gauss-constraint}.
\end{proof}

Introduce the reduced longitudinal operator
\begin{equation}
\label{eq:reduced-longitudinal-generator}
\mathscr L_{\mathrm L}
\begin{pmatrix}m\\e\end{pmatrix}
=
\begin{pmatrix}
-v\partial_xm-eF_1'\\
-\displaystyle\int_{\R}vm\,\dv
\end{pmatrix}
\end{equation}
on $\Hspace_{\mathrm L}$, with domain
\begin{equation}
\label{eq:reduced-longitudinal-generator-domain}
D(\mathscr L_{\mathrm L})
=\{(m,e)\in\Hspace_{\mathrm L}:
v\partial_xm\in X_{\mathrm L}\},
\end{equation}
where the derivative is distributional.

\begin{lemma}[Reduced longitudinal evolution]
\label{lem:reduced-longitudinal-evolution}
The operator $\mathscr L_{\mathrm L}$ generates a strongly continuous group $(S_{\mathrm L}(t))_{t\in\R}$ satisfying
\begin{equation}
\label{eq:reduced-longitudinal-group-bound}
\sup_{|t|\leq T}
\norm{S_{\mathrm L}(t)}_{\mathcal L(\Hspace_{\mathrm L})}
<\infty.
\end{equation}
It preserves the closed Gauss-compatible subspace
\begin{equation}
\label{eq:longitudinal-gauss-subspace}
\mathcal G_{\mathrm L}
=
\left\{(m,e)\in\Hspace_{\mathrm L}:
\partial_xe=\int_{\R}m\,\dv
\text{ in }\mathcal D'(\T)\right\}.
\end{equation}
\end{lemma}

\begin{proof}
The embedding $(m,e)\mapsto(F_2m,e)$ identifies $\Hspace_{\mathrm L}$, up to equivalent norms, with a closed subspace of $\Hspace_1^0$, invariant under the diagonal free transport group and the bounded field coupling in \eqref{eq:longitudinal-linear-operator}. The bounded perturbation formula associated with \cref{lem:longitudinal-linear-evolution} gives invariance under $S(t)$ for every $t\in\R$, whose restriction defines $S_{\mathrm L}(t)$ through the embedding. The spatial Fourier representation of the free generator gives the maximal distributional domain \eqref{eq:reduced-longitudinal-generator-domain}, unchanged by the bounded coupling.

For classical solutions, the kinetic and field equations give
\[
\partial_t\left(\partial_xe-\int_{\R}m\,\dv\right)=0.
\]
Density of the generator domain, boundedness of velocity moments and continuity of distributional differentiation extend this identity to mild solutions. The same continuity properties give closedness of $\mathcal G_{\mathrm L}$, and the identity proves its invariance.
\end{proof}

Let $(S_{0,\mathrm L}(t)q)(x,v)=q(x-tv,v)$ denote the reduced free transport group and set $g_A^{\mathrm m}=\partial_xA\,\partial_vq_1[A]$. Variation of constants gives
\begin{align}
n_A(t)
&=-\sqrt{2}\sigma_2^2
\int_0^tS_{0,\mathrm L}(t-s)g_A^{\mathrm m}(s)\,\dd s,
\label{eq:second-hermite-duhamel}\\
\begin{pmatrix}m_A(t)\\E_2[A](t)\end{pmatrix}
&=\int_0^tS_{\mathrm L}(t-s)
\begin{pmatrix}
A(s)\partial_xA(s)F_1'-\sigma_2^2g_A^{\mathrm m}(s)\\0
\end{pmatrix}
\,\dd s.
\label{eq:quadratic-longitudinal-duhamel}
\end{align}
Both integrals are well defined by \eqref{eq:integrated-potential-estimates} and \cref{thm:compact-intermediate-response}. In particular,
\begin{equation}
\label{eq:quadratic-terminal-map-decomposition}
\Qmap_{0,T}(A)=\mathcal I_T(A)+\mathcal M_T(A),
\end{equation}
where
\begin{align}
\mathcal I_T(A)
&=\int_0^T S_{\mathrm L}(T-s)
\begin{pmatrix}A(s)\partial_xA(s)F_1'\\0\end{pmatrix}
\,\dd s,
\label{eq:instantaneous-quadratic-response}\\
\mathcal M_T(A)
&=-\sigma_2^2\int_0^T S_{\mathrm L}(T-s)
\begin{pmatrix}g_A^{\mathrm m}(s)\\0\end{pmatrix}
\,\dd s.
\label{eq:quadratic-memory-response}
\end{align}

\begin{theorem}[Selective disappearance of quadratic memory]
\label{thm:quadratic-memory-disappearance}
Let $(c_n)$ be bounded in $\Uspace_0$, $A_n=\bm b^\top c_n$, and suppose that
\begin{equation}
\label{eq:quadratic-invisibility-assumption}
\norm{\Lmap_T(A_n)}_X\longrightarrow0.
\end{equation}
Then
\begin{align}
\norm{\partial_xA_n\,\partial_vq_1[A_n]}
_{L^1(0,T;X_{\mathrm L})}&\longrightarrow0,
\label{eq:quadratic-memory-source-vanishing}\\
\norm{\Pi_2h_2[A_n]}_{C([0,T];X_{\mathrm L})}
&\longrightarrow0,
\label{eq:second-hermite-uniform-vanishing}\\
\norm{\Qmap_{0,T}(A_n)-\mathcal I_T(A_n)}
_{\Hspace_{\mathrm L}}&\longrightarrow0.
\label{eq:quadratic-memory-terminal-vanishing}
\end{align}
\end{theorem}

\begin{proof}
By \cref{cor:terminal-invisibility-intermediate-response}, $c_n\rightharpoonup0$ in $\Uspace_0$ and $\partial_vq_1[A_n]\to0$ in $C([0,T];X_{\mathrm L})$. Hence \eqref{eq:integrated-potential-estimates} gives
\[
\norm{g_{A_n}^{\mathrm m}}_{L^1(0,T;X_{\mathrm L})}
\leq C_T\norm{c_n}_{L^2}
\norm{\partial_vq_1[A_n]}_{C([0,T];X_{\mathrm L})}
\longrightarrow0.
\]
The remaining assertions follow from \eqref{eq:second-hermite-duhamel}, \eqref{eq:quadratic-memory-response} and boundedness of the evolution groups on $[0,T]$.
\end{proof}

\subsection{Characterization through positive matrix-valued measures}
\label{subsec:effective-accessibility}

Measure relaxation accounts for oscillation and concentration effects in optimal control \cite{ClaeysHenrionKruzik2017,HenrionKruzikWeisser2019}. The disappearance of quadratic memory established above permits an exact description here through positive covariance measures alone.

Let $\mathbb S^d$ denote the real symmetric $d\times d$ matrices with Frobenius inner product $\inner{M,N}_{\mathbb S^d}=\tr(MN)$, and $\mathbb S_+^d$ the positive semidefinite cone. Write $\Mspace([0,T];\mathbb S^d)$ for the finite matrix-valued Radon measures and $\Mspace_+([0,T];\mathbb S^d)$ for those satisfying $\mu(B)\succeq0$ for every Borel set $B$.

Weak-star convergence
\begin{equation}
\label{eq:matrix-measure-weak-star-convergence}
\mu_n\weakstar\mu
\end{equation}
is understood in the duality with $C([0,T];\mathbb S^d)$ under the trace pairing. For positive measures, define the trace mass
\begin{equation}
\label{eq:positive-matrix-measure-mass}
\mathfrak m(\mu)=\tr\mu([0,T]).
\end{equation}
Since $\norm{M}_{\mathbb S^d}\leq\tr M$ for $M\in\mathbb S_+^d$, the total variation induced by the Frobenius norm satisfies
\begin{equation}
\label{eq:positive-measure-variation-bound}
\norm{\mu}_{\mathrm{TV}}\leq\mathfrak m(\mu).
\end{equation}
Testing against $I_d$ gives weak-star continuity of the trace mass, while testing against $\chi(t)\xi\xi^\top$ with $\chi\geq0$ continuous and $\xi\in\R^d$ gives weak-star closedness of the positive cone.

For $c\in\Uspace_0$, the covariance measure satisfies
\begin{align}
\dd\mu_c(t)&=c(t)c(t)^\top\,\dt,
\label{eq:potential-covariance-measure}\\
\mathfrak m(\mu_c)&=\norm{c}_{L^2(0,T;\R^d)}^2.
\label{eq:covariance-trace-identity}
\end{align}
Define the spatial quadratic force and its kinetic lifting by
\begin{align}
\mathfrak b(M)&=\frac12\partial_x(\bm b^\top M\bm b),
\qquad M\in\mathbb S^d,
\label{eq:spatial-quadratic-force-map}\\
\Bmap_2M&=
\begin{pmatrix}\mathfrak b(M)F_1'\\0\end{pmatrix}.
\label{eq:quadratic-matrix-forcing-operator}
\end{align}
Since $\int_{\R}F_1'\,\dv=0$,
\begin{align}
\Ran\Bmap_2&\subseteq\mathcal G_{\mathrm L},
\label{eq:quadratic-forcing-gauss-compatibility}\\
\Bmap_2(c(t)c(t)^\top)
&=\begin{pmatrix}A(t)\partial_xA(t)F_1'\\0\end{pmatrix}
\quad\text{a.e. }t\in(0,T).
\label{eq:instantaneous-source-matrix-form}
\end{align}

Introduce the kernel and effective response operator
\begin{align}
\Gamma_T(t)&=S_{\mathrm L}(T-t)\Bmap_2,
\qquad t\in[0,T],
\label{eq:effective-longitudinal-kernel}\\
\Kmap_T\mu&=\int_{[0,T]}\Gamma_T(t)\,\dd\mu(t),
\qquad
\mu\in\Mspace([0,T];\mathbb S^d).
\label{eq:effective-response-operator}
\end{align}
Finite-dimensionality of $\mathbb S^d$ and strong continuity of the group give
\begin{equation}
\label{eq:effective-kernel-norm-continuity}
\Gamma_T\in C([0,T];
\mathcal L(\mathbb S^d,\Hspace_{\mathrm L})).
\end{equation}
The measure integral is defined componentwise in a basis of $\mathbb S^d$, independently of the chosen basis, and is bounded in the total variation norm. Consequently,
\begin{align}
\norm{\Kmap_T\mu}_{\Hspace_{\mathrm L}}
&\leq C_T\mathfrak m(\mu),
\qquad \mu\in\Mspace_+([0,T];\mathbb S^d),
\label{eq:effective-response-mass-estimate}\\
\mathcal I_T(A)&=\Kmap_T\mu_c.
\label{eq:instantaneous-response-covariance}
\end{align}

\begin{lemma}[Continuity of the effective response]
\label{lem:effective-measure-continuity}
If $\mu_n\weakstar\mu$ in $\Mspace([0,T];\mathbb S^d)$, then
\begin{equation}
\label{eq:effective-response-strong-convergence}
\Kmap_T\mu_n\longrightarrow\Kmap_T\mu
\quad\text{in }\Hspace_{\mathrm L}.
\end{equation}
Moreover,
\begin{equation}
\label{eq:effective-response-gauss-compatibility}
\Ran\Kmap_T\subseteq\mathcal G_{\mathrm L}.
\end{equation}
\end{lemma}

\begin{proof}
The uniform boundedness principle gives $\sup_n\norm{\mu_n}_{\mathrm{TV}}<\infty$. For every $\epsilon>0$, uniform continuity of $\Gamma_T$ provides a finite continuous partition of unity $(\chi_\ell)$ and points $t_\ell\in[0,T]$ such that
\[
\Gamma_{T,\epsilon}(t)
=\sum_\ell\chi_\ell(t)\Gamma_T(t_\ell),
\qquad
\sup_t\norm{\Gamma_T(t)-\Gamma_{T,\epsilon}(t)}
_{\mathcal L(\mathbb S^d,\Hspace_{\mathrm L})}
\leq\epsilon.
\]
Weak-star convergence gives strong convergence in $\mathbb S^d$ of each $\int\chi_\ell\,\dd\mu_n$, and hence strong convergence of the integrals against $\Gamma_{T,\epsilon}$ in $\Hspace_{\mathrm L}$. Since
\[
\left\|\int_{[0,T]}(\Gamma_T-\Gamma_{T,\epsilon})
\,\dd(\mu_n-\mu)\right\|_{\Hspace_{\mathrm L}}
\leq\epsilon(\norm{\mu_n}_{\mathrm{TV}}
+\norm{\mu}_{\mathrm{TV}}),
\]
letting $\epsilon\to0$ proves \eqref{eq:effective-response-strong-convergence}. The range inclusion follows from \eqref{eq:quadratic-forcing-gauss-compatibility}, invariance and closedness of $\mathcal G_{\mathrm L}$.
\end{proof}

\begin{lemma}[Recovery of positive covariance measures]
\label{lem:positive-covariance-recovery}
For every $\mu\in\Mspace_+([0,T];\mathbb S^d)$, there exists $(c_n)\subset C_c^\infty(0,T;\R^d)$ such that
\begin{align}
\norm{c_n}_{L^2(0,T;\R^d)}^2&=\mathfrak m(\mu),
\label{eq:covariance-recovery-mass}\\
c_n&\rightharpoonup0\quad\text{in }\Uspace_0,
\label{eq:covariance-recovery-weak-zero}\\
c_n(t)c_n(t)^\top\,\dt&\weakstar\mu.
\label{eq:covariance-recovery-measure-limit}
\end{align}
This includes measures with atoms at $0$ or $T$.
\end{lemma}

\begin{proof}
For $\mu=0$, take $c_n=0$. Otherwise, finite Borel partitions of $[0,T]$ with maximal diameter tending to zero give atomic approximations $\sum_\ell\mu(B_{\ell,n})\delta_{t_{\ell,n}}$, where $t_{\ell,n}\in B_{\ell,n}$. They preserve the trace mass and converge weak-star to $\mu$ by uniform continuity of the test functions. Spectral decomposition gives rank-one representations
\begin{equation}
\label{eq:rank-one-atomic-covariance}
\mu_n^{\mathrm{at}}
=\sum_{j=1}^{J_n}\lambda_{j,n}
\xi_{j,n}\xi_{j,n}^\top\delta_{s_{j,n}},
\end{equation}
where $\lambda_{j,n}>0$, $\abs{\xi_{j,n}}=1$ and $\sum_j\lambda_{j,n}=\mathfrak m(\mu)$.

Choose pairwise disjoint intervals $I_{j,n}\Subset(0,T)$ such that
\[
\sup_{t\in I_{j,n}}\abs{t-s_{j,n}}\leq n^{-1},
\qquad
|D_n|\leq n^{-1},
\qquad
D_n=\bigcup_jI_{j,n}.
\]
Such intervals exist for every finite atomic family, including coincident and endpoint atoms. Choose $\varphi_{j,n}\in C_c^\infty(I_{j,n};\R)$ with $\norm{\varphi_{j,n}}_{L^2}=1$ and set
\begin{equation}
\label{eq:covariance-recovery-potentials}
c_n(t)=\sum_{j=1}^{J_n}
\sqrt{\lambda_{j,n}}\xi_{j,n}\varphi_{j,n}(t).
\end{equation}
Disjointness gives \eqref{eq:covariance-recovery-mass} and, for every $\psi\in L^2(0,T;\R^d)$,
\[
\left|\int_0^Tc_n(t)^\top\psi(t)\,\dt\right|
\leq\sqrt{\mathfrak m(\mu)}
\norm{\mathbf 1_{D_n}\psi}_{L^2}\longrightarrow0
\]
by absolute continuity of the Lebesgue integral and $|D_n|\to0$. This proves \eqref{eq:covariance-recovery-weak-zero}.

The covariance of $c_n$ is $\sum_j\lambda_{j,n}\xi_{j,n}\xi_{j,n}^\top\varphi_{j,n}^2\,\dt$. For $\Psi\in C([0,T];\mathbb S^d)$, its pairing difference from $\mu_n^{\mathrm{at}}$ is bounded by
\[
\mathfrak m(\mu)
\sup_{|s-t|\leq1/n}\norm{\Psi(t)-\Psi(s)}_{\mathbb S^d}.
\]
Uniform continuity and $\mu_n^{\mathrm{at}}\weakstar\mu$ give \eqref{eq:covariance-recovery-measure-limit}.
\end{proof}

\begin{definition}[Effective quadratic accessible set]
\label{def:effective-quadratic-accessible-set}
For $R\geq0$, define
\begin{equation}
\label{eq:effective-quadratic-accessible-set}
\Dset_T(R)=
\left\{
z\in\Hspace_{\mathrm L}:
\begin{array}{l}
\exists(c_n)\subset\Uspace_0,\quad
\sup_n\norm{c_n}_{L^2}\leq R,\\
\Lmap_T(A_n)\to0\text{ in }X,\\
\Qmap_{0,T}(A_n)\to z\text{ in }\Hspace_{\mathrm L}
\end{array}
\right\},
\end{equation}
where $A_n=\bm b^\top c_n$.
\end{definition}

\begin{theorem}[Effective quadratic accessibility and limiting kinetic structure]
\label{thm:effective-quadratic-accessibility}
\label{cor:limiting-quadratic-kinetic-structure}
For every $R\geq0$,
\begin{equation}
\label{eq:effective-accessible-set-characterization}
\Dset_T(R)=
\{\Kmap_T\mu:
\mu\in\Mspace_+([0,T];\mathbb S^d),\
\mathfrak m(\mu)\leq R^2\}.
\end{equation}
This set is compact and convex in $\Hspace_{\mathrm L}$, is contained in $\mathcal G_{\mathrm L}$, and satisfies
\begin{equation}
\label{eq:effective-accessible-set-scaling}
\Dset_T(R)=R^2\Dset_T(1).
\end{equation}
Every element admits a recovery sequence in $C_c^\infty(0,T;\R^d)\subset\Uspace_2$.

For every sequence satisfying \cref{def:effective-quadratic-accessible-set} with $z=(m,e)$,
\begin{align}
\Pi_2h_2[A_n]&\longrightarrow0
\quad\text{in }C([0,T];X_{\mathrm L}),
\label{eq:effective-accessibility-second-mode-vanishing}\\
h_2[A_n](T)&\longrightarrow F_2(p)m(x,v)
\quad\text{in }X,
\qquad
E_2[A_n](T)\longrightarrow e\text{ in }L^2(\T).
\label{eq:limiting-full-quadratic-distribution}
\end{align}
\end{theorem}

\begin{proof}
Let $z\in\Dset_T(R)$ and choose an associated sequence. By \eqref{eq:covariance-trace-identity} and \eqref{eq:positive-measure-variation-bound}, its covariance measures have uniformly bounded total variation. Weak-star compactness and separability of $C([0,T];\mathbb S^d)$ yield a subsequence $\mu_{c_{n_j}}\weakstar\mu$, where $\mu$ is positive and $\mathfrak m(\mu)\leq R^2$. By \cref{thm:quadratic-memory-disappearance} and \eqref{eq:instantaneous-response-covariance},
\[
\Qmap_{0,T}(A_{n_j})-\Kmap_T\mu_{c_{n_j}}
\longrightarrow0.
\]
The continuity in \cref{lem:effective-measure-continuity} gives $z=\Kmap_T\mu$.

Conversely, let $\mu$ be positive with $\mathfrak m(\mu)\leq R^2$. The sequence from \cref{lem:positive-covariance-recovery} has the required amplitude bound and satisfies $\Lmap_T(A_n)\to0$ by \cref{cor:terminal-invisibility-intermediate-response}. Moreover,
\[
\Qmap_{0,T}(A_n)
=\Kmap_T\mu_{c_n}+\mathcal M_T(A_n)
\longrightarrow\Kmap_T\mu
\]
by \cref{lem:effective-measure-continuity,thm:quadratic-memory-disappearance}. This proves \eqref{eq:effective-accessible-set-characterization} and the smooth recovery property.

The positive measures with trace mass at most $R^2$ form a weak-star compact convex set, metrizable in the weak-star topology. Its image under $\Kmap_T$ is strongly compact and convex by \cref{lem:effective-measure-continuity}, which also gives Gauss compatibility. Linearity and trace mass scaling yield \eqref{eq:effective-accessible-set-scaling} for $R>0$, while $\Dset_T(0)=\{0\}$.

Finally, \eqref{eq:effective-accessibility-second-mode-vanishing} follows from \cref{thm:quadratic-memory-disappearance}. By \eqref{eq:second-order-hermite-truncation} and \eqref{eq:hermite-parseval},
\[
\norm{h_2[A_n](T)-F_2m}_X^2
=\norm{\Pi_0h_2[A_n](T)-m}_{X_{\mathrm L}}^2
+\norm{\Pi_2h_2[A_n](T)}_{X_{\mathrm L}}^2
\longrightarrow0.
\]
The field convergence is part of the assumed convergence of $\Qmap_{0,T}(A_n)$.
\end{proof}

\subsection{Relaxed costs and spatial potential geometry}
\label{subsec:relaxed-cost}

The effective quadratic cone is
\begin{equation}
\label{eq:effective-quadratic-cone}
\mathcal C_T^{(2)}
=\bigcup_{R\geq0}\Dset_T(R)
=\Kmap_T(\Mspace_+([0,T];\mathbb S^d)).
\end{equation}
The relaxed cost measures the squared potential amplitude rather than the electromagnetic current norm.

\begin{definition}[Relaxed quadratic cost]
\label{def:relaxed-quadratic-cost}
For $z\in\Hspace_{\mathrm L}$, set
\begin{equation}
\label{eq:relaxed-quadratic-cost}
\Rcost_T(z)=
\inf\{\mathfrak m(\mu):
\mu\in\Mspace_+([0,T];\mathbb S^d),\
\Kmap_T\mu=z\},
\end{equation}
with $\inf\varnothing=+\infty$.
\end{definition}

For $\ell\in\Hspace_{\mathrm L}$, define the continuous adjoint kernel
\begin{equation}
\label{eq:effective-adjoint-kernel}
\Kmap_T^*\ell(t)=\Bmap_2^*S_{\mathrm L}(T-t)^*\ell,
\qquad t\in[0,T].
\end{equation}
Its continuity follows from \eqref{eq:effective-kernel-norm-continuity}, and
\begin{equation}
\label{eq:effective-response-duality}
\inner{\Kmap_T\mu,\ell}_{\Hspace_{\mathrm L}}
=\int_{[0,T]}\tr(\Kmap_T^*\ell(t)\,\dd\mu(t)).
\end{equation}

\begin{theorem}[Variational properties and dual representation]
\label{prop:relaxed-quadratic-cost-properties}
\label{thm:relaxed-quadratic-cost-duality}
The functional $\Rcost_T:\Hspace_{\mathrm L}\to[0,+\infty]$ is proper, convex and lower semicontinuous, with effective domain $\mathcal C_T^{(2)}$ and $\Rcost_T(0)=0$. Its infimum is attained on its effective domain. Moreover,
\begin{align}
\Rcost_T(\alpha z)&=\alpha\Rcost_T(z),
\qquad \alpha>0,
\label{eq:relaxed-cost-homogeneity}\\
\Dset_T(R)&=\{z\in\Hspace_{\mathrm L}:
\Rcost_T(z)\leq R^2\},
\qquad R\geq0,
\label{eq:relaxed-cost-sublevel-set}\\
\Rcost_T(z)&\geq C_T^{-1}\norm{z}_{\Hspace_{\mathrm L}}.
\label{eq:relaxed-cost-nonzero-lower-bound}
\end{align}
For every $z\in\Hspace_{\mathrm L}$,
\begin{equation}
\label{eq:relaxed-quadratic-cost-duality}
\Rcost_T(z)=
\sup_{\ell\in\Hspace_{\mathrm L}}
\left\{
\inner{z,\ell}_{\Hspace_{\mathrm L}}:
\Kmap_T^*\ell(t)\preceq I_d,\ t\in[0,T]
\right\},
\end{equation}
where the equality holds in the extended-real sense.
\end{theorem}

\begin{proof}
Properness and the effective domain follow from \eqref{eq:relaxed-quadratic-cost}, while convexity and positive homogeneity follow from linearity of the response and trace mass on the positive cone. For $z\in\mathcal C_T^{(2)}$, a minimizing sequence of realizing measures has bounded trace masses. Along a weak-star convergent subsequence, positivity, continuity of the mass and \cref{lem:effective-measure-continuity} give a positive minimizer realizing $z$. Attainment and \eqref{eq:effective-accessible-set-characterization} yield \eqref{eq:relaxed-cost-sublevel-set}. Compactness of the finite sublevel sets proves lower semicontinuity, while \eqref{eq:effective-response-mass-estimate} gives \eqref{eq:relaxed-cost-nonzero-lower-bound}.

By \eqref{eq:relaxed-quadratic-cost} and \eqref{eq:effective-response-duality}, the convex conjugate is
\[
\begin{aligned}
\Rcost_T^*(\ell)
&=\sup_{\mu\in\Mspace_+([0,T];\mathbb S^d)}
\big(\inner{\Kmap_T\mu,\ell}_{\Hspace_{\mathrm L}}
-\mathfrak m(\mu)\big)\\
&=\sup_{\mu\in\Mspace_+([0,T];\mathbb S^d)}
\int_{[0,T]}
\tr((\Kmap_T^*\ell(t)-I_d)\,\dd\mu(t)).
\end{aligned}
\]
If $\Kmap_T^*\ell(t)\preceq I_d$ for all $t\in[0,T]$, positivity of $\mu$ makes the integral nonpositive, and $\mu=0$ attains the supremum zero. Otherwise, there exist $t_0\in[0,T]$ and $\xi\in\R^d$ such that $\xi^\top(\Kmap_T^*\ell(t_0)-I_d)\xi>0$. The measures $s\xi\xi^\top\delta_{t_0}$, $s\to+\infty$, make the supremum infinite. The Fenchel--Moreau theorem \cite{EkelandTemam1999} yields $\Rcost_T=\Rcost_T^{**}$ and hence \eqref{eq:relaxed-quadratic-cost-duality}.
\end{proof}

Define the spatial forcing cone and relaxed force cost by
\begin{align}
\mathcal F_{\bm b}&=\mathfrak b(\mathbb S_+^d),
\label{eq:spatial-quadratic-forcing-cone}\\
\mathfrak g_{\bm b}(P)
&=\inf\{\tr M:M\in\mathbb S_+^d,\ \mathfrak b(M)=P\},
\qquad P\in L^2(\T),
\label{eq:spatial-relaxed-force-cost}
\end{align}
with $\inf\varnothing=+\infty$. Every element of $\Ran\mathfrak b$ is a real zero-mean trigonometric polynomial of maximal frequency at most $2K_b$.

\begin{proposition}[Spatial forcing cone and nontriviality]
\label{prop:spatial-forcing-cone}
The cone $\mathcal F_{\bm b}$ is convex and generated by the rank-one forces
\begin{equation}
\label{eq:rank-one-spatial-forces}
\frac12\partial_x((\bm b^\top\xi)^2),
\qquad \xi\in\R^d.
\end{equation}
Moreover,
\begin{align}
\Bmap_2(\xi\xi^\top)&\neq0,\qquad \xi\neq0,
\label{eq:rank-one-force-nontriviality}\\
\Dset_T(R)&\neq\{0\},\qquad R>0.
\label{eq:nontrivial-effective-accessible-set}
\end{align}
\end{proposition}

\begin{proof}
The cone description follows from linearity of $\mathfrak b$ and spectral decomposition of positive semidefinite matrices. For $\xi\neq0$, linear independence implies $b_\xi=\bm b^\top\xi\neq0$. If $\partial_x(b_\xi^2)=0$, then $b_\xi^2$ is constant. Continuity and connectedness of $\T$ imply that $b_\xi$ is constant, contradicting its zero mean and nontriviality. This proves \eqref{eq:rank-one-force-nontriviality}. Taking $\mu=R^2\xi\xi^\top\delta_T$ with $\abs{\xi}=1$ gives $\Kmap_T\mu=R^2\Bmap_2(\xi\xi^\top)\neq0$, and \eqref{eq:nontrivial-effective-accessible-set} follows from \eqref{eq:effective-accessible-set-characterization}.
\end{proof}

To separate spatial covariance representations from longitudinal propagation, set $\mathcal V_{\bm b}=\Ran\mathfrak b$ and define $\mathcal B_{\mathrm f}P=(PF_1',0)^\top$ for $P\in\mathcal V_{\bm b}$. For $\nu\in\Mspace([0,T];\mathcal V_{\bm b})$, let
\begin{equation}
\label{eq:effective-force-response-operator}
\mathcal J_T\nu
=\int_{[0,T]}S_{\mathrm L}(T-t)
\mathcal B_{\mathrm f}\,\dd\nu(t).
\end{equation}
For $\mu\in\Mspace([0,T];\mathbb S^d)$, its spatial force measure is the linear image
\begin{equation}
\label{eq:spatial-force-measure-image}
(\mathfrak b_\#\mu)(B)=\mathfrak b(\mu(B))
\end{equation}
for every Borel set $B\subseteq[0,T]$. The identity $\Bmap_2=\mathcal B_{\mathrm f}\mathfrak b$ gives
\begin{equation}
\label{eq:effective-response-force-factorization}
\Kmap_T=\mathcal J_T\mathfrak b_\#.
\end{equation}

\begin{theorem}[Terminal injectivity of effective force measures]
\label{thm:effective-force-measure-injectivity}
The operator $\mathcal J_T:\Mspace([0,T];\mathcal V_{\bm b})\to\Hspace_{\mathrm L}$ is injective. Consequently,
\begin{equation}
\label{eq:effective-matrix-measure-kernel}
\Ker\Kmap_T=\Ker\mathfrak b_\#.
\end{equation}
Two symmetric matrix-valued measures therefore generate the same terminal response if and only if they induce the same spatial force measure.
\end{theorem}

\begin{proof}
For $\nu\in\Mspace([0,T];\mathcal V_{\bm b})$, define
\[
\begin{pmatrix}m(t)\\e(t)\end{pmatrix}
=\int_{[0,t]}S_{\mathrm L}(t-s)
\mathcal B_{\mathrm f}\,\dd\nu(s).
\]
Boundedness of the group on $[0,T]$ and finiteness of the measure give a bounded state. Strong continuity and dominated convergence give right-continuity on $[0,T)$ and left limits on $(0,T]$. At each $t\in(0,T]$, the jump is $\mathcal B_{\mathrm f}\nu(\{t\})$, while at $t=0$ the state equals $\mathcal B_{\mathrm f}\nu(\{0\})$. The electric component has no jump.

The bounded perturbation formula and Fubini's theorem for finite measures give
\begin{equation}
\label{eq:measure-driven-free-transport}
\begin{aligned}
m(t)
&=\int_{[0,t]}S_{0,\mathrm L}(t-s)
\big(F_1'\,\dd\nu(s)\big)
-\int_0^tS_{0,\mathrm L}(t-s)
\big(e(s)F_1'\big)\,\dd s,\\
e(t)&=-\int_0^t\int_{\R}vm(s,\cdot,v)\,\dv\dd s.
\end{aligned}
\end{equation}
The bounded velocity moment gives $e\in W^{1,\infty}(0,T;L^2(\T))$ and $e(0)=0$. Since the group preserves spatial Fourier modes, $m$ and $e$ have spatial Fourier support contained in $\{k\in\Z:0<|k|\leq2K_b\}$.

Let $\nu_k$ denote the complex Fourier coefficient measure of $\nu$. For every $k$ with $0<|k|\leq2K_b$,
\begin{equation}
\label{eq:measure-driven-terminal-fourier}
\widehat m_k(T,v)
=
F_1'(v)e^{-ikvT}
\int_{[0,T]}e^{ikvs}
\,\dd\big(\nu_k-\widehat e_k(s)\,\dd s\big).
\end{equation}
Suppose $\mathcal J_T\nu=0$. Since $F_1'(v)$ vanishes only at zero and $k\neq0$, the Fourier transform of $\nu_k-\widehat e_k(s)\,\dd s$ vanishes almost everywhere on $\R$. Continuity and Fourier uniqueness for finite complex measures imply $\dd\nu_k(s)=\widehat e_k(s)\,\dd s$. The finite spatial support and absence of the zero mode give
\begin{equation}
\label{eq:force-field-measure-identity}
\dd\nu(s)=e(s)\,\dd s
\end{equation}
as measures with values in $L^2(\T)$. Substitution into \eqref{eq:measure-driven-free-transport} gives $m(t)=0$ and then $e(t)=0$ for every $t\in[0,T]$. Hence $\nu=0$, proving injectivity, and the kernel identity follows from \eqref{eq:effective-response-force-factorization}.
\end{proof}

For every $z\in\mathcal C_T^{(2)}$, the unique effective force measure $\nu_z$ satisfies
\begin{equation}
\label{eq:unique-effective-force-measure}
z=\mathcal J_T\nu_z,\qquad
\nu_z\in\mathfrak b_\#(\Mspace_+([0,T];\mathbb S^d)).
\end{equation}
By \cref{prop:relaxed-quadratic-cost-properties},
\begin{equation}
\label{eq:relaxed-cost-unique-force-measure}
\Rcost_T(z)=
\min\{\mathfrak m(\mu):
\mu\in\Mspace_+([0,T];\mathbb S^d),\
\mathfrak b_\#\mu=\nu_z\}.
\end{equation}
The following two geometries illustrate the resulting terminal restrictions and exact relaxed costs.

\begin{corollary}[Single-profile terminal obstruction]
\label{cor:single-profile-terminal-obstruction}
\label{ex:single-cosine-profile}
Suppose $d=1$. Then $\Kmap_T$ is injective on finite signed scalar measures and
\begin{equation}
\label{eq:single-profile-pointed-effective-cone}
\mathcal C_T^{(2)}\cap(-\mathcal C_T^{(2)})=\{0\}.
\end{equation}
For every $z\in\mathcal C_T^{(2)}$, the unique realizing positive measure $\mu_z$ satisfies
\begin{equation}
\label{eq:single-profile-exact-relaxed-cost}
\Rcost_T(z)=\mu_z([0,T]).
\end{equation}
In particular, $\Rcost_T(-z)=+\infty$ for every nonzero $z\in\mathcal C_T^{(2)}$.

For $b_1(x)=\cos x$, one has
\begin{align}
\mathcal F_{\bm b}
&=\{-\alpha\sin(2x):\alpha\geq0\},
\label{eq:single-cosine-forcing-cone}\\
\mathfrak g_{\bm b}(P)
&=
\begin{cases}
2\alpha,&P=-\alpha\sin(2x),\quad\alpha\geq0,\\
+\infty,&\text{otherwise},
\end{cases}
\label{eq:single-cosine-spatial-cost}
\end{align}
and
\begin{equation}
\label{eq:single-cosine-effective-accessible-set}
\Dset_T(R)
=
\left\{
-\frac12\int_{[0,T]}S_{\mathrm L}(T-t)
\begin{pmatrix}\sin(2x)F_1'\\0\end{pmatrix}
\,\dd\mu(t):
\mu\geq0,\ \mu([0,T])\leq R^2
\right\}.
\end{equation}
\end{corollary}

\begin{proof}
By \cref{prop:spatial-forcing-cone}, $\mathfrak b(1)\neq0$, so $\mathfrak b_\#$ is injective on signed scalar measures. Consequently, \cref{thm:effective-force-measure-injectivity} gives injectivity of $\Kmap_T$. If $\Kmap_T\mu_+=-\Kmap_T\mu_-$ for positive measures $\mu_+,\mu_-$, then $\mu_++\mu_-=0$, so both vanish. This proves \eqref{eq:single-profile-pointed-effective-cone}, while uniqueness of the realizing measure gives \eqref{eq:single-profile-exact-relaxed-cost}. For the cosine profile, $\mathfrak b(m)=-\frac m2\sin(2x)$, $m\geq0$. The remaining formulas follow from the definitions and \eqref{eq:effective-accessible-set-characterization}.
\end{proof}

\begin{corollary}[Complementary profiles and exact relaxed cost]
\label{ex:two-trigonometric-profiles}
\label{cor:two-profile-effective-cone-linearity}
Suppose $d=2$ and $\bm b(x)=(\cos x,\sin x)^\top$. Then
\begin{align}
\mathfrak b(M)
&=\frac{m_{22}-m_{11}}2\sin(2x)+m_{12}\cos(2x),
\label{eq:two-profile-quadratic-force}\\
\mathcal F_{\bm b}
&=\spanop_{\R}\{\sin(2x),\cos(2x)\},
\label{eq:two-profile-forcing-cone}\\
\mathfrak g_{\bm b}(\alpha\sin(2x)+\gamma\cos(2x))
&=2\sqrt{\alpha^2+\gamma^2}.
\label{eq:two-profile-optimal-spatial-cost}
\end{align}
For every nonzero spatial force in $\mathcal F_{\bm b}$, the minimizing matrix is unique and has rank one.

The effective quadratic cone is the linear subspace
\begin{equation}
\label{eq:two-profile-effective-cone-characterization}
\mathcal C_T^{(2)}
=\mathcal J_T\big(
\Mspace([0,T];\mathcal F_{\bm b})\big).
\end{equation}
For $z\in\mathcal C_T^{(2)}$, write its unique force measure as
\begin{equation}
\label{eq:two-profile-unique-force-measure}
\nu_z=\sin(2x)\nu_1+\cos(2x)\nu_2,
\end{equation}
where $\nu_1,\nu_2$ are finite signed scalar measures. Then
\begin{equation}
\label{eq:two-profile-exact-terminal-relaxed-cost}
\boxed{\Rcost_T(z)=2\norm{(\nu_1,\nu_2)}_{\mathrm{TV},2},}
\end{equation}
where $\norm{\cdot}_{\mathrm{TV},2}$ denotes total variation induced by the Euclidean norm. The minimizing positive covariance measure is unique. In particular,
\begin{equation}
\label{eq:two-profile-relaxed-cost-symmetry}
\Rcost_T(-z)=\Rcost_T(z),
\qquad z\in\Hspace_{\mathrm L}.
\end{equation}
\end{corollary}

\begin{proof}
Direct differentiation gives \eqref{eq:two-profile-quadratic-force}. The constraint $\mathfrak b(M)=\alpha\sin(2x)+\gamma\cos(2x)$ is equivalent to
\[
M=
\begin{pmatrix}
s/2-\alpha&\gamma\\
\gamma&s/2+\alpha
\end{pmatrix},
\qquad s=\tr M.
\]
Its eigenvalues are $s/2\pm\sqrt{\alpha^2+\gamma^2}$, so $M\succeq0$ if and only if $s\geq2\sqrt{\alpha^2+\gamma^2}$. Minimizing $s$ gives \eqref{eq:two-profile-forcing-cone} and \eqref{eq:two-profile-optimal-spatial-cost}, as well as uniqueness and the rank-one property for nonzero spatial forces.

For arbitrary finite signed measures $\nu_1,\nu_2$, set $\bm\nu=(\nu_1,\nu_2)^\top$ and consider the polar decomposition $\dd\bm\nu=w\,\dd\tau$, where $\tau=|\bm\nu|$ is the Euclidean variation measure and $\abs{w}=1$ $\tau$-almost everywhere. Define
\begin{equation}
\label{eq:two-profile-optimal-covariance-measure}
\dd\mu_\nu=
\begin{pmatrix}
1-w_1&w_2\\
w_2&1+w_1
\end{pmatrix}
\,\dd\tau.
\end{equation}
Its density has eigenvalues $0$ and $2$, so $\mu_\nu$ is positive, and \eqref{eq:two-profile-quadratic-force} gives $\mathfrak b_\#\mu_\nu=\sin(2x)\nu_1+\cos(2x)\nu_2$. Every force measure in $\Mspace([0,T];\mathcal F_{\bm b})$ therefore admits a positive covariance representation. The reverse inclusion follows from $\Ran\mathfrak b=\mathcal F_{\bm b}$, and \eqref{eq:effective-response-force-factorization} gives \eqref{eq:two-profile-effective-cone-characterization}. Since $\mathfrak m(\mu_\nu)=2\tau([0,T])$, this construction gives the upper bound in \eqref{eq:two-profile-exact-terminal-relaxed-cost}.

Conversely, let $\mu$ be any positive covariance representing $\nu_z$ and set $\lambda=\tr\mu$. Positivity ensures absolute continuity of each matrix entry with respect to $\lambda$, giving
\[
\dd\mu=M\,\dd\lambda,\qquad
M\succeq0,\qquad \tr M=1
\quad\lambda\text{-a.e.}
\]
By \eqref{eq:two-profile-quadratic-force} and uniqueness of the force measure,
\[
\dd\bm\nu=
\begin{pmatrix}
(M_{22}-M_{11})/2\\M_{12}
\end{pmatrix}\dd\lambda.
\]
The preceding eigenvalue condition gives
\[
\sqrt{((M_{22}-M_{11})/2)^2+M_{12}^2}
\leq\frac12
\quad\lambda\text{-a.e.}
\]
Hence $|\bm\nu|\leq\lambda/2$ as measures and $\norm{\bm\nu}_{\mathrm{TV},2}\leq\mathfrak m(\mu)/2$. Taking the infimum in \eqref{eq:relaxed-cost-unique-force-measure} proves \eqref{eq:two-profile-exact-terminal-relaxed-cost}.

If $\mu$ is minimizing, equality of total masses and positivity of $\lambda/2-|\bm\nu|$ imply $\lambda=2\tau$. The identities $\mu_{22}-\mu_{11}=2\nu_1$, $\mu_{12}=\nu_2$ and $\mu_{11}+\mu_{22}=2\tau$ determine every entry of $\mu$. Thus $\mu=\mu_\nu$, proving uniqueness. Finally, $\nu_{-z}=-\nu_z$ by linearity and injectivity of $\mathcal J_T$. Invariance of total variation under sign reversal gives \eqref{eq:two-profile-relaxed-cost-symmetry} on the effective cone, while both costs are infinite outside this linear subspace.
\end{proof}

These characterizations impose no quantitative bound on temporal derivatives. The next section addresses this constraint while compensating higher-order odd kinetic responses.

\section{Topological Compensation of Odd Kinetic Modes}
\label{sec:topological-compensation}

The effective quadratic recovery of \cref{sec:quadratic-accessibility} controls neither temporal derivatives nor higher-order odd kinetic responses. We address both issues through finite-dimensional approximation and a covariance-preserving antipodal construction.

\subsection{Phase representation and superexponential approximation}
\label{subsec:phase-representation}

\begin{lemma}[Spatial support and canonical polynomial structure]
\label{lem:homogeneous-spatial-canonical-structure}
For every integer $j\geq1$, $c\in\Uspace_0$ and $t\in[0,T]$,
\begin{equation}
\label{eq:homogeneous-spatial-support}
\supp\widehat h_j[A](t),\
\supp\widehat E_j[A](t)
\subseteq\{k\in\Z:\abs{k}\leq jK_b\}.
\end{equation}
Moreover, there exist functions $q_{j,\gamma}[A]$ such that
\begin{equation}
\label{eq:homogeneous-canonical-polynomial-structure}
h_j[A](t,x,v,p)
=
F_2(p)
\sum_{\substack{0\leq\gamma\leq j\\
\gamma\equiv j\ {\rm mod}\ 2}}
p^\gamma q_{j,\gamma}[A](t,x,v).
\end{equation}
Consequently,
\begin{equation}
\label{eq:homogeneous-hermite-degree-selection}
\Pi_nh_j[A]=0
\qquad\text{if }n>j\text{ or }n+j\text{ is odd}.
\end{equation}
\end{lemma}

\begin{proof}
The first-order assertions follow from \cref{prop:first-order-factorization}. Assume the assertions at all orders below $j$. In \eqref{eq:homogeneous-kinetic-equation}, multiplication by $\partial_xA$ and $A\partial_xA$ increases the maximal spatial frequency by at most $K_b$ and $2K_b$, respectively, while products involving $E_i$ have maximal frequency at most $iK_b+(j-i)K_b$. The lower-order sources therefore have support in $\{k:\abs{k}\leq jK_b\}$ and canonical polynomial degree at most $j$ after factoring out $F_2$.

The closed subspace of $\Hspace_1^0$ with this spatial support in both components and kinetic component in
\[
\left\{
F_2(p)\sum_{\gamma=0}^jp^\gamma q_\gamma(x,v):
q_\gamma\in X_{\mathrm L}
\right\}
\]
is invariant under the diagonal free transport group and the bounded field coupling in \eqref{eq:longitudinal-linear-operator}. The bounded perturbation formula gives invariance under $S(t)$. The homogeneous recursion and zero initial data yield \eqref{eq:homogeneous-spatial-support} and the polynomial structure. The parity identity \eqref{eq:homogeneous-kinetic-parity} restricts the degrees to those in \eqref{eq:homogeneous-canonical-polynomial-structure}, while Hermite orthogonality gives \eqref{eq:homogeneous-hermite-degree-selection}.
\end{proof}

For integers $K,D\geq0$ and $B\geq0$, denote by $\mathscr A(K,D,B)$ the class of functions admitting a representation
\begin{equation}
\label{eq:gaussian-phase-class-representation}
g=
F_1(v)F_2(p)
\sum_{\abs{k}\leq K}
\sum_{\alpha,\gamma=0}^{D}
e^{ikx}v^\alpha p^\gamma
\int_{[-B,B]}e^{i\zeta v}\,
\dd\nu_{k,\alpha,\gamma}(\zeta),
\end{equation}
where $\nu_{k,\alpha,\gamma}$ are finite complex Radon measures. The representation mass is
\begin{equation}
\label{eq:phase-representation-mass}
\mathfrak a(\boldsymbol\nu)
=
\sum_{\abs{k}\leq K}
\sum_{\alpha,\gamma=0}^{D}
\norm{\nu_{k,\alpha,\gamma}}_{\mathrm{TV}}.
\end{equation}
Differentiation in $(x,v)$ produces bounded frequency factors and additional polynomial factors in $v$. Gaussian decay therefore gives, for every integer $m\geq0$ and $\lambda\in[1,2)$,
\begin{equation}
\label{eq:phase-class-weighted-bound}
\norm{g}_{X_\lambda^m}
\leq C_{K,D,B,m,\lambda}\mathfrak a(\boldsymbol\nu),
\end{equation}
where the kinetic spaces are complexified when necessary.

\begin{proposition}[Uniform Gaussian phase representation]
\label{prop:uniform-homogeneous-phase-representation}
\label{lem:gaussian-phase-operations}
Fix an integer $J\geq1$ and $R>0$. For every $1\leq j\leq J$ and $c\in\Uspace_0$ with $\norm{c}_{L^2}\leq R$, the homogeneous coefficient $h_j[A](t)$ belongs to $\mathscr A(jK_b,D_j,B_j)$, where
\begin{equation}
\label{eq:phase-degree-support-bounds}
D_j=j,\qquad
B_j=\frac{j(j+1)}2K_bT.
\end{equation}
In particular,
\begin{equation}
\label{eq:homogeneous-phase-representation}
h_j[A](t)
=
F_1F_2
\sum_{\abs{k}\leq jK_b}
\sum_{\alpha,\gamma=0}^{D_j}
e^{ikx}v^\alpha p^\gamma
\int_{[-B_j,B_j]}e^{i\zeta v}
\,\dd\nu_{j,k,\alpha,\gamma,t}^{A}(\zeta),
\end{equation}
where the representing measures depend weak-star continuously on $t\in[0,T]$ and satisfy
\begin{equation}
\label{eq:uniform-phase-measure-mass}
\sup_{t\in[0,T]}
\sum_{\abs{k}\leq jK_b}
\sum_{\alpha,\gamma=0}^{D_j}
\norm{\nu_{j,k,\alpha,\gamma,t}^{A}}_{\mathrm{TV}}
\leq M_{j,R},
\end{equation}
uniformly over the prescribed $L^2$ ball.
\end{proposition}

\begin{proof}
Free transport $S_0(\tau)$ replaces each phase $\zeta$ in \eqref{eq:gaussian-phase-class-representation} by $\zeta-k\tau$, preserving the representation mass and increasing the phase bound by at most $K\abs{\tau}$. Since
\[
\partial_v(v^\alpha F_1e^{i\zeta v})
=
F_1e^{i\zeta v}
\left(
\alpha v^{\alpha-1}-2a_1v^{\alpha+1}
+i\zeta v^\alpha
\right),
\]
with the first term omitted for $\alpha=0$, each of $\partial_v$, multiplication by $p$, and $p\partial_v$ maps $\mathscr A(K,D,B)$ into $\mathscr A(K,D+1,B)$ with representation mass bounded by $C_{D,B}\mathfrak a(\boldsymbol\nu)$. Multiplication by a trigonometric polynomial $a$ of maximal frequency $K_0$ increases the spatial bound to $K+K_0$, preserves the polynomial and phase bounds, and multiplies the mass by at most $\sum_k\abs{\widehat a_k}$.

Suppose that, for almost every $s\in(0,T)$, $g(s)$ admits representations with common parameters $(K,D,B)$, weak-star measurable coefficients $\nu_{k,\alpha,\gamma,s}$ and integrable representation mass $M(s)$. For each measure coefficient $\nu_s$ associated with spatial mode $k$, define $\overline\nu_t$ by duality:
\[
\int\psi(\zeta)\,\dd\overline\nu_t(\zeta)
=
\int_0^t\int
\psi(\zeta-k(t-s))\,\dd\nu_s(\zeta)\,\dd s
\]
for continuous test functions on $[-B-KT,B+KT]$. For fixed $t$, continuity of the translated test function in $s$ in the supremum norm permits uniform approximation by simple functions, giving measurability of the scalar pairing. The Riesz representation theorem yields
\[
\norm{\overline\nu_t}_{\mathrm{TV}}
\leq\int_0^t\norm{\nu_s}_{\mathrm{TV}}\,\dd s.
\]
Uniform continuity of the translated tests and absolute continuity of the time integral give weak-star continuity in $t\in[0,T]$.

For each $X_\lambda^m$, Gaussian domination gives norm continuity of the elementary phase kernels in $\zeta$. Pairing the translated kernels with arbitrary elements of the complex Hilbert space gives measurable scalar functions by the same uniform approximation argument. Separability gives strong measurability of $s\mapsto S_0(t-s)g(s)$ for fixed $t$, and \eqref{eq:phase-class-weighted-bound}, with the enlarged phase bound, gives Bochner integrability. Testing this integral against elements of $X_\lambda^m$ identifies its representation through the defining duality of $\overline\nu_t$. Consequently,
\[
\int_0^tS_0(t-s)g(s)\,\dd s
\in\mathscr A(K,D,B+KT)
\]
with representation mass at most $\int_0^tM(s)\,\dd s$. Strong measurability of the representing measures in total variation is not required.

The equilibrium $h_0=h_\star$ belongs to $\mathscr A(0,0,0)$ and is represented by $\delta_0$. Set $h_{-1}=0$. For $j\geq1$, the homogeneous recursion reads
\[
(\partial_t+v\partial_x)h_j
=-E_j\partial_vh_\star+f_j,
\]
where
\begin{equation}
\label{eq:phase-representation-lower-order-source}
f_j=
-p\partial_xA\,\partial_vh_{j-1}
+A\partial_xA\,\partial_vh_{j-2}
-\sum_{i=1}^{j-1}E_i\partial_vh_{j-i}.
\end{equation}
The second term is zero for $j=1$. By \cref{lem:homogeneous-spatial-canonical-structure,prop:homogeneous-coefficient-properties},
\[
\sup_{t\in[0,T]}
\sum_{\abs{k}\leq iK_b}\abs{\widehat E_{i,k}[A](t)}
\leq C_{i,R},
\qquad 1\leq i\leq j.
\]
Moreover, for almost every $t\in(0,T)$,
\[
\sum_k\abs{\widehat{\partial_xA}_k(t)}
\leq C\abs{c(t)},\qquad
\sum_k\abs{\widehat{A\partial_xA}_k(t)}
\leq C\abs{c(t)}^2.
\]

Assume the representation property at all orders below $j$, including order zero. The preceding operations give $f_j(t)\in\mathscr A(jK_b,D_{j-1}+1,B_{j-1})$ for almost every $t$, with representation mass bounded by $C_{j,R}(1+\abs{c(t)}+\abs{c(t)}^2)$. The representing measures are weak-star measurable, since the lower-order measures are weak-star continuous, the potential coefficients measurable and the field coefficients continuous. The same bounds apply to $-E_j\partial_vh_\star$, whose polynomial degree is one and phase support is $\{0\}$.

The free transport formula
\begin{equation}
\label{eq:phase-representation-free-duhamel}
h_j(t)
=
\int_0^tS_0(t-s)
\big(f_j(s)-E_j(s)\partial_vh_\star\big)\,\dd s
\end{equation}
therefore gives weak-star continuous representing measures with uniformly bounded mass, since $\norm{c}_{L^2}\leq R$. The parameters can be chosen recursively as
\[
D_j=D_{j-1}+1,\qquad
B_j=B_{j-1}+jK_bT.
\]
Starting from $D_0=B_0=0$ gives \eqref{eq:phase-degree-support-bounds} and closes the induction.
\end{proof}

For integers $K,D\geq0$, let
\begin{equation}
\label{eq:real-trigonometric-polynomial-space}
\mathcal T_K
=
\spanop_{\R}\{1,\cos x,\sin x,\ldots,\cos(Kx),\sin(Kx)\},
\end{equation}
with $\mathcal T_0=\spanop_{\R}\{1\}$, and denote by $\mathbb P_D$ the real polynomials of degree at most $D$. For integers $J,N\geq1$, define
\begin{equation}
\label{eq:finite-dimensional-kinetic-approximation-space}
\Vspace_{J,N}
=
F_1F_2
\left(
\mathcal T_{JK_b}
\otimes\mathbb P_{N+J}
\otimes\mathbb P_J
\right)
\subset X,
\end{equation}
where the polynomial factors correspond to $v$ and $p$. Its dimension satisfies
\begin{align}
d_{J,N}
&=(2JK_b+1)(N+J+1)(J+1),
\label{eq:kinetic-approximation-dimension}\\
d_{J,N}&\leq C_JN.
\label{eq:linear-growth-approximation-dimension}
\end{align}
Let $P_{J,N}$ be the orthogonal projection in the real Hilbert space $X$ onto $\Vspace_{J,N}$.

\begin{theorem}[Uniform superexponential approximation]
\label{thm:uniform-superexponential-approximation}
Fix an integer $J\geq1$ and $R>0$. There exist $C_{J,R},\kappa_J>0$ such that, for every integer $N\geq2$,
\begin{equation}
\label{eq:uniform-superexponential-projection-estimate}
\sup_{\substack{c\in\Uspace_0\\\norm{c}_{L^2}\leq R}}
\max_{1\leq j\leq J}
\sup_{t\in[0,T]}
\norm{(I-P_{J,N})h_j[A](t)}_X
\leq C_{J,R}e^{-\kappa_JN\log N}.
\end{equation}
\end{theorem}

\begin{proof}
By \cref{prop:uniform-homogeneous-phase-representation}, all coefficients of order at most $J$ admit representations with common bounds $JK_b$, $J$ and $B_J$. For an elementary term
\[
g=e^{ikx}F_1F_2v^\alpha p^\gamma
\int_{[-B_J,B_J]}e^{i\zeta v}\,\dd\nu(\zeta),
\]
replace $e^{i\zeta v}$ by its Taylor polynomial of degree $N-1$. The resulting function $g_N$ belongs to the complexification of $\Vspace_{J,N}$, and the integral Taylor remainder gives
\[
\abs{g-g_N}
\leq
\frac{B_J^N}{N!}
\norm{\nu}_{\mathrm{TV}}F_1F_2
\abs{v}^{N+\alpha}\abs{p}^\gamma.
\]
The Gaussian moment identity
\[
\int_{\R}\abs{v}^{2N+2\alpha}F_1(v)\,\dv
=
\frac{(2\sigma_1^2)^{N+\alpha}}{\sqrt\pi}
\Gamma\left(N+\alpha+\frac12\right)
\]
and boundedness of the canonical moments for $0\leq\gamma\leq J$ yield
\[
\norm{g-g_N}_X
\leq C_J
\frac{(B_J\sqrt2\sigma_1)^N}{N!}
\Gamma\left(N+\alpha+\frac12\right)^{1/2}
\norm{\nu}_{\mathrm{TV}}.
\]
As in \cref{thm:sharp-gaussian-fourier-scale}, Stirling's formula gives
\[
\log\left(
\frac{\Gamma(N+\alpha+1/2)^{1/2}}{N!}
\right)
=-\frac12N\log N+O_J(N),
\]
uniformly over $0\leq\alpha\leq J$. Summation and \eqref{eq:uniform-phase-measure-mass} bound the approximation error by $C_{J,R}e^{-\kappa_JN\log N}$. Since $h_j[A]$ is real-valued, taking the real part of the approximating sum does not increase the error. The best-approximation property of $P_{J,N}$ proves \eqref{eq:uniform-superexponential-projection-estimate}.
\end{proof}

\subsection{Antipodal compensation with prescribed quadratic response}
\label{subsec:antipodal-compensation}

Unlike the smooth moment cancellation in \cite{LazarevLieb2013}, the construction below combines nonlinear homogeneous response constraints with prescribed covariance masses and quantitative temporal regularity.

\begin{lemma}[Localized temporal families with prescribed covariance]
\label{lem:localized-temporal-families}
\label{lem:uniform-atomic-quadratic-realization}
Let $\mu\in\Mspace_+([0,T];\mathbb S^d)$ be nonzero and let $\epsilon>0$. There exist a positive rank-one atomic measure
\begin{equation}
\label{eq:topological-atomic-measure}
\mu^{\mathrm{at}}
=\sum_{\ell=1}^{L}
\lambda_\ell\xi_\ell\xi_\ell^\top\delta_{t_\ell},
\end{equation}
where $\lambda_\ell>0$, $\abs{\xi_\ell}=1$ and $t_\ell\in[0,T]$, and pairwise disjoint intervals $I_\ell\Subset(0,T)$ such that
\begin{align}
\mathfrak m(\mu^{\mathrm{at}})&=\mathfrak m(\mu),
\label{eq:topological-atomic-mass-preservation}\\
\norm{\Kmap_T\mu^{\mathrm{at}}-\Kmap_T\mu}
_{\Hspace_{\mathrm L}}&\leq\epsilon.
\label{eq:topological-atomic-target-approximation}
\end{align}
For every integer $M\geq1$, there exists a real linear map
\begin{equation}
\label{eq:localized-temporal-parametrization-map}
U_M:\R^M\longrightarrow C_c^\infty(0,T;\R^d)
\end{equation}
such that, for every $\alpha\in\R^M$,
\begin{align}
\supp U_M\alpha
&\subseteq\bigcup_{\ell=1}^{L}I_\ell,
\label{eq:localized-temporal-support}\\
\int_{I_\ell}(U_M\alpha)(U_M\alpha)^\top\,\dt
&=\lambda_\ell\abs{\alpha}^2\xi_\ell\xi_\ell^\top,
\label{eq:localized-temporal-covariance}\\
\norm{U_M\alpha}_{L^2}^2
&=\mathfrak m(\mu)\abs{\alpha}^2,
\label{eq:localized-temporal-L2-norm}\\
\norm{U_M\alpha}_{H^2}
&\leq C_{\mu,\epsilon}M^2\abs{\alpha}.
\label{eq:localized-temporal-H2-estimate}
\end{align}
Moreover,
\begin{equation}
\label{eq:topological-uniform-covariance-target}
\sup_{\abs{\alpha}=1}
\norm{\Kmap_T\mu_{U_M\alpha}-\Kmap_T\mu^{\mathrm{at}}}
_{\Hspace_{\mathrm L}}
\leq\epsilon
\end{equation}
uniformly in $M$. The intervals are independent of $M$.

The construction in \eqref{eq:localized-temporal-parametrization-map}--\eqref{eq:localized-temporal-H2-estimate} also applies to any prescribed positive rank-one atomic measure and any prescribed family of pairwise disjoint intervals compactly contained in $(0,T)$, replacing $\mathfrak m(\mu)$ by $\mathfrak m(\mu^{\mathrm{at}})$ and allowing the regularity constant to depend on the given masses and interval lengths.
\end{lemma}

\begin{proof}
The mass-preserving atomic approximation in \cref{lem:positive-covariance-recovery}, together with \cref{lem:effective-measure-continuity}, gives $\mu^{\mathrm{at}}$ satisfying \eqref{eq:topological-atomic-mass-preservation} and \eqref{eq:topological-atomic-target-approximation}. By uniform continuity of $\Gamma_T$, choose pairwise disjoint intervals $I_\ell\Subset(0,T)$ sufficiently close to the atoms that
\begin{equation}
\label{eq:topological-localization-kernel-bound}
\sum_{\ell=1}^{L}
\lambda_\ell
\sup_{t\in I_\ell}
\norm{\Gamma_T(t)-\Gamma_T(t_\ell)}
_{\mathcal L(\mathbb S^d,\Hspace_{\mathrm L})}
\leq\epsilon.
\end{equation}
Coincident and endpoint atoms are handled by distinct interior intervals as in \cref{lem:positive-covariance-recovery}.

Fix the reference function $\varphi$ of \cref{lem:localized-orthonormal-temporal-families} independently of $M$. For the corresponding scalar isometries $W_{I_\ell,M}$, define
\begin{equation}
\label{eq:localized-temporal-family-construction}
U_M\alpha
=
\sum_{\ell=1}^{L}
\sqrt{\lambda_\ell}\xi_\ell W_{I_\ell,M}\alpha,
\end{equation}
extending each scalar function by zero outside its interval. Disjointness and \eqref{eq:localized-scalar-regularity} give \eqref{eq:localized-temporal-support}--\eqref{eq:localized-temporal-L2-norm}. Moreover,
\[
\begin{aligned}
\norm{U_M\alpha}_{H^2}^2
&=
\sum_{\ell=1}^{L}\lambda_\ell
\norm{W_{I_\ell,M}\alpha}_{H^2(I_\ell)}^2\\
&\leq
M^4\abs{\alpha}^2
\sum_{\ell=1}^{L}\lambda_\ell C_{I_\ell}^2.
\end{aligned}
\]
This proves \eqref{eq:localized-temporal-H2-estimate}. These estimates depend only on the masses, directions and disjoint intervals, not on their proximity to the atoms, which establishes the last assertion.

For $\abs{\alpha}=1$, the covariance identity gives
\[
\begin{aligned}
\Kmap_T\mu_{U_M\alpha}-\Kmap_T\mu^{\mathrm{at}}
={}&
\sum_{\ell=1}^{L}\int_{I_\ell}
\big(\Gamma_T(t)-\Gamma_T(t_\ell)\big)
(U_M\alpha)(t)(U_M\alpha)(t)^\top\,\dt.
\end{aligned}
\]
Since $\norm{yy^\top}_{\mathbb S^d}=\abs{y}^2$, its norm is bounded by the left-hand side of \eqref{eq:topological-localization-kernel-bound}, proving \eqref{eq:topological-uniform-covariance-target}.
\end{proof}

For a fixed integer $J\geq1$, introduce
\begin{align}
\mathcal J_J^{\mathrm o}
&=\{j\in\N:1\leq j\leq J,\ j\text{ odd}\},
\label{eq:odd-homogeneous-index-set}\\
\mathcal Y_{J,N}
&=\prod_{j\in\mathcal J_J^{\mathrm o}}\Vspace_{J,N}.
\label{eq:odd-compensation-product-space}
\end{align}
The real dimension satisfies
\begin{align}
Q_{J,N}&=\abs{\mathcal J_J^{\mathrm o}}\,d_{J,N},
\label{eq:odd-compensation-dimension}\\
Q_{J,N}&\leq C_JN.
\label{eq:odd-compensation-linear-dimension}
\end{align}
By the Borsuk--Ulam theorem \cite{Matousek2003}, every continuous odd map from $S^q\subset\R^{q+1}$ into $\R^q$ has a zero.

\begin{theorem}[Simultaneous odd-order compensation with a prescribed quadratic target]
\label{thm:topological-odd-compensation}
\label{cor:topological-compensation-minimal-relaxed-amplitude}
Fix an integer $J\geq1$, $\varepsilon>0$ and a measure $\mu_\star\in\Mspace_+([0,T];\mathbb S^d)$ such that
\begin{equation}
\label{eq:topological-effective-target}
z_\star=\Kmap_T\mu_\star\neq0.
\end{equation}
There exist constants $C_{J,\mu_\star,\varepsilon},\kappa_J>0$, an integer $N_0\geq2$, and a sequence $(c_N)_{N\geq2}\subset C_c^\infty(0,T;\R^d)$ such that, for $A_N=\bm b^\top c_N$,
\begin{align}
\norm{c_N}_{L^2}^2&=\mathfrak m(\mu_\star),
\label{eq:topological-compensation-L2-amplitude}\\
\norm{c_N}_{H^2}
&\leq C_{J,\mu_\star,\varepsilon}N^2,
\label{eq:topological-compensation-H2-cost}\\
P_{J,N}h_j[A_N](T)&=0,
\qquad j\in\mathcal J_J^{\mathrm o},
\label{eq:topological-compensation-exact-projections}\\
\max_{j\in\mathcal J_J^{\mathrm o}}
\norm{h_j[A_N](T)}_X
&\leq C_{J,\mu_\star,\varepsilon}
e^{-\kappa_JN\log N}.
\label{eq:topological-compensation-superexponential-bound}
\end{align}
Furthermore,
\begin{align}
\norm{\Qmap_{0,T}(A_N)-z_\star}_{\Hspace_{\mathrm L}}
&\leq\varepsilon,\qquad N\geq N_0,
\label{eq:topological-compensation-quadratic-target}\\
c_N&\rightharpoonup0\quad\text{in }\Uspace_0,
\label{eq:topological-compensation-weak-zero}\\
\Pi_2h_2[A_N]&\longrightarrow0
\quad\text{in }C([0,T];X_{\mathrm L}).
\label{eq:topological-compensation-second-mode}
\end{align}
For every $z_\star\in\mathcal C_T^{(2)}\setminus\{0\}$, the sequence can be chosen at the relaxed target amplitude,
\begin{equation}
\label{eq:topological-minimal-relaxed-amplitude}
\norm{c_N}_{L^2}^2=\Rcost_T(z_\star).
\end{equation}
\end{theorem}

\begin{proof}
Apply \cref{lem:uniform-atomic-quadratic-realization} to $\mu_\star$ with tolerance $\varepsilon/3$. The resulting atomic measure and temporal families satisfy
\begin{align}
\norm{\Kmap_T\mu^{\mathrm{at}}-z_\star}_{\Hspace_{\mathrm L}}
&\leq\varepsilon/3,
\label{eq:topological-proof-atomic-error}\\
\sup_{\abs{\alpha}=1}
\norm{\Kmap_T\mu_{U_M\alpha}-\Kmap_T\mu^{\mathrm{at}}}
_{\Hspace_{\mathrm L}}
&\leq\varepsilon/3
\label{eq:topological-proof-localization-error}
\end{align}
uniformly in $M$. Set
\begin{equation}
\label{eq:topological-temporal-dimension}
M_{J,N}=Q_{J,N}+1.
\end{equation}
For $\alpha\in S^{Q_{J,N}}\subset\R^{M_{J,N}}$, define $c_{N,\alpha}=U_{M_{J,N}}\alpha$ and $A_{N,\alpha}=\bm b^\top c_{N,\alpha}$. Linearity gives
\begin{equation}
\label{eq:topological-antipodal-potential}
A_{N,-\alpha}=-A_{N,\alpha}.
\end{equation}
By \eqref{eq:localized-temporal-L2-norm}, $\norm{c_{N,\alpha}}_{L^2}^2=\mathfrak m(\mu_\star)$, while \eqref{eq:localized-temporal-H2-estimate} and \eqref{eq:odd-compensation-linear-dimension} give
\begin{equation}
\label{eq:topological-uniform-parametric-H2-bound}
\sup_{\alpha\in S^{Q_{J,N}}}
\norm{c_{N,\alpha}}_{H^2}
\leq C_{\mu_\star,\varepsilon}M_{J,N}^2
\leq C_{J,\mu_\star,\varepsilon}N^2.
\end{equation}

Consider the map
\begin{equation}
\label{eq:antipodal-compensation-map}
\begin{aligned}
\mathcal G_{J,N}:S^{Q_{J,N}}
&\longrightarrow\mathcal Y_{J,N},\\
\alpha&\longmapsto
\left(P_{J,N}h_j[A_{N,\alpha}](T)\right)
_{j\in\mathcal J_J^{\mathrm o}}.
\end{aligned}
\end{equation}
Continuity of the parametrization, \eqref{eq:homogeneous-coefficient-continuity} and boundedness of $P_{J,N}$ give continuity of $\mathcal G_{J,N}$. The map is odd by \eqref{eq:homogeneous-scaling} and \eqref{eq:topological-antipodal-potential}. Identifying the real vector space $\mathcal Y_{J,N}$ with $\R^{Q_{J,N}}$, the Borsuk--Ulam theorem gives $\alpha_N\in S^{Q_{J,N}}$ such that $\mathcal G_{J,N}(\alpha_N)=0$. Set $c_N=c_{N,\alpha_N}$ and $A_N=A_{N,\alpha_N}$. The amplitude, regularity and projection identities follow directly. Since
\[
h_j[A_N](T)=(I-P_{J,N})h_j[A_N](T),
\qquad j\in\mathcal J_J^{\mathrm o},
\]
\cref{thm:uniform-superexponential-approximation} with $R=\sqrt{\mathfrak m(\mu_\star)}$ gives \eqref{eq:topological-compensation-superexponential-bound}.

In particular, $1\in\mathcal J_J^{\mathrm o}$ gives $\Lmap_T(A_N)\to0$ in $X$. Boundedness of $(c_N)$ and \cref{cor:terminal-invisibility-intermediate-response} imply \eqref{eq:topological-compensation-weak-zero}, while \cref{thm:quadratic-memory-disappearance} gives \eqref{eq:topological-compensation-second-mode} and $\mathcal M_T(A_N)\to0$ in $\Hspace_{\mathrm L}$. By \eqref{eq:quadratic-terminal-map-decomposition}, \eqref{eq:instantaneous-response-covariance} and the two covariance approximation estimates,
\[
\begin{aligned}
\norm{\Qmap_{0,T}(A_N)-z_\star}_{\Hspace_{\mathrm L}}
&\leq
\norm{\Kmap_T\mu_{c_N}-z_\star}_{\Hspace_{\mathrm L}}
+\norm{\mathcal M_T(A_N)}_{\Hspace_{\mathrm L}}\\
&\leq
2\varepsilon/3+
\norm{\mathcal M_T(A_N)}_{\Hspace_{\mathrm L}}
\leq\varepsilon
\end{aligned}
\]
for sufficiently large $N$.

Finally, \cref{prop:relaxed-quadratic-cost-properties} gives a positive realizing measure $\mu_\star$ for each nonzero effective target, with $\mathfrak m(\mu_\star)=\Rcost_T(z_\star)$. Choosing this measure proves \eqref{eq:topological-minimal-relaxed-amplitude}.
\end{proof}

The covariance approximation is uniform over the parameter sphere, independently of the selected zero. The amplitude in \eqref{eq:topological-minimal-relaxed-amplitude} corresponds to the relaxed cost of the exact effective target, not necessarily to the smallest amplitude compatible with a positive tracking tolerance.

\begin{corollary}[Nonlinear terminal separation]
\label{cor:topological-nonlinear-terminal-separation}
Let $z_\star\in\mathcal C_T^{(2)}\setminus\{0\}$, $0<\theta<\norm{z_\star}_{\Hspace_{\mathrm L}}$, and fix an integer $K\geq0$. There exist $C_K,\kappa_K,\delta_K>0$, an integer $N_K\geq2$, and a sequence $(c_N)\subset C_c^\infty(0,T;\R^d)$ such that the potentials
\begin{equation}
\label{eq:topological-scaled-potential}
A_{\delta,N}(t,x)=\sqrt\delta\,\bm b(x)^\top c_N(t)
\end{equation}
satisfy, for $0<\delta\leq\delta_K$ and $N\geq N_K$,
\begin{align}
r(A_{\delta,N})
&=\sqrt{\delta\Rcost_T(z_\star)},
\label{eq:topological-scaled-potential-amplitude}\\
\norm{\sqrt\delta\,c_N}_{H^2}
&\leq C_K\sqrt\delta\,N^2,
\label{eq:topological-scaled-potential-H2-bound}\\
\norm{\Zmap_{\mathrm o}(A_{\delta,N})}_X
&\leq C_K\sqrt\delta\,e^{-\kappa_KN\log N}
+C_K\delta^{K+3/2},
\label{eq:topological-nonlinear-odd-bound}\\
\norm{\Zmap_0(A_{\delta,N})-\delta z_\star}
_{\Hspace_{\mathrm L}}
&\leq\frac{\theta}{2}\delta+C_K\delta^2.
\label{eq:topological-nonlinear-longitudinal-bound}
\end{align}
The constants may depend on $K$, the target, the relative tolerance, the time horizon, the equilibrium and the spatial potential geometry, but not on $N$ or $\delta$.
\end{corollary}

\begin{proof}
Apply \cref{thm:topological-odd-compensation} with $J=2K+1$, $\varepsilon=\theta/2$ and a minimizing covariance measure for $z_\star$. Set $a_N=\bm b^\top c_N$. The amplitude identity \eqref{eq:topological-minimal-relaxed-amplitude} and regularity bound \eqref{eq:topological-compensation-H2-cost} give \eqref{eq:topological-scaled-potential-amplitude} and \eqref{eq:topological-scaled-potential-H2-bound}.

Choose $\delta_K\leq1$ sufficiently small that
\[
\sqrt{\delta_K\Rcost_T(z_\star)}
\leq\min\{r_{\mathrm{low}},r^{\mathrm{par}}_{K,0,1}\}.
\]
The estimates of \cref{cor:parity-dependent-remainders} then hold uniformly in $N$. Homogeneous scaling, \eqref{eq:odd-expansion-remainder}, norm equivalence between $X$ and $X_1^0$, and \eqref{eq:topological-compensation-superexponential-bound} give
\[
\begin{aligned}
\norm{\Zmap_{\mathrm o}(A_{\delta,N})}_X
&\leq
\sum_{j=0}^{K}
\delta^{j+1/2}\norm{h_{2j+1}[a_N](T)}_X
+Cr(A_{\delta,N})^{2K+3}\\
&\leq
C_K\sqrt\delta\,e^{-\kappa_KN\log N}
+C_K\delta^{K+3/2}.
\end{aligned}
\]
Similarly, \eqref{eq:terminal-longitudinal-quadratic-estimate} and \eqref{eq:topological-compensation-quadratic-target} give, for sufficiently large $N$,
\[
\begin{aligned}
\norm{\Zmap_0(A_{\delta,N})-\delta z_\star}
_{\Hspace_{\mathrm L}}
&\leq
Cr(A_{\delta,N})^4
+\delta\norm{\Qmap_{0,T}(a_N)-z_\star}_{\Hspace_{\mathrm L}}\\
&\leq\frac{\theta}{2}\delta+C_K\delta^2.
\end{aligned}
\]
This proves the assertion.
\end{proof}

\begin{remark}[Scope of the compensation construction]
\label{rem:scope-topological-compensation}
The homogeneous order and quadratic tracking tolerance are fixed independently of $N$. No uniform estimates are asserted as the order tends to infinity or the tolerance tends to zero. The Borsuk--Ulam argument establishes existence of compensating potentials but does not provide a numerical synthesis procedure.
\end{remark}

\section{Sharp Nonlinear Electromagnetic Control Costs}
\label{sec:sharp-control-cost}

We relate potential regularity to the physical current norm and establish matching nonlinear control cost bounds for every fixed polynomial contamination tolerance.

\subsection{Electromagnetic realization and current coercivity}
\label{subsec:electromagnetic-realization}

For $A=\bm b^\top c$, $c\in\Uspace_2$, \eqref{eq:canonical-moments} and \eqref{eq:first-order-factorization} give the first-order transverse current and its electromagnetic realization:
\begin{align}
j_{2,1}[A]
&=\sigma_2^2\int_{\R}q_1[A]\,\dv-A,
\label{eq:first-order-transverse-current}\\
\Wmap_TA
&=\partial_{tt}A-\partial_{xx}A-j_{2,1}[A].
\label{eq:linear-electromagnetic-realization}
\end{align}

\begin{theorem}[Linear and nonlinear electromagnetic coercivity]
\label{prop:linear-electromagnetic-coercivity}
\label{lem:cubic-current-correction}
\label{thm:nonlinear-electromagnetic-coercivity}
There exist constants $c_{\mathrm w},C_{\mathrm w}>0$ such that, for every $c\in\Uspace_2$,
\begin{equation}
\label{eq:linear-electromagnetic-coercivity}
c_{\mathrm w}\norm{c}_{H^2}
\leq\norm{\Wmap_TA}_{\Uspace_{\mathrm{em}}}
\leq C_{\mathrm w}\norm{c}_{H^2}.
\end{equation}
Moreover, there exist $r_{\mathrm j},C_{\mathrm j}>0$ such that, whenever $c\in\Uspace_2$ and $r(A)\leq r_{\mathrm j}$, $u_A\in\Uspace_{\mathrm{em}}$ and
\begin{align}
\norm{j_2[h_A,A]-j_{2,1}[A]}_{L^2(0,T;L^2(\T))}
&\leq C_{\mathrm j}r(A)^3,
\label{eq:cubic-transverse-current-correction}\\
\norm{u_A-\Wmap_TA}_{\Uspace_{\mathrm{em}}}
&\leq C_{\mathrm j}r(A)^3.
\label{eq:exact-linear-current-comparison}
\end{align}
Consequently, there exist $r_{\mathrm{em}}\in(0,r_{\mathrm j}]$ and positive constants $c_{\mathrm{em}},C_{\mathrm{em}},\widetilde c_{\mathrm{em}},\widetilde C_{\mathrm{em}}$ such that, for $c\in\Uspace_2$ and $r(A)\leq r_{\mathrm{em}}$,
\begin{align}
c_{\mathrm{em}}\norm{c}_{H^2}
\leq\norm{u_A}_{\Uspace_{\mathrm{em}}}
&\leq C_{\mathrm{em}}\norm{c}_{H^2},
\label{eq:nonlinear-electromagnetic-coercivity}\\
\widetilde c_{\mathrm{em}}J(A)
\leq\norm{u_A}_{\Uspace_{\mathrm{em}}}
&\leq\widetilde C_{\mathrm{em}}J(A),
\label{eq:nonlinear-current-second-derivative-equivalence}
\end{align}
where $J(A)$ is defined in \eqref{eq:potential-second-derivative-amplitude}. The radii and constants are independent of the temporal derivatives of the potential.
\end{theorem}

\begin{proof}
Finite-dimensionality of $\Espace$, boundedness of the first-order response and the velocity moment estimate give
\[
\norm{\Wmap_TA}_{\Uspace_{\mathrm{em}}}
\leq C\left(
\norm{c}_{H^2}
+\norm{q_1[A]}_{C([0,T];X_{\mathrm L})}
\right)
\leq C_T\norm{c}_{H^2}.
\]
For the converse, set $u_1=\Wmap_TA$ and define
\begin{equation}
\label{eq:electromagnetic-gram-stiffness-matrices}
\begin{aligned}
G_{ij}&=\inner{b_i,b_j}_{L^2(\T)},\\
K_{ij}&=\inner{\partial_xb_i,\partial_xb_j}_{L^2(\T)}
+G_{ij}.
\end{aligned}
\end{equation}
Linear independence gives $G\succ0$. Projection of \eqref{eq:linear-electromagnetic-realization} onto the spatial profiles and \eqref{eq:first-order-characteristic-representation} yield
\begin{equation}
\label{eq:electromagnetic-volterra-system}
Gc''(t)+Kc(t)+\int_0^tM(t-s)c(s)\,\dd s=f_u(t),
\end{equation}
where $(f_u)_i(t)=\inner{u_1(t),b_i}_{L^2(\T)}$ and
\begin{equation}
\label{eq:electromagnetic-volterra-kernel}
M_{ij}(\tau)
=\sigma_2^2\int_{\T\times\R}
b_i(x)F_1'(v)\partial_xb_j(x-v\tau)\,\dx\dv.
\end{equation}
The kernel is continuous on $[0,T]$. Since $c(0)=c'(0)=0$, integration of the Volterra equation and boundedness of $M$ give
\[
\abs{c(t)}+\abs{c'(t)}
\leq C_T\int_0^t
(\abs{c(s)}+\abs{c'(s)})\,\dd s
+C_T\norm{f_u}_{L^1}.
\]
Gronwall's inequality yields
\begin{equation}
\label{eq:electromagnetic-volterra-C1-estimate}
\norm{c}_{C([0,T];\R^d)}
+\norm{c'}_{C([0,T];\R^d)}
\leq C_T\norm{f_u}_{L^1}.
\end{equation}
By \eqref{eq:electromagnetic-volterra-system} and Young's inequality,
\[
\norm{c''}_{L^2}
\leq C_T(\norm{c}_{L^2}+\norm{f_u}_{L^2}).
\]
Combining these estimates gives $\norm{c}_{H^2}\leq C_T\norm{f_u}_{L^2}\leq C_T\norm{u_1}_{\Uspace_{\mathrm{em}}}$, proving \eqref{eq:linear-electromagnetic-coercivity}. No invariance of $\Espace$ under the spatial Laplacian is required, since $\Wmap_TA$ belongs to the full distributed current space.

For the nonlinear correction, parity and the unit equilibrium density give
\begin{equation}
\label{eq:exact-transverse-current-remainder-decomposition}
\begin{aligned}
j_2[h_A,A]-j_{2,1}[A]
={}&\int_{\R^2}p(h_A^{\mathrm o}-h_1[A])\,\dv\dpv
-A\int_{\R^2}(h_A^{\mathrm e}-h_\star)\,\dv\dpv.
\end{aligned}
\end{equation}
Choose $r_{\mathrm j}\leq\min\{r_{\mathrm{wp}},r_{\mathrm{low}}\}$. By \cref{lem:weighted-embeddings-moments} and \eqref{eq:spatial-potential-estimates},
\[
\begin{aligned}
&\norm{j_2[h_A,A]-j_{2,1}[A]}_{L^2(0,T;L^2(\T))}\\
&\qquad\leq C_T
\left(
\norm{h_A^{\mathrm o}-h_1[A]}_{C([0,T];X)}
+r(A)\norm{h_A^{\mathrm e}-h_\star}_{C([0,T];X)}
\right)\\
&\qquad\leq C_{\mathrm j}r(A)^3,
\end{aligned}
\]
where the last estimate follows from \eqref{eq:low-order-odd-estimate} and \eqref{eq:low-order-even-estimate} for $r(A)\leq r_{\mathrm j}$. Since $j_{2,1}[A]\in L^2(0,T;L^2(\T))$, the same holds for $j_2[h_A,A]$. The regularity $c\in\Uspace_2$ and \eqref{eq:exact-current-realization} give $u_A\in\Uspace_{\mathrm{em}}$ and
\[
u_A-\Wmap_TA
=-\big(j_2[h_A,A]-j_{2,1}[A]\big),
\]
proving \eqref{eq:exact-linear-current-comparison}.

Since $r(A)^3\leq r(A)^2\norm{c}_{H^2}$, \eqref{eq:linear-electromagnetic-coercivity} and \eqref{eq:exact-linear-current-comparison} yield
\[
\begin{aligned}
(c_{\mathrm w}-C_{\mathrm j}r(A)^2)\norm{c}_{H^2}
&\leq\norm{u_A}_{\Uspace_{\mathrm{em}}}\\
&\leq(C_{\mathrm w}+C_{\mathrm j}r(A)^2)\norm{c}_{H^2}.
\end{aligned}
\]
Choosing $r_{\mathrm{em}}\leq r_{\mathrm j}$ such that $C_{\mathrm j}r_{\mathrm{em}}^2\leq c_{\mathrm w}/2$ proves \eqref{eq:nonlinear-electromagnetic-coercivity}. The endpoint conditions defining $\Uspace_2$ and Poincar\'e's inequality give $\norm{c}_{L^2}+\norm{c'}_{L^2}\leq C_T\norm{c''}_{L^2}$. Hence $\norm{c}_{H^2}\asymp J(A)$, proving \eqref{eq:nonlinear-current-second-derivative-equivalence}.
\end{proof}

The absence of a quadratic current correction agrees with the reflection symmetry \eqref{eq:exact-nonlinear-reflection}, which gives $j_2[h_{-A},-A]=-j_2[h_A,A]$ and $u_{-A}=-u_A$ for realizable potentials with $r(A)\leq r_{\mathrm j}$.

\begin{corollary}[Bounded-current obstruction to quadratic separation]
\label{cor:bounded-current-quadratic-obstruction}
Let $A_n=\bm b^\top c_n$, where $c_n\in\Uspace_2$ and $r(A_n)\leq r_{\mathrm{em}}$. Suppose that
\begin{equation}
\label{eq:bounded-current-invisibility-assumptions}
\sup_n\norm{u_{A_n}}_{\Uspace_{\mathrm{em}}}<\infty,
\qquad
\Lmap_T(A_n)\longrightarrow0\quad\text{in }X.
\end{equation}
Then
\begin{align}
c_n&\longrightarrow0\quad\text{in }\Uspace_0,
\label{eq:bounded-current-strong-potential-convergence}\\
\Qmap_{0,T}(A_n)&\longrightarrow0
\quad\text{in }\Hspace_{\mathrm L},
\label{eq:bounded-current-quadratic-vanishing}\\
\Zmap_0(A_n)&\longrightarrow0
\quad\text{in }\Hspace_{\mathrm L}.
\label{eq:bounded-current-exact-terminal-vanishing}
\end{align}
Consequently, every sequence in the same local potential class satisfying $\Lmap_T(A_n)\to0$ and $\Qmap_{0,T}(A_n)\to z_\star\neq0$ necessarily satisfies
\begin{equation}
\label{eq:nonzero-quadratic-recovery-current-divergence}
\norm{u_{A_n}}_{\Uspace_{\mathrm{em}}}\longrightarrow+\infty.
\end{equation}
\end{corollary}

\begin{proof}
Current coercivity gives boundedness of $(c_n)$ in $\Uspace_2$ and hence relative compactness in $\Uspace_0$. By \cref{cor:terminal-invisibility-intermediate-response}, $c_n\rightharpoonup0$ in $\Uspace_0$. Relative compactness gives strong convergence to zero, so $r(A_n)\to0$. The coefficient bound \eqref{eq:homogeneous-coefficient-bound} and the terminal estimate \eqref{eq:terminal-longitudinal-amplitude-bound}, applicable for all sufficiently large $n$, give the two terminal convergences.

If the current norms did not diverge along a sequence recovering a nonzero quadratic target, a bounded-current subsequence would contradict \eqref{eq:bounded-current-quadratic-vanishing}.
\end{proof}

\subsection{Sharp asymptotic cost and kinetic selectivity}
\label{subsec:optimal-cost}

Fix the admissibility radius in \eqref{eq:local-admissible-potentials} such that
\begin{equation}
\label{eq:final-local-radius-choice}
0<r_0\leq
\min\{1,r_{\mathrm{wp}},r_{\mathrm{low}},r_{\mathrm{em}}\}.
\end{equation}
This radius is independent of the contamination exponent. For $0<\delta<e^{-e}$, set
\begin{equation}
\label{eq:logarithmic-control-cost-scale}
L_\delta=\frac{\log(1/\delta)}{\log\log(1/\delta)}.
\end{equation}

\begin{theorem}[Sharp nonlinear electromagnetic control costs]
\label{thm:sharp-nonlinear-electromagnetic-control-cost}
\label{cor:sharp-full-odd-control-cost}
Let $r_0$ satisfy \eqref{eq:final-local-radius-choice}, and fix a target and relative tolerance such that
\begin{equation}
\label{eq:main-theorem-effective-target}
z_\star\in\mathcal C_T^{(2)}\setminus\{0\},
\qquad
0<\theta<\norm{z_\star}_{\Hspace_{\mathrm L}}.
\end{equation}
For every fixed $\beta>1/2$, there exist constants $c_\beta,C_\beta>0$ and $\delta_\beta\in(0,e^{-e})$ such that, for $0<\delta\leq\delta_\beta$,
\begin{equation}
\label{eq:sharp-selective-electromagnetic-cost}
\begin{aligned}
c_\beta\sqrt\delta\,L_\delta^2
&\leq\Ccost_T(\delta,\delta^\beta;z_\star,\theta)\\
&\leq\Ccost_T^{\mathrm{odd}}(\delta,\delta^\beta;z_\star,\theta)\\
&\leq C_\beta\sqrt\delta\,L_\delta^2.
\end{aligned}
\end{equation}
Equivalently, as $\delta\to0^+$,
\begin{equation}
\label{eq:sharp-nonlinear-cost-equivalence}
\Ccost_T(\delta,\delta^\beta)
\asymp\Ccost_T^{\mathrm{odd}}(\delta,\delta^\beta)
\asymp
\sqrt\delta
\left(
\frac{\log(1/\delta)}{\log\log(1/\delta)}
\right)^2.
\end{equation}
The constants may depend on $\beta$, $T$, $z_\star$, $\theta$, $r_0$, the equilibrium and the spatial potential geometry, but are independent of $\delta$.
\end{theorem}

\begin{proof}
For the upper bound, choose an integer $K\geq0$ such that
\begin{equation}
\label{eq:optimal-cost-expansion-order-choice}
K+\frac32>\beta.
\end{equation}
Take the potentials $A_{\delta,N}=\sqrt\delta\,\bm b^\top c_N$ of \cref{cor:topological-nonlinear-terminal-separation} and set
\begin{equation}
\label{eq:optimal-cost-approximation-index}
N_\delta=\lceil M_\beta L_\delta\rceil,
\qquad
\frac{\kappa_KM_\beta}{2}>\beta-\frac12.
\end{equation}
Since $N_\delta\log N_\delta=M_\beta\log(1/\delta)(1+o(1))$, for sufficiently small $\delta$,
\[
\sqrt\delta\,e^{-\kappa_KN_\delta\log N_\delta}
\leq\delta^{1/2+\kappa_KM_\beta/2}
=o(\delta^\beta),
\qquad
\delta^{K+3/2}=o(\delta^\beta).
\]
Hence \eqref{eq:topological-nonlinear-odd-bound} and \eqref{eq:topological-nonlinear-longitudinal-bound} give
\begin{align}
\norm{\Zmap_{\mathrm o}(A_{\delta,N_\delta})}_X
&\leq\delta^\beta,
\label{eq:optimal-cost-upper-full-odd-feasibility}\\
\norm{\Zmap_0(A_{\delta,N_\delta})-\delta z_\star}
_{\Hspace_{\mathrm L}}
&\leq\theta\delta.
\label{eq:optimal-cost-upper-target-feasibility}
\end{align}
Moreover, \eqref{eq:topological-scaled-potential-amplitude} gives $r(A_{\delta,N_\delta})=\sqrt{\delta\Rcost_T(z_\star)}\to0$, so these potentials belong to $\mathcal A_{r_0}$ and are admissible for the full odd-component cost for sufficiently small $\delta$. Current coercivity and \eqref{eq:topological-scaled-potential-H2-bound} yield
\[
\begin{aligned}
\norm{u_{A_{\delta,N_\delta}}}_{\Uspace_{\mathrm{em}}}
&\leq C_{\mathrm{em}}\norm{\sqrt\delta\,c_{N_\delta}}_{H^2}\\
&\leq C_K\sqrt\delta\,N_\delta^2
\leq C_\beta\sqrt\delta\,L_\delta^2.
\end{aligned}
\]
Consequently,
\begin{equation}
\label{eq:optimal-cost-upper-bound}
\Ccost_T^{\mathrm{odd}}(\delta,\delta^\beta)
\leq C_\beta\sqrt\delta\,L_\delta^2.
\end{equation}

For the lower bound, first let $1/2<\beta<3/2$. Consider any potential $A=\bm b^\top c\in\mathcal A_{r_0}$ admissible for $\Ccost_T(\delta,\delta^\beta)$, and set $r=r(A)$, $J=J(A)$. By \eqref{eq:nontrivial-longitudinal-response} and \eqref{eq:terminal-longitudinal-amplitude-bound},
\[
\delta(\norm{z_\star}_{\Hspace_{\mathrm L}}-\theta)
\leq\norm{\Zmap_0(A)}_{\Hspace_{\mathrm L}}
\leq Cr^2,
\]
so there exists $c_0>0$ such that
\begin{equation}
\label{eq:optimal-cost-necessary-amplitude}
r\geq c_0\sqrt\delta.
\end{equation}
The desired lower bound holds with constant one if $\norm{u_A}_{\Uspace_{\mathrm{em}}}\geq\sqrt\delta\,L_\delta^2$. It remains to consider competitors satisfying
\begin{equation}
\label{eq:optimal-cost-low-current-competitors}
\norm{u_A}_{\Uspace_{\mathrm{em}}}
<\sqrt\delta\,L_\delta^2.
\end{equation}
By \eqref{eq:nonlinear-electromagnetic-coercivity},
\begin{equation}
\label{eq:optimal-cost-competitor-amplitude-upper-bound}
r\leq\norm{c}_{H^2}
\leq C\sqrt\delta\,L_\delta^2.
\end{equation}
The first odd terminal constraint, \eqref{eq:terminal-first-odd-linear-estimate} and \eqref{eq:first-order-norm-identity} give
\[
\begin{aligned}
\norm{\Lmap_T(A)}_X
&=\norm{\Pi_1\Lmap_T(A)}_{X_{\mathrm L}}\\
&\leq\delta^\beta+Cr^3
\leq\delta^\beta+C\delta^{3/2}L_\delta^6.
\end{aligned}
\]
Since $\beta<3/2$, the last term is $o(\delta^\beta)$ uniformly over competitors satisfying \eqref{eq:optimal-cost-low-current-competitors}. For sufficiently small $\delta$,
\begin{equation}
\label{eq:optimal-cost-necessary-linear-invisibility}
\norm{\Lmap_T(A)}_X\leq2\delta^\beta.
\end{equation}
Moreover, \eqref{eq:optimal-cost-necessary-amplitude} implies $r/(2\delta^\beta)\geq(c_0/2)\delta^{1/2-\beta}\to+\infty$ uniformly over these competitors. The inverse estimate \eqref{eq:inverse-spectral-regularity-cost} therefore yields
\begin{equation}
\label{eq:optimal-cost-spectral-competitor-bound}
J\geq c_{\mathrm i}r
\left(
\frac{\log(r/(2\delta^\beta))}
{\log\log(r/(2\delta^\beta))}
\right)^2.
\end{equation}
Set $s_\delta=\log(r/(2\delta^\beta))$. For sufficiently small $\delta$,
\[
s_\delta
\geq(\beta-\tfrac12)\log(1/\delta)+\log(c_0/2)
\geq a_\beta\log(1/\delta)
\]
for some $a_\beta>0$. Monotonicity of $s\mapsto s/\log s$ for $s>e$ gives $s_\delta/\log s_\delta\geq c_\beta'L_\delta$. Combining this estimate with \eqref{eq:optimal-cost-necessary-amplitude} and \eqref{eq:optimal-cost-spectral-competitor-bound} gives
\begin{equation}
\label{eq:optimal-cost-necessary-second-derivative}
J\geq c_\beta''\sqrt\delta\,L_\delta^2.
\end{equation}
By \eqref{eq:nonlinear-current-second-derivative-equivalence}, the current norm satisfies the same lower bound with constant $\widetilde c_{\mathrm{em}}c_\beta''$. Taking $c_\beta=\min\{1,\widetilde c_{\mathrm{em}}c_\beta''\}$ gives a uniform lower bound over all admissible competitors, hence
\begin{equation}
\label{eq:optimal-cost-subcritical-lower-bound}
\Ccost_T(\delta,\delta^\beta)
\geq c_\beta\sqrt\delta\,L_\delta^2,
\qquad \frac12<\beta<\frac32.
\end{equation}

For $\beta\geq3/2$, the inequality $\delta^\beta\leq\delta$ and \eqref{eq:cost-monotonicity} give
\[
\Ccost_T(\delta,\delta^\beta)
\geq\Ccost_T(\delta,\delta)
\geq c_1\sqrt\delta\,L_\delta^2,
\]
where the last estimate follows from \eqref{eq:optimal-cost-subcritical-lower-bound} at $\beta=1$. Combining the lower bound, \eqref{eq:optimal-cost-upper-bound} and \eqref{eq:selective-full-cost-comparison} proves \eqref{eq:sharp-selective-electromagnetic-cost}.
\end{proof}
The complementary regime $0<\beta\leq1/2$ satisfies
\[
\Ccost_T(\delta,\delta^\beta)
\asymp\Ccost_T^{\mathrm{odd}}(\delta,\delta^\beta)
\asymp\sqrt{\delta}.
\]
The lower bound follows from the quadratic terminal estimate and electromagnetic coercivity. For the upper bound, take $K=0$ in Corollary~6.6 and fix $N$ sufficiently large that $C_0e^{-\kappa_0N\log N}\leq1/2$. For sufficiently small $\delta$, (6.50) gives $\|Z_o(A_{\delta,N})\|_X\leq\sqrt{\delta}\leq\delta^\beta$, while (6.51) ensures the tracking constraint. Since $N$ is fixed, electromagnetic coercivity and (6.49) yield $\|u_{A_{\delta,N}}\|_{\mathcal U_{\rm em}}=O(\sqrt{\delta})$. Thus $\beta=1/2$ is the critical exponent separating the square-root cost regime from the logarithmically penalized regime.

The equivalence \eqref{eq:sharp-nonlinear-cost-equivalence} concerns the asymptotic order, not the leading constants or the existence of minimizers. For every fixed $\beta>1/2$, the properties $L_\delta\to+\infty$ and $\sqrt\delta\,L_\delta^2\to0$ imply
\begin{align}
\lim_{\delta\to0^+}\Ccost_T(\delta,\delta^\beta)&=0,
\label{eq:absolute-electromagnetic-cost-vanishing}\\
\lim_{\delta\to0^+}
\frac{\Ccost_T(\delta,\delta^\beta)}{\sqrt\delta}
&=+\infty.
\label{eq:relative-electromagnetic-cost-divergence}
\end{align}
The same limits hold for $\Ccost_T^{\mathrm{odd}}$.

\begin{corollary}[Terminal kinetic structure of order-optimal families]
\label{cor:second-hermite-cost-optimal-families}
\label{cor:cost-optimal-even-longitudinal-structure}
Under the assumptions of \cref{thm:sharp-nonlinear-electromagnetic-control-cost}, for every fixed $\beta>1/2$, there exists a family $(A_\delta)$ in $\mathcal A_{r_0}$ satisfying \eqref{eq:longitudinal-target-constraint} and
\begin{align}
\norm{u_{A_\delta}}_{\Uspace_{\mathrm{em}}}
&\leq C_\beta\sqrt\delta\,L_\delta^2,
\label{eq:cost-optimal-family-current-bound}\\
\norm{\Zmap_{\mathrm o}(A_\delta)}_X
&\leq\delta^\beta,
\label{eq:cost-optimal-family-full-odd-bound}\\
r(A_\delta)^2&=\delta\Rcost_T(z_\star),
\label{eq:cost-optimal-family-relaxed-amplitude}\\
\norm{\Pi_2h_{A_\delta}(T)}_{X_{\mathrm L}}
&=o(\delta),
\label{eq:cost-optimal-family-second-mode-vanishing}\\
\norm{(I-\mathsf P_0)(h_{A_\delta}^{\mathrm e}(T)-h_\star)}_X
&=o(\delta).
\label{eq:cost-optimal-even-longitudinal-structure}
\end{align}
For every fixed $\beta>1/2$, the family can be chosen to satisfy in addition
\begin{equation}
\label{eq:cost-optimal-full-longitudinal-structure}
\norm{(I-\mathsf P_0)(h_{A_\delta}(T)-h_\star)}_X
=o(\delta).
\end{equation}
All estimates hold for sufficiently small $\delta>0$, with the little-oh terms understood as $\delta\to0^+$.
\end{corollary}

\begin{proof}
Take $A_\delta=\sqrt\delta\,a_{N_\delta}$, where $a_N=\bm b^\top c_N$ is the unscaled potential sequence of \cref{cor:topological-nonlinear-terminal-separation}. The tracking, current and odd-component estimates follow from the upper-bound argument, and \eqref{eq:cost-optimal-family-relaxed-amplitude} follows from \eqref{eq:topological-scaled-potential-amplitude}.

Set $g_\delta^{\mathrm e}=h_{A_\delta}^{\mathrm e}(T)-h_\star$. By \eqref{eq:quadratic-even-remainder} and homogeneity,
\[
\norm{g_\delta^{\mathrm e}-\delta h_2[a_{N_\delta}](T)}_X
\leq Cr(A_\delta)^4\leq C\delta^2.
\]
Since $(I-\mathsf P_0)h_2[a_N]=F_2H_2\Pi_2h_2[a_N]$ by \eqref{eq:second-order-hermite-truncation}, the projection estimate and \eqref{eq:topological-compensation-second-mode} give
\[
\begin{aligned}
\norm{(I-\mathsf P_0)g_\delta^{\mathrm e}}_X
&\leq
\delta\norm{\Pi_2h_2[a_{N_\delta}](T)}_{X_{\mathrm L}}
+C\delta^2\\
&=o(\delta),
\end{aligned}
\]
since $N_\delta\to+\infty$. This proves \eqref{eq:cost-optimal-even-longitudinal-structure}. Moreover, $\Pi_2$ annihilates the equilibrium, the odd component and the range of $\mathsf P_0$, so \eqref{eq:hermite-projection-contraction} gives
\[
\norm{\Pi_2h_{A_\delta}(T)}_{X_{\mathrm L}}
\leq\norm{(I-\mathsf P_0)g_\delta^{\mathrm e}}_X
=o(\delta).
\]

For the full perturbation,
\[
\begin{aligned}
\norm{(I-\mathsf P_0)(h_{A_\delta}(T)-h_\star)}_X
&\leq\norm{(I-\mathsf P_0)g_\delta^{\mathrm e}}_X
+\norm{h_{A_\delta}^{\mathrm o}(T)}_X\\
&\leq o(\delta)+\delta^\beta.
\end{aligned}
\]
Hence the family constructed at exponent $\beta$ satisfies \eqref{eq:cost-optimal-full-longitudinal-structure} whenever $\beta>1$. For arbitrary fixed $\beta>1/2$, apply the same construction at a fixed auxiliary exponent $\widehat\beta>\max\{1,\beta\}$. The stronger odd constraint $\delta^{\widehat\beta}\leq\delta^\beta$ ensures full longitudinal separation without changing the amplitude identity, tracking tolerance or asymptotic current cost order. The current bound remains valid with an adjusted constant $C_\beta$, since $\widehat\beta$ can be fixed as a function of $\beta$.
\end{proof}

By \eqref{eq:potential-endpoint-conditions}, the transverse electromagnetic fields vanish at the terminal time and $p=v_2$. Hence \eqref{eq:cost-optimal-full-longitudinal-structure} also describes the physical terminal kinetic perturbation.

The sharp cost law is local to the prescribed potential geometry, with no uniformity as the relative tracking tolerance tends to zero or the contamination exponent tends to infinity.

\section{Conclusion}
\label{sec:conclusion}

The analysis identifies two intrinsic limitations of selective electromagnetic control: spatial potential geometry restricts effective accessible forces, while suppression of odd kinetic responses below their natural amplitude scale imposes a temporal regularity cost. The critical contamination exponent separates the square-root cost regime from the logarithmically penalized regime, in which the relative current cost diverges even as the absolute cost vanishes.

These results hold locally in potential amplitude, for prescribed spatial profiles and fixed positive relative tracking tolerance. Exact terminal tracking, sharp costs under vanishing relative tolerances, and constructive alternatives to antipodal compensation remain open problems. Extensions beyond Gaussian equilibria and finite trigonometric geometries would clarify the robustness of the established accessibility properties and cost laws.




\section*{Funding}

This research received no external funding.

\section*{Conflict of interest}

The authors declare no conflict of interest.

\section*{Data availability}

No external datasets were used.




\end{document}